\documentclass[11pt,a4paper]{article}
\usepackage[T1]{fontenc}
\usepackage[utf8]{inputenc}
\usepackage{lmodern}
\input{glyphtounicode}
\usepackage{amsmath,amssymb,amsthm,mathtools}
\usepackage[a4paper,margin=23.5mm]{geometry}
\usepackage{enumitem,needspace,etoolbox,xurl}
\usepackage[expansion=false]{microtype}
\usepackage[hidelinks,unicode,hyperfootnotes=false,bookmarksnumbered]{hyperref}
\hypersetup{pdftitle={Quasisymmetric Parametrizations and Ambient Extensions for Chord-Arc Hypersurfaces with Small Constant},
  pdfauthor={Ti Ren Huang, Bian Yao Kai, Xin Yu Li},pdflang={en},
  pdfkeywords={chord-arc hypersurfaces, quasisymmetric parametrizations, quasiconformal extensions, logarithmic distortion}}
\allowdisplaybreaks[1]
\setlist[enumerate]{label=\textup{(\roman*)},leftmargin=2.6em,itemsep=0.2em,topsep=0.3em}
\theoremstyle{plain}
\newtheorem{theorem}{Theorem}[section]
\newtheorem{lemma}[theorem]{Lemma}
\newtheorem{proposition}[theorem]{Proposition}
\newtheorem{corollary}[theorem]{Corollary}
\numberwithin{equation}{section}
\pretocmd{\section}{\Needspace{8\baselineskip}}{}{}
\pretocmd{\subsection}{\Needspace{7\baselineskip}}{}{}
\BeforeBeginEnvironment{theorem}{\Needspace{5\baselineskip}}
\BeforeBeginEnvironment{lemma}{\Needspace{5\baselineskip}}
\BeforeBeginEnvironment{proposition}{\Needspace{5\baselineskip}}
\BeforeBeginEnvironment{corollary}{\Needspace{5\baselineskip}}
\BeforeBeginEnvironment{proof}{\Needspace{3\baselineskip}}

\newcommand{\R}{\mathbb R}
\newcommand{\HH}{\mathcal H}
\newcommand{\eps}{\varepsilon}
\newcommand{\dd}{\,\mathrm d}
\newcommand{\id}{\mathrm{Id}}
\newcommand{\cE}{\mathcal E}
\newcommand{\cF}{\mathcal F}
\newcommand{\cN}{\mathcal N}
\DeclareMathOperator{\Lip}{Lip}
\DeclareMathOperator{\diam}{diam}
\DeclareMathOperator{\dist}{dist}
\DeclareMathOperator{\supp}{supp}
\DeclareMathOperator{\Div}{div}
\DeclareMathOperator{\tr}{tr}
\DeclareMathOperator{\diag}{diag}
\DeclareMathOperator{\cond}{cond}
\newcommand{\paperdoi}[1]{\href{https://doi.org/#1}{DOI: \nolinkurl{#1}}}

\makeatletter
\renewcommand{\@maketitle}{%
  \newpage\null\vskip 1.4em%
  \begin{center}%
    {\Large\bfseries\@title\par}%
    \ifx\@author\@empty\else
      \vskip 1.5em%
      {\normalsize\lineskip .5em\begin{tabular}[t]{c}\@author\end{tabular}\par}%
    \fi
  \end{center}%
  \par\vskip .7em}

\makeatother
\title{Quasisymmetric Parametrizations and Ambient Extensions\\
for Chord-Arc Hypersurfaces with Small Constant}
\author{Ti Ren Huang$^{1\ast}$, Bian Yao Kai$^2$, Xin Yu Li$^1$\\[0.6em]
\small $^1$School of Science, Zhejiang Sci-Tech University, Hangzhou 310018, China\\
\small $^2$School of Mathematical Sciences, East China Normal University, Shanghai 200241, China\\[0.3em]
\footnotesize E-mail: \href{mailto:htiren@zstu.edu.cn}{htiren@zstu.edu.cn},
\href{mailto:bianyaokai0322@163.com}{bianyaokai0322@163.com},
\href{mailto:2024210103021@mails.zstu.edu.cn}{2024210103021@mails.zstu.edu.cn}.}
\date{}

\begin{document}
\maketitle
\begingroup
\renewcommand{\thefootnote}{\ensuremath{\ast}}
\footnotetext{Corresponding author: Ti Ren Huang}
\endgroup

\begin{abstract}
We answer Question~6 of Heinonen and Semmes in the affirmative. For $n\ge3$, we
show that every smooth chord-arc hypersurface in $\R^{n+1}$ with sufficiently
small constant $\gamma$ admits a quasisymmetric parametrization by $\R^n$.
The quasisymmetry control tends locally uniformly to the identity as $\gamma\to0$.
The parametrization from $\R^n$ onto the hypersurface extends to a quasiconformal
homeomorphism of $\R^{n+1}$ with maximal dilatation at most $1+C_n\gamma^{1/11}$.
The same quasisymmetry and extension estimates hold for the support of a
nonzero perimeter measure if the mean
oscillation of the normal is at most $\gamma$. Even when the normal has vanishing
mean oscillation, the support may contain no nonempty relatively open set that
embeds bi-Lipschitzly into $\R^n$.
In higher codimension we obtain a quasisymmetric parametrization under area
bounds, small oscillation of the normal projections and bilateral flatness.
\end{abstract}

\noindent\textbf{Keywords:} Chord-arc hypersurfaces, quasisymmetric parametrizations,
quasiconformal extensions, logarithmic distortion.
\par\smallskip
\noindent\textbf{MSC (2020):} 30L10, 30C65, 28A75, 26B35.

\section{Introduction and main results}\label{sec:intro}

Let $\Gamma\subset\R^{n+1}$ be a smooth chord-arc hypersurface with small
constant. In dimension two Semmes~\cite{S2} applied the uniformization theorem to
construct a quasisymmetric parametrization of $\Gamma$ by $\R^2$. For $n\ge3$,
Heinonen and Semmes~\cite[Question~6]{HS} asked whether $\Gamma$ admits a
quasisymmetric parametrization by $\R^n$ with uniform control of the distortion.
We answer their question affirmatively and obtain control functions that tend
locally uniformly to the identity as the chord-arc constant $\gamma$ tends to zero.
The parametrization extends to a quasiconformal homeomorphism of $\R^{n+1}$
whose maximal dilatation tends to one as $\gamma\to0$.

Semmes~\cite{S1,S2} proved $L^p$ estimates for the differentials of a
parametrization and its inverse. As the chord-arc constant tends to zero, one can
take the exponent arbitrarily large. These integral estimates do not by
themselves control the ratio of the extreme singular values at a point.
We must bound this ratio and also compare the stretching factors at different
scales as we pass from one approximating hypersurface to the next.

Bonk and Kleiner~\cite{BK} proved that an Ahlfors $2$-regular metric
$2$-sphere is quasisymmetrically equivalent to the round sphere if and only
if it is linearly locally contractible. See also Rajala~\cite{Rajala} for
a proof by uniformization of metric surfaces. In higher dimensions the
corresponding metric hypotheses do not suffice, as the examples of
Semmes~\cite{S4,S5} show. In the present setting the embedding allows us to control
both the oscillation of the normal and the distance to approximating planes.

We follow David, Pankka and Tyson~\cite[Section~2.1]{DPT} in formulating the
chord-arc condition. We assume that $\Gamma$ is connected and smoothly embedded,
and that $\Gamma\cup\{\infty\}$ is a smooth closed embedded hypersurface of
$\mathbb S^{n+1}$. We equip $\Gamma$ with the distance induced by the Euclidean
metric of the ambient space. We denote an open Euclidean ball by $B(p,r)$. Let
$\nu$ be a continuous unit normal and put $\sigma=\HH^n|_\Gamma$. For $p\in\Gamma$
and $r>0$ let
\[
 \bar\nu_{p,r}=\frac{1}{\sigma(B(p,r))}\int_{B(p,r)}\nu\dd\sigma .
\]
We say that $\Gamma$ has \emph{chord-arc constant at most $\gamma$} if, for every
$p\in\Gamma$ and $r>0$,
\begin{equation}\label{eq:cassc}
 \begin{aligned}
 \frac{1}{\sigma(B(p,r))}\int_{B(p,r)}|\nu-\bar\nu_{p,r}|\dd\sigma\le\gamma,\\
 |\langle y-p,\bar\nu_{p,r}\rangle|\le\gamma r
     \qquad(y\in\Gamma\cap B(p,r)),
 \end{aligned}
\end{equation}
where we do not normalize $\bar\nu_{p,r}$ to unit length. Both inequalities are
independent of the choice of orientation.
The first inequality gives $|\bar\nu_{p,r}|\ge1-\gamma$.
We use the unit vector in this direction in Section~\ref{sub:area}.

We work with the coordinate map $H$ from $\Gamma$ onto $\R^n$.
Its inverse is the parametrization that we extend.

Let $\eta:[0,\infty)\to[0,\infty)$ be an increasing homeomorphism. We say that a
homeomorphism $H:\Gamma\to\R^n$ is \emph{$\eta$-quasisymmetric} (see~\cite{H,TV})
if for any three distinct points $p,y,z\in\Gamma$ we have
\begin{equation}\label{eq:qs}
 \frac{|H(p)-H(y)|}{|H(p)-H(z)|}
 \le\eta\left(\frac{|p-y|}{|p-z|}\right).
\end{equation}

If $B$ is a linear isomorphism between Euclidean spaces, we denote the ratio of
its largest and smallest singular values by $\cond B=\sigma_{\max}(B)/\sigma_{\min}(B)$. We define the maximal dilatation of an
orientation-preserving quasiconformal homeomorphism $\cF$ of $\R^m$ by
\[
 K(\cF)=\underset{\R^m}{\operatorname{ess\,sup}}\,
 \max\left\{\frac{\|D\cF\|^m}{J_{\cF}},
             \frac{J_{\cF}}{\sigma_{\min}(D\cF)^m}\right\},
 \qquad J_{\cF}=\det D\cF .
\]

\begin{theorem}\label{thm:main}
Let $n\ge3$. There exist constants $C,\gamma_0>0$ depending only on $n$ with the
following property. Suppose that $\Gamma$ satisfies \eqref{eq:cassc} for some
$0<\gamma\le\gamma_0$. Then there exists a bi-Lipschitz homeomorphism
$H:\Gamma\to\R^n$ such that
\begin{equation}\label{eq:cond}
 \underset{p\in\Gamma}{\operatorname{ess\,sup}}\,\cond DH(p)\le 1+C\gamma^{1/11}.
\end{equation}
Moreover, $H$ is $\eta_\gamma$-quasisymmetric, where
\begin{equation}\label{eq:qbound}
 \eta_\gamma(t)=(1+C\gamma^{1/11})
       \max\{t^{1-C\gamma^{9/11}},t^{1+C\gamma^{9/11}}\}\qquad(t\ge0).
\end{equation}

The parametrization $H^{-1}$ extends to a bi-Lipschitz homeomorphism
$\cF:\R^{n+1}\to\R^{n+1}$ satisfying
\begin{equation}\label{eq:ambient}
 \cF(x,0)=H^{-1}(x)\quad(x\in\R^n),\qquad K(\cF)\le1+C\gamma^{1/11}.
\end{equation}
The bounds in \eqref{eq:cond}--\eqref{eq:ambient} are uniform in $\Gamma$.
The bi-Lipschitz constants of $H$ and $\cF$ may depend on $\Gamma$.
\end{theorem}

We choose $\gamma_0$ so small that $C\gamma_0^{9/11}<1/2$. Then the same function
$\eta_{\gamma_0}$ serves as a control function for all the hypersurfaces in the
theorem. Moreover, $\eta_\gamma(t)\to t$ uniformly on every bounded interval. By
interchanging $y$ and $z$ in \eqref{eq:qs} and inverting $\eta_\gamma$,
we find that $H^{-1}$ is $\widetilde\eta_\gamma$-quasisymmetric, where
\[
 \widetilde\eta_\gamma(t)=\frac{1}{\eta_\gamma^{-1}(1/t)}\quad(t>0),
 \qquad \widetilde\eta_\gamma(0)=0.
\]
Indeed, with $A=1+C\gamma^{1/11}$ and $\alpha=C\gamma^{9/11}$, we have
\[
 \widetilde\eta_\gamma(t)=
 \max\{(At)^{1/(1-\alpha)},(At)^{1/(1+\alpha)}\}.
\]
Both powers converge uniformly to $t$ on compact intervals in $[0,\infty)$,
by joint continuity in the base and the exponent for exponents in $[2/3,2]$.

In Question~7, Heinonen and Semmes~\cite{HS} asked for a uniform bound on the
bi-Lipschitz constant. Such a bound would give a linear control function.
Huang and Bian~\cite[Theorem~1.1(i)]{Bian} showed that no such bound exists, even if we
restrict ourselves to smooth hypersurfaces that coincide with a plane outside a
compact set. Notice that in \eqref{eq:qbound} the ratio $\eta_\gamma(t)/t$ tends
to infinity as $t\downarrow0$ for each fixed $\gamma>0$.

We now outline the proof of Theorem~\ref{thm:main}. We construct a sequence of
smooth hypersurfaces $M_0,\ldots,M_J=\Gamma$. The first of these is a graph of
small slope over a plane. Let $g_j:M_j\to M_{j+1}$ be the inverse of the nearest
point projection from $M_{j+1}$ onto $M_j$. Since $J$ depends on $\Gamma$,
multiplying the distortion bounds for the individual maps need not give a uniform
bound for their composition.

Let $H_0$ be orthogonal projection onto the plane, identified with $\R^n$.
Given $H_j:M_j\to\R^n$, we first correct it on $M_j$ to obtain
$\widetilde H_j$ and then set
\[
 H_{j+1}=\widetilde H_j\circ g_j^{-1}.
\]
To measure the distortion of $B=DH_j$, we introduce the energy
\[
 \cE(B)=\min_{b\in\R}\sum_{i=1}^n(\log\sigma_i(B)-b)^4 .
\]
This energy is unchanged if we multiply $B$ by a positive scalar. Thus $\cE$
measures the relative sizes of the singular values. In particular, $\log\cond B\le2\cE(B)^{1/4}$.

Put $s=\gamma^{1/11}$. We require $\cE(DH_j)\le s^4$ wherever the
smoothing radius is positive. Only near this threshold do we need a
decrease. At full amplitude the oscillation gives a gain of order
$s^6(s^8)^2=s^{22}$. We apply one of two corrections on each selected
coordinate cube $Q_i$. On the concentric cube $\tfrac12 Q_i$ of half
the side length, the oscillation has full amplitude in the first case.
In the second case the divergence correction gives a gain of the same
order there at points that remain active. By \eqref{eq:selected-charts},
the images of the smaller cubes cover $\{\cE(DH_j)>3s^4/4\}$.
Summing the contributions of overlapping charts gives \eqref{eq:both}.
Proposition~\ref{prop:correction} bounds the corrected energy by
$s^4-cs^{22}$ wherever the image under $g_j$ has positive smoothing
radius. Our choice of $s$ makes the cost of passing to $M_{j+1}$
smaller. By Lemma~\ref{lem:propagation} it is at most
$Cs^3(s^{10})^2=Cs^{23}$.
Thus, for small $s$,
\[
 \cE(DH_{j+1})\le s^4-cs^{22}+Cs^{23}\le s^4.
\]
When the radius first vanishes, the point and its coordinates remain fixed
thereafter. We estimate the condition number separately at this last change
of coordinates in Section~6.2.

We classify the patches near the threshold by the matrix representing the
first variation of $\cE((I+Y)B)$ at $Y=0$, evaluated at the center of the
patch. If this matrix is nearly singular, we find a rank-one direction
along which small perturbations of either sign decrease the energy.
Otherwise we construct a vector field on a cube $Q_i$ whose divergence
is positive almost everywhere on the part of $Q_i$ that remains active.
The field vanishes on $\partial Q_i$, so its divergence has integral zero
over $Q_i$. The small area of the active part, given by
\eqref{eq:geo-sparse}, allows us to keep the loss elsewhere small.
After smoothing, the field is supported in $2Q_i$ and its divergence
still has integral zero there. At points that remain active, the
divergence retains a positive lower bound in $\tfrac12 Q_i$ and is
bounded below by a small negative constant elsewhere in $2Q_i$.

At each step the logarithm of the local stretching factor changes by at most
$Cs^8$. As long as the radii are positive, they decrease by a factor of at
least $\exp(c/s)$ at each step. For chords of length ratio $t$, the total
change between their scales is therefore bounded by a constant times
\[
 s^8(1+s|\log t|)=s^8+s^9|\log t|.
\]
The second term gives the deviation of the exponents from one in
\eqref{eq:qbound}. The multiplicative error of order $s$ comes from comparing
the stretch of a single chord with the local stretching factor at its scale.

The first inequality in \eqref{eq:cassc} has a natural interpretation for sets of
locally finite perimeter. Let $\Omega\subset\R^{n+1}$ be such a set and write
\[
 \mu=|D\mathbf1_\Omega|,\qquad \Gamma=\supp\mu,\qquad
 D\mathbf1_\Omega=-\nu\mu ,
\]
where $\nu$ denotes the measure-theoretic outward unit normal. We denote the
average of this normal with respect to $\mu$ over $B(p,r)$ by $\nu^\mu_{p,r}$ and
set
\begin{equation}\label{eq:nbmo}
 \mathcal B(\nu,\mu)=
 \sup_{p\in\Gamma,\,r>0}
 \frac{1}{\mu(B(p,r))}\int_{B(p,r)}|\nu-\nu^\mu_{p,r}|\dd\mu .
\end{equation}

\begin{theorem}\label{thm:rough}
Let $n\ge3$ and suppose that $\Omega\subset\R^{n+1}$ is a set of locally finite
perimeter with $\mu\ne0$. If $\mathcal B(\nu,\mu)\le\gamma$ for some
$0<\gamma\le\gamma_0(n)$, then there exists an $\eta_\gamma$-quasisymmetric
homeomorphism $H:\supp\mu\to\R^n$, where $\eta_\gamma$ is given by
\eqref{eq:qbound}. The parametrization $H^{-1}$ extends to a quasiconformal
homeomorphism $\cF$ of $\R^{n+1}$ such that
\[
 \cF(x,0)=H^{-1}(x)\quad(x\in\R^n),\qquad K(\cF)\le1+C\gamma^{1/11}.
\]
All constants depend only on $n$.
\end{theorem}

Kenig and Toro~\cite[Section~4]{KT} studied the geometry of chord-arc
domains through the mean oscillation of the unit normal.
The relation between the oscillation of the normal and Reifenberg flatness was
studied by Bortz and Engelstein~\cite{BE}. Assuming Ahlfors regularity, Bortz,
Engelstein, Goering, Toro and Zhao~\cite{BEGTZ} gave a quantitative estimate for
the flatness. From the all-scale bound on \eqref{eq:nbmo} we deduce,
without an a priori area bound, that $\mu(B(p,r))\asymp r^n$ and that each of
the two phases occupies a definite fraction of $B(p,r)$. We then compare the
approximating half-spaces in concentric balls to obtain the height estimate
$C_n\gamma r$ in \eqref{eq:bvarea}.

In particular, it suffices to assume the first inequality in \eqref{eq:cassc} in
Theorem~\ref{thm:main}, keeping the other hypotheses on $\Gamma$.
Indeed, either component of the complement of $\Gamma$ has perimeter
measure $\sigma$. Lemma~\ref{lem:bvflat} therefore gives the second
inequality in \eqref{eq:cassc} with constant $C_n\gamma$. Decreasing
$\gamma_0$ so that Theorem~\ref{thm:main} applies with this constant
and absorbing the dimensional factors in the estimates, we obtain both
bi-Lipschitz conclusions.

For general perimeter measures the next example shows that even local
bi-Lipschitz embeddability can fail.

\begin{theorem}\label{thm:nowhere}
For each $n\ge3$ and all sufficiently small $\gamma>0$ there exists a set $\Omega$
as in Theorem~\ref{thm:rough} for which
\[
 \lim_{h\downarrow0}\ \sup_{\substack{p\in\supp\mu\\0<r\le h}}
 \frac{1}{\mu(B(p,r))}\int_{B(p,r)}|\nu-\nu^\mu_{p,r}|\dd\mu=0 .
\]
Nevertheless, no nonempty relatively open subset of $\supp\mu$ admits a
bi-Lipschitz embedding into $\R^n$.
\end{theorem}

On each of the smooth hypersurfaces of~\cite[Theorem~1.1(i)]{Bian} we
choose a finite set of large bi-Lipschitz distortion. We insert scaled
copies of the hypersurfaces at successively smaller scales, leaving the
chosen points fixed at all later stages. In Section~7.4 we show that
these points remain in the limiting support and that every nonempty
relatively open subset contains such sets of arbitrarily large distortion.

We next consider manifolds of higher codimension. At each point $x$ we use the
orthogonal projection $N_x$ onto the normal space. We assume that the manifold
satisfies area bounds and can be approximated bilaterally by planes. For other
formulations of the chord-arc condition in higher codimension we refer to
Blatt~\cite{Blatt}.

\begin{theorem}\label{thm:high}
Let $n\ge3$, $k\ge2$ and $A\ge1$. Suppose that $\Gamma\subset\R^{n+k}$ is a
connected smooth embedded $n$-manifold whose one-point compactification is a
smooth closed embedded submanifold of $\mathbb S^{n+k}$. Write
$\sigma=\HH^n|_\Gamma$. For every $p\in\Gamma$ and $r>0$ assume that the ball
$B=B(p,r)$ satisfies $A^{-1}r^n\le\sigma(B)\le Ar^n$. For each such ball assume
also that there is a rank-$k$ orthogonal projection $N(p,r)$ satisfying the
following estimates with $\Pi_{p,r}=p+\ker N(p,r)$.
\begin{equation}\label{eq:highhyp}
 \begin{aligned}
 \frac1{\sigma(B)}\int_B\|N_x-N(p,r)\|\dd\sigma(x)&\le\gamma,\\
 \max\left\{\sup_{x\in\Gamma\cap B}\dist(x,\Pi_{p,r}),
 \sup_{y\in\Pi_{p,r}\cap B}\dist(y,\Gamma)\right\}&\le\gamma r .
 \end{aligned}
\end{equation}
If $0<\gamma\le\gamma_0(n,k,A)$, then there exists a bi-Lipschitz homeomorphism
$H:\Gamma\to\R^n$ satisfying \eqref{eq:cond} and \eqref{eq:qs}, where
$\eta=\eta_\gamma$ is given by \eqref{eq:qbound}. The constants in these estimates
depend only on $n,k,A$, whereas the bi-Lipschitz constant may also depend on
$\Gamma$.
\end{theorem}

To construct the coordinate maps we need only the induced metrics on the
approximating manifolds and estimates for the maps between successive manifolds.
For the extension in Theorem~\ref{thm:main}, we use the fact that an oriented
orthonormal $n$-frame in $\R^{n+1}$ determines a unit normal. We extend each local
similarity in this normal direction.

Section~\ref{sec:geometry} supplies the approximating manifolds.
Sections~\ref{sec:rank} and~\ref{sec:div} provide the two corrections,
which we combine in Section~\ref{sec:correction}. In Section~\ref{sec:iteration}
we prove Theorems~\ref{thm:main} and~\ref{thm:high}. We conclude in
Section~\ref{sec:perimeter} with the proofs of Theorems~\ref{thm:rough}
and~\ref{thm:nowhere}.

\section{Approximation by smooth hypersurfaces at variable scales}\label{sec:geometry}

Let $\Gamma$ satisfy \eqref{eq:cassc}. We construct the approximating
hypersurfaces by smoothing the characteristic function of one component of
$\R^{n+1}\setminus\Gamma$ at a radius that varies from point to point. Whether we
need to continue smoothing at a given point depends on how much the average normal
changes there as the radius decreases.

The idea of approximating a set by planes at successively smaller scales goes back
to Reifenberg~\cite{Reif}. For quantitative results on parametrizations and for
criteria for the existence of bi-Lipschitz parametrizations,
see~\cite{DT99,DT,Toro}. Throughout this section we write $\sigma=\HH^n|_\Gamma$.
All balls are Euclidean balls in the ambient space, and all Lipschitz constants
are taken with respect to chord distance.

We use the induced metrics to take covariant derivatives and reserve $D$ for
differentiation in Euclidean coordinates. If $F$ is a smooth map, we measure its
covariant Hessian by
\[
 \|\nabla^2F(p)\|=\sup_{|v|=|w|=1}|\nabla^2F(p)[v,w]|.
\]
Here the supremum is taken over unit vectors $v,w$ tangent to the domain at $p$.
We use $c,C$ for positive constants whose values may change from one occurrence to
the next.

The parameter $\delta$ controls the distortion between successive surfaces,
while $\tau$ and $\ell$ control the decay and spatial variation of the radii.
We test the area bound in balls of relative radius $a$, enlarge the active
region using $L$ and prescribe the allowed area fraction by $\epsilon$.
Here we fix these parameters before choosing $\gamma$.
In Lemma~\ref{lem:geomquant} we check separately that the construction
also works when the parameters vary with $\gamma$ as in \eqref{eq:geopowers}.

\begin{proposition}\label{prop:geometry}
There exist constants $c_g,C_g,\delta_0>0$ depending only on $n$ with the
following property. Fix parameters satisfying
\[
 0<\delta<\delta_0,\qquad 0<a<c_g/100,\qquad
 0<\tau,\epsilon,\ell<1,\qquad L\ge1 .
\]
Suppose that $\gamma$ is sufficiently small, depending on $n$ and the parameters
just chosen. Then we can find an integer $J\ge1$, smooth embedded hypersurfaces
$M_j$, diffeomorphisms $g_j$ and smooth nonnegative functions $r_j$ such that
\[
 \begin{gathered}
 M_0,\ldots,M_J=\Gamma,\qquad
 g_j:M_j\longrightarrow M_{j+1}\quad(0\le j<J),\\
 r_j:\R^{n+1}\longrightarrow[0,\infty)\quad(0\le j\le J).
 \end{gathered}
\]
We may take $r_0$ to be a positive constant, and we have $r_J\equiv0$. We call
$O_j=M_j\cap\{r_j>0\}$ the active set at step $j$. The hypersurfaces, maps and
radii have the following properties.
\begin{enumerate}
\item The hypersurface $M_0$ is a graph of slope at most $C_g\gamma$ over an entire
plane $\Pi$. The orthogonal projection $H_0:M_0\to\Pi$ satisfies
$\|\nabla^2H_0\|\le C_g/r_0$. More generally, let $y\in O_j$ and put $r=r_j(y)$.
There is a graph over the disk of radius $2c_g r$ in the tangent plane at $y$ that
contains all of $M_j\cap B(y,c_g r)$. The slope of the graph is at most
$C_g\gamma$, and the derivatives of order $k\ge2$ of the defining function are
bounded by $C_k r^{1-k}$.
\item For each $0\le j<J$ the map $g_j$ agrees with the identity on $M_j\setminus O_j$.
If $y\in M_j$ and $z=g_j(y)$, then
\begin{equation}\label{eq:geo-step}
 |z-y|\le C_g\gamma r_j(y),\qquad
 \max\{\Lip(g_j),\Lip(g_j^{-1})\}\le 1+C_g\delta .
\end{equation}
If in addition $z\in O_{j+1}$, then
\begin{equation}\label{eq:geo-hessian}
 \|\nabla^2 g_j(y)\|+\|\nabla^2(g_j^{-1})(z)\|
 \le C_g/r_{j+1}(z).
\end{equation}

\item On $M_j$ put $r'=r_{j+1}\circ g_j$ and $A_j=g_j^{-1}(O_{j+1})=\{r'>0\}$.
Thus $A_j$ consists of the points that remain active at the next step,
pulled back to $M_j$. We have
\begin{equation}\label{eq:geo-radii}
 \begin{aligned}
 r'&\le\tau r_j,\qquad \max\{\Lip(r_j),\Lip(r')\}\le\ell,\\
 |D^k r_j|&\le C_k r_j^{1-k}\qquad(r_j>0,\ k\ge2).
 \end{aligned}
\end{equation}
The estimates for $r_j$ hold in the whole ambient space. Let $\phi$ be the inverse
of the orthogonal projection from the graph in part~\textup{(i)} onto its base
disk. Wherever $r'\circ\phi>0$, we have
\[
 |D^2(r'\circ\phi)|\le C_g/(r'\circ\phi).
\]
\item Define the enlargement of $A_j$ by
\[
 V_j=\bigcup_{u\in A_j}\big(M_j\cap B(u,Lr'(u))\big).
\]
Then $A_j\subset V_j\subset O_j$. Moreover, for every $y\in O_j$ we have
\begin{equation}\label{eq:geo-sparse}
 \HH^n\big(V_j\cap B(y,a r_j(y))\big)\le\epsilon\,(a r_j(y))^n .
\end{equation}
\end{enumerate}
Here the constants $C_k$ depend only on $n$ and $k$. We allow both the initial
radius $r_0$ and the number $J$ of steps to depend on $\Gamma$.
\end{proposition}

Lemma~\ref{lem:geolevel} gives the graph representations,
Lemma~\ref{lem:geoenv} selects the radii, and Lemma~\ref{lem:geotransition}
constructs the maps between successive surfaces. We prove the area
bound in part~\textup{(iv)} in Section~\ref{sub:packing}.
Throughout the proof of
Proposition~\ref{prop:geometry} we choose the kernels and cutoff functions once in
each dimension and assume that $0<\gamma\le\delta$. The constants $c,C$ then
depend only on $n$, and $C_k$ depends only on $n,k$.

\subsection{Area bounds and separation by approximating planes}
\label{sub:area}
By the Jordan--Brouwer separation theorem the smooth compactification of $\Gamma$
separates $\mathbb S^{n+1}$ into two components. After a rigid motion we may
assume that $\Gamma$ lies in a slab of finite width about $\Pi=\R^n\times\{0\}$.
Moreover, outside a sufficiently large cylinder the surface is a single graph
whose slope tends to zero at infinity.

To see this, choose the origin off $\Gamma$ and invert about it. Near the point corresponding to
infinity we can write the inverted surface as a graph $(u,h(u))$, where $h(0)=0$
and $Dh(0)=0$. Hence $h(u)=O(|u|^2)$ and $Dh(u)=O(|u|)$. On inverting again we
obtain $u/(|u|^2+h(u)^2)$ for the horizontal coordinate. Along each ray in the
$u$-plane, the radial derivative of the length of this horizontal coordinate is
$-|u|^{-2}+O(1)$. This proves that the graph is single valued outside a
sufficiently large cylinder. In fact, writing $\widehat u=u/|u|$, we have
\[
 D_u\!\left(\frac{u}{|u|^2+h(u)^2}\right)
 =|u|^{-2}(I-2\widehat u\otimes\widehat u)+O(1).
\]
Since the matrix in parentheses is an orthogonal reflection, the inverse
differential has norm $O(|u|^2)$. The height $h(u)/(|u|^2+h(u)^2)$ is bounded,
and its derivative with respect to $u$ is $O(|u|^{-1})$. Combining these two
derivative estimates gives a slope of order $|u|$. Since the rest of the
surface is compact, the whole surface lies in a slab of finite width.

It follows in particular that the unit normal is uniformly continuous with respect
to the ambient distance. We use this uniform continuity to choose $s_*$ in the stopping rule.

Let $\Omega$ be the component containing the region below
the slab, and choose $\nu$ to be its outer normal. A vertical line through the
graph outside the cylinder meets the surface only once. Thus the region above the
slab lies in the other component.

For $p\in\Gamma$ put $B_s=B(p,s)$ and $e(p,s)=\bar\nu_{p,s}/|\bar\nu_{p,s}|$. It
follows from \eqref{eq:cassc} and the identity $|\nu|=1$ that
\begin{equation}\label{eq:geo-slab}
 \begin{aligned}
& |\bar\nu_{p,s}|\ge 1-\gamma,\qquad
 \int_{B_s}|\nu-e(p,s)|\dd\sigma\le2\gamma\sigma(B_s),\\
 &|\langle z-p,e(p,s)\rangle|\le2\gamma s\qquad(z\in\Gamma\cap B_s).
 \end{aligned}
\end{equation}
Indeed, averaging $1\le|\nu-\bar\nu_{p,s}|+|\bar\nu_{p,s}|$ gives the first
inequality. In particular, $|e(p,s)-\bar\nu_{p,s}|\le\gamma$, and the other two
inequalities follow by the triangle inequality.

\begin{lemma}\label{lem:geoarea}
Let $p\in\Gamma$ and $s>0$. Then the two caps
\[
 \{z\in B_s:\ \pm\langle z-p,e(p,s)\rangle>2\gamma s\}
\]
are contained in $\R^{n+1}\setminus\overline\Omega$ and $\Omega$, respectively.
Moreover,
\begin{equation}\label{eq:area}
 c s^n\le\sigma(B(p,s))\le C s^n\qquad(p\in\Gamma,\ s>0).
\end{equation}
If $p,q\in\Gamma$, then
\begin{equation}\label{eq:geo-angle}
 B(p,s)\subset B(q,R)\quad\Longrightarrow\quad
 |e(p,s)-e(q,R)|\le C\gamma (R/s)^n .
\end{equation}
\end{lemma}

\begin{proof}
After proving the upper area bound at all scales, we use separation at
scale $s$ to obtain the lower bound there and separation at scale $2s$.

For almost every $s$ the divergence theorem applied to constant vector fields on
$\Omega\cap B_s$ gives
\[
 (1-\gamma)\sigma(B_s)
 \le\left|\int_{B_s}\nu\dd\sigma\right|
 \le\HH^n(\partial B_s)\le C s^n .
\]
Here and in what follows we use the divergence theorem and the area formula as
stated in~\cite{EG}. By monotonicity the upper bound holds for every $s$.

Fix $p$. By writing the surface locally as a graph over its tangent plane, we see
that for all sufficiently small $s$ the points $p\pm(s/2)e(p,s)$ lie outside and
inside $\Omega$, respectively. Suppose that this is the case for a given $s$. Each
of the two open caps of $B_s$ defined by $|\langle z-p,e(p,s)\rangle|>2\gamma s$
is connected and disjoint from $\Gamma$. Hence each cap lies entirely on the side
containing the corresponding point. In particular, every segment with endpoints
$p+u\pm(s/2)e(p,s)$, where $u\perp e(p,s)$ and $|u|<s/2$, meets $\Gamma$ in $B_s$.
Projecting orthogonally onto the disk swept out by the midpoints of these segments
and applying the area formula, we get $\sigma(B_s)\ge c s^n$. Comparing $e(p,2s)$
and $e(p,s)$ with $\nu$ on $B_s$ and applying \eqref{eq:geo-slab}, we obtain
\[
 |e(p,2s)-e(p,s)|\le2\gamma\big(1+\sigma(B_{2s})/\sigma(B_s)\big)\le C\gamma .
\]
If $\gamma$ is sufficiently small, the signed heights of $p\pm(s/2)e(p,s)$ in the
direction $e(p,2s)$ have opposite signs, and their absolute values are at least
$s/4>4\gamma s$. Thus the two caps at scale $2s$ lie on the prescribed sides.
Starting at scale $s/2^k$ with $k$ sufficiently large and repeating this argument
proves both the assertion about the caps and \eqref{eq:area} for every $s>0$.

Finally, suppose that $B(p,s)\subset B(q,R)$. We estimate the difference of the
two average directions by first comparing each of them with $\nu(z)$ and then
integrating over $B(p,s)$. By \eqref{eq:geo-slab} we obtain
\[
 |e(p,s)-e(q,R)|\le 2\gamma\left(1+\frac{\sigma(B(q,R))}{\sigma(B(p,s))}\right).
\]
The estimate \eqref{eq:geo-angle} now follows from \eqref{eq:area}.
\end{proof}

\subsection{Smoothing at a prescribed radius}
\label{sub:smoothing}

By Lemma~\ref{lem:geoarea}, the symmetric difference of
$\Omega$ and the half-space $\{z:\langle z-p,e(p,s)\rangle<0\}$ is contained,
inside $B_s$, in a slab of thickness $4\gamma s$. Fix a nonnegative radial
$C^\infty$ function $\varphi$ of integral one, supported in the closed unit ball
and positive in the open unit ball of $\R^{n+1}$. For $s>0$ put
\[
 \varphi_s(y)=s^{-n-1}\varphi(y/s),\qquad
 f(y,s)=\tfrac12-(\mathbf{1}_{\Omega}*\varphi_s)(y),\qquad
 \Sigma_s=\{y:f(y,s)=0\}.
\]
Fix constants $A_k>0$ for $k\ge2$. Suppose that $\rho$ is a smooth nonnegative
function on the ambient space such that
\[
 \Lip(\rho)\le1/100,\qquad
 |D^k\rho|\le A_k\rho^{1-k}\quad\text{where }\rho>0,\ k\ge2.
\]
We define
\[
 M[\rho]=\{y:\rho(y)>0,\ f(y,\rho(y))=0\}
 \ \cup\ \{y\in\Gamma:\rho(y)=0\}.
\]
At points where $\rho>0$ we use the sign of $f(y,\rho(y))$ to distinguish the two
sides, taking the positive side to be the exterior. Where $\rho=0$ and
$y\notin\Gamma$ we keep the original choice of sides. The two conventions agree in
a neighborhood of any such point $y$. Indeed, if $\dist(y,\Gamma)>\rho(y)$, the
ball on which the kernel is supported lies entirely on one side of $\Gamma$.

\begin{lemma}\label{lem:geolevel}
The set $M[\rho]$ is a smooth embedded hypersurface and is closed in $\R^{n+1}$.
It is tangent to $\Gamma$ at every point of $\Gamma\cap\{\rho=0\}$ and has the
same orientation there. If $y\in M[\rho]$ and $\rho(y)>0$, the local graph
estimates of Proposition~\ref{prop:geometry}\textup{(i)} hold with $r=\rho(y)$,
except that we use $C(n,k,A_2,\ldots,A_k)r^{1-k}$ as the bound for the derivative
of order $k$ of the graph function, $k\ge2$. The radius of the base disk is at
least a fixed multiple of $r$. Neither this multiple nor the constant in the slope
bound depends on the $A_k$. The two surfaces satisfy
\begin{equation}\label{eq:geo-close}
 \dist(y,\Gamma)\le C\gamma\rho(y)\quad(y\in M[\rho]),\qquad
 \dist(p,M[\rho])\le C\gamma\rho(p)\quad(p\in\Gamma).
\end{equation}
If the radius is a sufficiently large constant $r_0$, then
$M[r_0]$ also satisfies the global graph and projection estimates in~\textup{(i)}.
\end{lemma}

\begin{proof}
\textit{Positive radii.}\enspace
Fix $p\in\Gamma$ and $r>0$, and let $v=e(p,8r)$. If we replace the domain by the
half-space with boundary through $p$ and outer normal $v$, the function $f(y,s)$
becomes $\Phi(\langle
y-p,v\rangle/s)$, where
\[
 \Phi(t)=\tfrac12-\int_{\{w_{n+1}>t\}}\varphi(w)\dd w .
\]
The function $\Phi$ is odd and strictly increasing on $(-1,1)$, and $\Phi'(0)>0$.
Suppose that $|y-p|\le3r$ and $r/2\le s\le2r$. The support of the kernel then lies
in $B(p,8r)$. In this ball the two characteristic functions differ on a set of
volume at most $C\gamma r^{n+1}$. Keeping $v$ fixed and using the bound
$|D_{y,s}^k\varphi_s(y-x)|\le
C_k r^{-n-1-k}$, we obtain
\begin{equation}\label{eq:geo-convolution}
 \left|D_{y,s}^k\left(f(y,s)-
 \Phi\left(\frac{\langle y-p,v\rangle}{s}\right)\right)\right|
 \le C_k\gamma r^{-k}\qquad(k\ge0).
\end{equation}
At any zero of $f$ in this range we have $|\langle y-p,v\rangle|\le C\gamma r$ by
the estimate for $k=0$. Differentiation of the half-space expression with respect
to $s$ introduces the factor $-\langle y-p,v\rangle/s^2$. Hence at every such zero
we have
\begin{equation}\label{eq:speed}
 \begin{aligned}
 \nabla_y f(y,s)&=\frac{\Phi'(0)}s v+O(\gamma/s),\\
 |\nabla_y f(y,s)|&\ge c/s,\qquad
 |\partial_s f(y,s)|\le C\gamma/s .
 \end{aligned}
\end{equation}
Every point of $\Sigma_s$ lies within distance $s$ of $\Gamma$. Thus, by taking
$r=s$ and choosing $p$ to be a nearest point, we obtain the last two estimates on
all of $\Sigma_s$.

Put $P(z)=(z,\rho(z))$. At a zero with $s=\rho(y)>0$ we have
\[
 D(f\circ P)(y)=D_yf(P(y))+\partial_s f(P(y))D\rho(y).
\]
By \eqref{eq:speed} the term added to $\nabla_y f(y,s)$ is
$\partial_s f(y,s)\nabla\rho(y)=O(\gamma/s)$. Thus the norm of the
differential is still bounded below by $c/s$ for small $\gamma$.
For $|z-p|\le3r$ and $r/2\le\rho(z)\le2r$ we have $|DP|\le C$
and $|D^qP|\le 2^{q-1}A_q r^{1-q}$ for $q\ge2$. Combining the kernel estimates
$|D^m f(P(z))|\le C_m r^{-m}$ with the chain rule gives, for $k\ge2$,
\[
 \begin{aligned}
 |D^k(f\circ P)(z)|
 &\le C_k\sum_{m=1}^{k}|D^m f(P(z))|
  \sum_{\substack{q_1+\cdots+q_m=k\\ q_i\ge1}}
       \prod_{i=1}^m |D^{q_i}P(z)|\\
 &\le C(n,k,A_2,\ldots,A_k)\sum_{m=1}^k r^{-m}r^{m-k}
 \le C(n,k,A_2,\ldots,A_k)r^{-k}.
 \end{aligned}
\]
In particular, $D^2(f\circ P)=D^2 f(P)[DP,DP]+\partial_s f(P)D^2\rho$.

Let $y\in M[\rho]$ and suppose that $r=\rho(y)>0$. Choose a nearest point
$p\in\Gamma$. We have $|y-p|\le r$ and $|\langle y-p,v\rangle|\le C\gamma r$.
Hence the points $y\pm C'\gamma r v$ belong to opposite caps of $B(p,8r)$ if we
choose the dimensional constant $C'$ sufficiently large. The segment joining them
must meet $\Gamma$. Conversely, let $p\in\Gamma$ and $r=\rho(p)>0$.
At $z=p\pm C'\gamma r v$ we have $\rho(z)/r=1+O(C'\gamma)$.
Since $\Phi'(0)>0$, the two values of $\Phi(\pm C'\gamma r/\rho(z))$
have opposite signs and absolute value at least $cC'\gamma$.
We first choose $C'$ large enough to dominate the error in
\eqref{eq:geo-convolution} and then take $\gamma$ small enough to stay
in this neighborhood of zero. Thus $f(z,\rho(z))$ changes sign along
the segment. If the radius vanishes, the corresponding distance is zero by
definition. This proves \eqref{eq:geo-close}.

We next prove the local graph assertion. As before, let $y\in M[\rho]$, put
$r=\rho(y)>0$ and choose a nearest point $p$. Consider the cylinder consisting of
the points $p+u+h v$ with $u\perp v$, $|u|<r/2$ and $|h|<r/2$. Throughout this
cylinder the radius belongs to $[r/2,2r]$. On each vertical segment the function
$f\circ P$ has opposite signs at $h=\pm r/2$. At every zero its derivative in the
direction $v$ is at least $c/r$ by \eqref{eq:speed} and the chain rule estimate
above. Each segment therefore contains exactly one zero, since at every zero the
function changes sign in the same direction. The normal to the resulting graph
differs from $v$ by at most $C\gamma$.

Let $h=h(u)$ be the height of the unique zero on the segment over $u$. For
$k\ge2$, differentiate $(f\circ P)(p+u+h(u)v)=0$ $k$ times. The only term
containing $D^kh$ is $\partial_v(f\circ P)D^kh$. All other terms contain a
derivative of $f\circ P$ of order $m\ge2$ and a product of $m$ derivatives of the
graph parametrization whose orders add up to $k$. By induction, for each $m$ the
sum of these terms is bounded by $C(n,k,A_2,\ldots,A_k)r^{-m}r^{m-k}$. Dividing by
$\partial_v(f\circ P)\ge c/r$ gives $|D^kh|\le C(n,k,A_2,\ldots,A_k)r^{1-k}$.

Since $|y-p|\le C\gamma r$, we may now take the tangent plane at $y$ as the base
plane and shrink the cylinder by a fixed dimensional factor. This gives the graph
over the disk in Proposition~\ref{prop:geometry}\textup{(i)}. Indeed, after
identifying the two planes by fixed orthonormal coordinates, the differential of
the projection of the first graph onto the tangent plane differs from a fixed
isometry by at most $C\gamma$. Integrating the difference along segments
shows that projection changes distances in the base disk by factors
between $1-C\gamma$ and $1+C\gamma$. The horizontal coordinate of $y$
has length at most $C\gamma r$. Hence the projected boundary of a slightly
smaller closed disk stays at distance at least $c'r$ from the projection
of $y$. Since projection is open on the interior and the closed disk is
compact, its image contains the disk of radius $c'r$ about this point.
We take $2c_g<c'$.
The new vertical direction differs from $v$ by at most $C\gamma$. The derivative
in this direction is therefore still at least $c/r$, and the preceding induction
applies to the new graph as well.

\textit{The zero-radius set.}\enspace
The preceding estimates for the derivatives deteriorate as $r\downarrow0$. We
therefore give a separate argument for smoothness at points where the radius
vanishes.

Near a point of $\Gamma\cap\{\rho=0\}$ we use tubular coordinates $y=p+h\nu(p)$,
as in~\cite{LeeSM}. On a small patch choose orthonormal frames that vary smoothly
with the base point. In the resulting coordinates centered at $p$, the graph
$v=g_p(z)$ over the tangent plane depends smoothly on $p$, and $g_p(0)=Dg_p(0)=0$.
For $y=p+s b\nu(p)$, $|b|\le1$ and all sufficiently small $s>0$, the variables
$(z,v)$ in the convolution satisfy
\[
 y-s(z,v)\in\Omega\quad\Longleftrightarrow\quad
 v>b-g_p(-sz)/s .
\]
By Taylor's formula,
\[
 \frac{g_p(-sz)}{s}=s\int_0^1(1-t)D^2g_p(-tsz)[z,z]\dd t .
\]
Consequently the quotient extends smoothly to $s=0$, where it vanishes. It follows
that $f(p+s b\nu(p),s)$ extends smoothly as a function of $(p,b,s)$ and takes the
value $\Phi(b)$ when $s=0$. The convergence is uniform for $|b|\le1$ and for $p$
in a smaller compact patch.

All nearby zeros enter the neighborhood in which the implicit function
theorem applies. Indeed, the support of the kernel and the nearest point
property give $|h|\le s$. On $|b|\le1$ the convergence to $\Phi$ is uniform,
and $\Phi$ has its only zero at the origin. Thus $h/s\to0$ uniformly over
these zeros as $s\downarrow0$.

At $b=s=0$ the derivative with respect to $b$ is $\Phi'(0)>0$. Thus the zero
has height $h=s b(p,s)$, where $b$ is smooth and $b(p,0)=0$.

Substituting $s=\rho(y)$, we obtain the local defining function
\[
 h-\rho(p+h\nu(p))\,b\big(p,\rho(p+h\nu(p))\big).
\]
At points of zero radius its derivative with respect to $h$ is one, and its
differential agrees with that of $h$. The positive side is the exterior specified
above. Indeed, for small $s>0$, the function $f(\cdot,s)$ is positive above its
unique local zero and negative below it. This proves the smoothness of $M[\rho]$
and shows that its normal at points of zero radius is $\nu$. Closedness follows
from continuity where the radius is positive and from \eqref{eq:geo-close} where
it vanishes.

\textit{A constant radius.}\enspace
Choose $r_0$ so large that the slab about $\Pi$ has width less than $\gamma r_0$.
In each ball of radius $r_0$ the symmetric difference of $\Omega$ and the lower
half-space then has volume at most $C\gamma r_0^{n+1}$. Measuring the last
coordinate $y_{n+1}$ from $\Pi$, we obtain
\[
 |D_y^k(f(y,r_0)-\Phi(y_{n+1}/r_0))|
 \le C_k\gamma r_0^{-k}\qquad(k\ge0).
\]
Along each vertical line the function goes from negative to positive values. Since
its derivative is positive at every zero, it vanishes exactly once on the line.
Thus $M_0=M[r_0]$ is a global graph of slope at most $C\gamma$, and its second
fundamental form is bounded by $C/r_0$. The covariant Hessian of the restriction
of a linear projection is obtained by applying the projection to the second
fundamental form. This gives the required estimate for $H_0$.
\end{proof}

\subsection{Stopping scales and the choice of the next radius}

We construct the next radius by smoothing the supremum of a family of
cones, one for each stopping pair defined below.

Choose the slope $\lambda_g>0$ of the cones so that $10\lambda_g\le1/100$,
$100L\lambda_g<1$ and $20\lambda_g\le\ell$. Set $D=1/\lambda_g+6L$ and choose
$b>0$ sufficiently small compared with both $\tau$ and $a/D$. We make these
choices before choosing $\gamma$. Since $\nu$ is uniformly continuous on $\Gamma$,
we can find $s_*>0$ such that
\[
 |e(p,s)-\nu(p)|<\delta/20
 \qquad(p\in\Gamma,\ 0<s\le10s_*).
\]
Given $r_j$ and $M_j=M[r_j]$, we say that $(p,t)$ is a \emph{stopping pair} if
\begin{equation}\label{eq:geo-stop}
 p\in\Gamma,\qquad s_*\le t\le r_j(p),\qquad
 |e(p,t)-e(p,r_j(p))|>\delta .
\end{equation}
We denote the collection of these pairs by $\mathcal S_j$.
A stopping pair prevents the next radius from falling below $t/2$ at $p$.
If there are no stopping pairs, we take the next radius identically zero.

\begin{lemma}\label{lem:geoenv}
Suppose that $\Lip(r_j)\le10\lambda_g$. Then there exists a smooth nonnegative
function $r_{j+1}$ such that $\Lip(r_{j+1})\le10\lambda_g$, the ambient derivative
estimates in \eqref{eq:geo-radii} hold, and
\begin{equation}\label{eq:geo-envelope}
 r_{j+1}\le3b r_j,\qquad r_{j+1}(p)\ge t/2
 \qquad ((p,t)\in\mathcal S_j).
\end{equation}
Moreover, whenever $r_{j+1}(w)>0$ we can find $(p,t)\in\mathcal S_j$ such that
\begin{equation}\label{eq:geo-cone}
 |w-p|<t/\lambda_g,\qquad r_{j+1}(w)\le3t .
\end{equation}
\end{lemma}

\begin{proof}
By \eqref{eq:geo-angle}, every $(p,t)\in\mathcal S_j$ satisfies $t<b r_j(p)$
provided that $C\gamma b^{-n}<\delta/2$. Define
\[
 R(y)=\sup_{(p,t)\in\mathcal S_j}\big(t-\lambda_g|y-p|\big)_+ ,
\]
where we take the supremum to be zero if the family is empty. The supremum has
Lipschitz constant at most $\lambda_g$. If $\Lip(r_j)\le10\lambda_g$ and
$|y-p|<t/\lambda_g$, then $t<b(r_j(y)+10t)$. It follows that $0\le R(y)\le2b r_j(y)$ as long as $b\le1/20$.

To smooth the supremum, let $s=s(y)$ be the unique nonnegative solution of
\[
 s=\int_{\R^{n+1}} R(y-su)\varphi(u)\dd u .
\]
For fixed $y$ the right-hand side is a contraction in $s$ with Lipschitz constant
at most $\lambda_g$. Comparing it with $R(y)$ gives the first estimate below, and
comparing the equations at two points gives the second.
\[
 \frac{R}{1+\lambda_g}\le s\le\frac{R}{1-\lambda_g},
 \qquad \Lip(s)\le\frac{\lambda_g}{1-\lambda_g}.
\]
For $s>0$ the right hand side of the equation is the smooth function
$(R*\varphi_s)(y)$. Every derivative of positive order of the kernel with respect
to $(y,s)$ has integral zero. Thus after differentiating under the integral sign
we may subtract the constant $R(y)$ from the function being convolved. Since $R$
is $\lambda_g$-Lipschitz, the derivatives of $(R*\varphi_s)(y)$ of order $k\ge1$
in $(y,s)$ are bounded by $C_k\lambda_g s^{1-k}$.

Write $F(y,s)=(R*\varphi_s)(y)$. Since $1-F_s\ge1-\lambda_g>0$,
the implicit function theorem gives smoothness wherever $s>0$. For example,
\[
 (1-F_s)D^2s[\xi,\eta]
 =D^2F[(\xi,Ds\,\xi),(\eta,Ds\,\eta)]
\]
at $(y,s(y))$. Inductively, $|D^k s(y)|\le C_k\lambda_g s(y)^{1-k}$.
Indeed, the term of highest order on the left is $(1-F_s)D^ks$. In
each remaining term an outer
derivative of order $m$ contributes a factor $s^{1-m}$, while the product of the
inner derivatives is bounded by $C_k s^{m-k}$.

So far $s$ is smooth only on its positive set. We cut it off near zero.
Since $t\ge s_*$ at a stopping pair, the cutoff can leave the required
lower bound unchanged.
Choose a smooth nonnegative function $\xi$ on $[0,\infty)$ that vanishes on
$[0,1/8]$ and agrees with the identity on $[1/2,\infty)$. We require in addition
that $0\le\xi(u)\le u$ and $|\xi'|\le4$. Put
\[
 r_{j+1}(y)=s_*\xi\big(s(y)/s_*\big).
\]
This function vanishes in a neighborhood of the set where $s=0$, so it is smooth
there as well. We have $\Lip(r_{j+1})\le10\lambda_g$, and the ambient derivative
estimates in \eqref{eq:geo-radii} follow from the chain rule. Indeed, in the
transition region $s$ is comparable to $s_*$ and $r_{j+1}\le s$. Hence for $k\ge2$
the bound $C_k s^{1-k}$ implies the desired estimate.

The inequalities $r_{j+1}\le s\le R/(1-\lambda_g)$ and $R\le2b r_j$ give
$r_{j+1}\le3b
r_j$. If $(p,t)$ is a stopping pair, then $s(p)\ge t/(1+\lambda_g)>s_*/2$. Thus
$r_{j+1}(p)=s(p)\ge t/2$, which proves \eqref{eq:geo-envelope}. Now suppose that
$r_{j+1}(w)>0$. Then $R(w)>0$, so we can choose $(p,t)\in\mathcal S_j$ for which
$t-\lambda_g|w-p|>R(w)/2$. We obtain $|w-p|<t/\lambda_g$ and $r_{j+1}(w)\le
R(w)/(1-\lambda_g)<3t$, as required in \eqref{eq:geo-cone}.
\end{proof}

To bound the derivatives of the new radius in Lemma~\ref{lem:geoenv}, we used only
the Lipschitz bound for the preceding radius. Thus we can choose $A_k=A_k(n)$ once
and use the same constants in Lemma~\ref{lem:geolevel} at every step. Starting
with the constant $r_0$ given by that lemma, we put $M_j=M[r_j]$ and construct
$r_{j+1}$ by Lemma~\ref{lem:geoenv}. Since $\sup r_j\le(3b)^j r_0$, after finitely
many steps we have $\sup r_j<s_*$. At that stage there are no stopping pairs, and
the next radius is identically zero. Hence $M_J=\Gamma$ for some finite $J$.

\subsection{Nearest point projection between successive hypersurfaces}

We next show how the stopping rule controls the angle between the normals to
successive hypersurfaces. We shall need this control also at points where the
smaller radius vanishes.

\begin{lemma}\label{lem:geotransition}
For each $0\le j<J$ the nearest point projection $\pi_j:M_{j+1}\to M_j$ is well
defined and is a diffeomorphism. Its inverse $g_j$ has properties \textup{(ii)}
and \textup{(iii)} of Proposition~\ref{prop:geometry}.
\end{lemma}

\begin{proof}
Give $M_j$ the orientation specified above and denote its outer unit normal by
$\nu_j$. Fix $y\in M_j$ with $r=r_j(y)>0$. Choose a nearest point $p_0\in\Gamma$
on the original surface and put $v=e(p_0,8r)$. We first compare the normals in
$B(y,cr)$, where $c>0$ is a sufficiently small dimensional constant. For $z\in M_{j+1}\cap B(y,cr)$ choose a nearest point $p$ on the original surface and set
$u=r_{j+1}(z)$. By \eqref{eq:geo-close}, \eqref{eq:geo-envelope} and the Lipschitz
estimates in the ambient space we have
\begin{equation}\label{eq:geo-near}
 \begin{aligned}
 u&\le 3b(r+10\lambda_g cr)\le4br,\qquad |z-p|\le C\gamma u,\\
 r/2&< r_j(p)<2r,\qquad r_{j+1}(p)\le(1+C\gamma)u .
 \end{aligned}
\end{equation}
If $b$ is small, then $8u\le r_j(p)$. We claim that no pair $(p,t)$ with
$\max\{8u,s_*\}\le t\le r_j(p)$ is a stopping pair. Otherwise
\eqref{eq:geo-envelope} would imply $r_{j+1}(p)\ge t/2\ge4u$, contrary to
\eqref{eq:geo-near}. Here we use the fact that $t/2>0$ even when $u=0$.

If $8u<s_*$, we estimate the difference between $e(p,8u)$ and
$e(p,\min\{s_*,r_j(p)\})$ by using $\nu(p)$ as an intermediate direction. By our
choice of $s_*$ the error is at most $\delta/10$. Thus, with the convention
$e(p,0)=\nu(p)$, we have
\[
 |e(p,8u)-e(p,r_j(p))|\le2\delta .
\]
Since $B(p,r_j(p))\subset B(p_0,8r)$ and the ratio of the radii is bounded, we can
apply \eqref{eq:geo-angle}. For $u>0$ we combine this bound with the estimates for
the normals to the level sets. For $u=0$ we use the tangency of $M_{j+1}$ to
$\Gamma$ at $z$. In both cases we obtain
\begin{equation}\label{eq:geo-normal}
 |\nu_{j+1}(z)-v|\le C(\delta+\gamma),\qquad
 |\nu_j(y)-v|\le C\gamma .
\end{equation}
We also have $|\langle z-p_0,v\rangle|\le C\gamma r$. To see this, first pass from
$z$ to $p$ and then apply \eqref{eq:geo-slab} at $p_0$.

Consider the normal segment $y+h\nu_j(y)$, $|h|\le cr/2$. The heights of its
endpoints above the reference plane through $p_0$ have opposite signs and absolute
value at least $cr/3$. On the entire segment the next radius is at most $4br$. If
$4b<c/12$ and $\gamma$ is sufficiently small, the balls supporting the kernels at
the two endpoints lie in opposite caps of $B(p_0,8r)$. The endpoints are on the
same prescribed sides when the radius vanishes. Off $M_{j+1}$ the side
is locally constant, including across the zero set of the radius by the side
convention in Section~2.2. Hence the segment meets $M_{j+1}$.
At each intersection, \eqref{eq:geo-normal} shows that
$\nu_j(y)\cdot\nu_{j+1}(z)>1/2$. Thus each crossing is from the interior to the
exterior. By the local defining function constructed above this holds also at
points of zero radius. Consequently the intersection is unique.

Write $g_j(y)=y+h\nu_j(y)$ for this point. Applying the height estimate to both
$y$ and $g_j(y)$ gives $|h|\le
C\gamma r$. If $r_j(y)=0$, we set $g_j(y)=y$, which lies on both surfaces by
\eqref{eq:geo-envelope}. The following estimate shows that the old radius $r_j$ is
either positive at both corresponding points or zero at both.
\[
 r_j(g_j(y))\ge(1-10\lambda_g C\gamma)r_j(y).
\]

We now verify that every $z\in M_{j+1}$ with $r_j(z)>0$ is obtained in this way.
If $p$ is a nearest point on $\Gamma$, then $|z-p|\le C\gamma r_{j+1}(z)$ and
$r_j(p)\le2r_j(z)$. Another application of \eqref{eq:geo-close} gives
$\dist(z,M_j)\le C\gamma r_j(z)$. Since the preceding hypersurface is closed,
there exists a nearest point $y_*$ on $M_j$. We have $r_j(y_*)\asymp r_j(z)$ and
$z-y_*\perp
T_{y_*}M_j$. The uniqueness of the intersection on the short normal segment
therefore gives $g_j(y_*)=z$.

It remains to rule out two distinct base points for the same $z$.
Put
$r_*=r_j(y_*)$. In the graph coordinates $\phi$ over the tangent plane at $y_*$
consider the normal coordinate map
\[
 \Theta(u,h)=\phi(u)+h\nu_j(\phi(u)),\qquad
 |u|<c' r_*,\quad |h|<c' r_* .
\]
Its differential at $(0,0)$ is orthogonal. By the second derivative estimate for
the graph, the differential on the whole convex cylinder differs from this fixed
matrix by at most $C c'$. Choose $c'$ so small that $C c'<1/2$. Integrating along
segments shows that the map is injective and that the norm of the inverse
differential is at most two.

If $y$ satisfies $g_j(y)=z$, then $|y-z|\le C\gamma r_j(y)$ and, by the ambient
Lipschitz estimate, $r_j(y)\asymp r_j(z)$. In particular, $|y-y_*|\le C\gamma r_*$. Thus, for sufficiently small $\gamma$, every possible preimage lies in the
same coordinate cylinder. Injectivity in this cylinder proves uniqueness.

The differential of the local tubular projection $\pi_j^{\rm amb}$ has kernel
$\R\nu_j(y_*)$ at $z$. By \eqref{eq:geo-normal} we have
$\nu_j(y_*)\cdot\nu_{j+1}(z)>1/2$. Hence the restriction of the tubular projection
to $M_{j+1}$ is a local diffeomorphism. Nearby points still belong to the short
normal segments considered above, so uniqueness shows that this restriction is the
nearest point projection $\pi_j=g_j^{-1}$.

At a point where $r_j=0$ both hypersurfaces are tangent to $\Gamma$. The
restriction of the local tubular projection is therefore again a local
diffeomorphism. It agrees with $\pi_j$ in a neighborhood of the point, since
$|z-\pi_j(z)|\le C\gamma r_j(z)$ tends to zero as we approach it.

We compute the differential of the projection to prove \eqref{eq:geo-hessian}.
At a point $z=y+h\nu_j(y)$ with $r=r_j(y)>0$ we obtain by differentiation
\begin{equation}\label{eq:geo-projection}
 D\pi_j^{\rm amb}(z)=(I+hD\nu_j(y))^{-1}P_{T_yM_j}.
\end{equation}
Here the inverse is taken on $T_yM_j$. If $w\in T_yM_j$ and $w'=Dg_j(y)w$, then
\eqref{eq:geo-normal} and \eqref{eq:geo-projection} give
\[
 |P_{T_yM_j}w'-w|\le |h|\,\|D\nu_j(y)\|\,|w|\le C\gamma|w|,
 \qquad |\langle w',\nu_j(y)\rangle|\le C\delta|w'|.
\]
Since $\gamma\le\delta$ and $\delta$ is small, it follows that
\[
 |Dg_j(y)w-w|\le C\delta |w| .
\]
The same estimate holds when $r_j(y)=0$, since the differential is then the
identity on the common tangent space. In particular, the norms of the two tangent
differentials are at most $1+C\delta$.

Suppose that $r=r_j(y)>0$. The estimates for the graph up to order three give
$\|D^k(\nu_j\circ\phi)\|\le C r^{-k}$ for $k=1,2$. Consequently,
\[
 \|D^2\Theta\|\le C(r^{-1}+|h|r^{-2})\le C/r,\qquad
 \|D\Theta^{-1}\|\le 2 .
\]
Differentiating $\Theta\circ\Theta^{-1}=\id$ twice, we obtain at $z$
\[
 D^2\Theta^{-1}[v,w]
 =-D\Theta^{-1}D^2\Theta[D\Theta^{-1}v,D\Theta^{-1}w],
\]
where we evaluate $D^2\Theta$ at $\Theta^{-1}(z)$. Since the tubular projection is
the composition of $\Theta^{-1}$ with $(u,h)\mapsto\phi(u)$, we have
$\|D^2\pi_j^{\rm amb}(z)\|\le C/r$. For $v,w\in T_zM_{j+1}$ the Gauss formula
gives
\[
 \nabla^2(g_j^{-1})[v,w]
 =P_{T_yM_j}\bigl(D^2\pi_j^{\rm amb}[v,w]
   +D\pi_j^{\rm amb}\,\mathrm{II}_{M_{j+1}}[v,w]\bigr),
\]
where $\mathrm{II}$ denotes the vector-valued second fundamental form. Hence, if
$z\in O_{j+1}$, then
\[
 \|\nabla^2(g_j^{-1})(z)\|\le C/r+C/r_{j+1}(z)\le C'/r_{j+1}(z).
\]
By the covariant chain rule applied to $g_j^{-1}\circ g_j=\id$, we have
$\|\nabla^2g_j(y)\|\le\|Dg_j(y)\|^3\|\nabla^2(g_j^{-1})(z)\|$. This proves
\eqref{eq:geo-hessian}.

We pass from tangent vectors to chords to finish \eqref{eq:geo-step}. If $|y-y'|\ge c'\max\{r_j(y),r_j(y')\}$,
the estimates for the displacements of the two endpoints give
\[
 |(g_j(y)-g_j(y'))-(y-y')|\le (2C\gamma/c')|y-y'|.
\]
Otherwise, after decreasing $c'$ if necessary, we can use one local graph for both
points, centered at the point with the larger radius. The lift of the segment
joining their projections has length at most $2|y-y'|$. Integrating the bound for
$Dg_j-I$ along this lift gives the preceding inequality with $C\delta$ in place of
$2C\gamma/c'$. Thus in both cases we have
\[
 (1-C\delta)|y-y'|\le |g_j(y)-g_j(y')|\le(1+C\delta)|y-y'|.
\]
If $C\delta\le1/2$, then $(1-C\delta)^{-1}\le1+2C\delta$. This proves
\eqref{eq:geo-step}.

We turn to the radius estimates in \eqref{eq:geo-radii}.
Put $r'=r_{j+1}\circ g_j$. Combining \eqref{eq:geo-envelope} with the displacement
estimate gives
\[
 \Lip(r')\le20\lambda_g,\qquad
 r'(y)\le3b r_j(g_j(y))\le4b r_j(y)\le\tau r_j(y).
\]
In the graph chart $\phi$ at $y$ the function $r_j\circ\phi$ is comparable to
$r_j(y)$. Regard $P=g_j\circ\phi$ as a map into the ambient Euclidean space. Its
first derivative is bounded, and wherever $r'\circ\phi>0$ its second derivative
satisfies
\[
 |D^2P|\le C\big((r_j\circ\phi)^{-1}+(r'\circ\phi)^{-1}\big)
 \le C'/(r'\circ\phi).
\]
Indeed, let $P_T$ denote orthogonal projection onto $T_{\phi(u)}M_j$.
Resolving the ordinary derivatives into tangential and normal parts gives
\[
 D^2P=(\nabla^2g_j)[D\phi,D\phi]+Dg_j(P_T D^2\phi)
                 +\mathrm{II}_{M_{j+1}}[DP,DP],
\]
where $\mathrm{II}$ is the vector-valued second fundamental form.
The first term is controlled by \eqref{eq:geo-hessian}, the second by the
graph estimate on $M_j$, and the third by the curvature bound on $M_{j+1}$.
The ordinary chain rule now gives
\[
 |D^2(r'\circ\phi)|
 \le |D^2r_{j+1}(P)|\,\|DP\|^2
       +|Dr_{j+1}(P)|\,|D^2P|
 \le \frac C{r'\circ\phi}.
 \qedhere
\]
\end{proof}

\subsection{Area of the region that remains active}
\label{sub:packing}

\begin{proof}[Proof of Proposition~\ref{prop:geometry}]
In view of Lemmas~\ref{lem:geolevel}--\ref{lem:geotransition} it remains to prove
part~\textup{(iv)}. Fix $j<J$ and put $r'=r_{j+1}\circ g_j$ and $A_j=\{r'>0\}\subset M_j$. If $x\in M_j\cap B(u,Lr'(u))$ for some $u\in A_j$, then
\[
 r_j(x)\ge r_j(u)-10\lambda_g Lr'(u)
 \ge (1-40\lambda_g Lb)r_j(u)>0 .
\]
This proves that $A_j\subset V_j\subset O_j$.

Fix $y\in O_j$ and let $r=r_j(y)$. Choose a nearest point $p_0\in\Gamma$ and put
$v=e(p_0,8r)$. For $x\in V_j\cap B(y,ar)$ choose $u\in A_j$ with $x\in B(u,Lr'(u))$.
At $w=g_j(u)$ we apply \eqref{eq:geo-cone} to obtain a stopping pair $(p,t)$.
Since $\Lip(g_j)\le2$, we have
\begin{equation}\label{eq:geo-enlarged}
 |p-w|<t/\lambda_g,\qquad r'(u)\le3t,\qquad
 |p-g_j(x)|\le (1/\lambda_g+6L)t=Dt .
\end{equation}
To compare the radii, we first use $r_j(x)\le(1+10\lambda_g a)r$ and the
displacement estimate to get
\[
 |p-y|\le Dt+C\gamma r+ar
 \le Db\,r_j(p)+(a+C\gamma)r .
\]
Since $|r_j(p)-r|\le10\lambda_g|p-y|$, we obtain
\[
 (1-10\lambda_gDb)|p-y|\le(Db+a+C\gamma)r .
\]
Taking $Db$ and $C\gamma$ small compared with $a$ gives $|p-y|\le2ar$.
Together with $|y-p_0|\le C\gamma r$ this gives
\[
 r/2<r_j(p)<2r,\qquad |p-p_0|\le3ar,\qquad t\le2br .
\]
By \eqref{eq:geo-angle} we have $|e(p,r_j(p))-v|\le C\gamma$. Combining the
stopping inequality with $|\bar\nu_{p,t}-e(p,t)|\le\gamma$, we conclude that
$|\bar\nu_{p,t}-v|\ge\delta/2$. Therefore, by \eqref{eq:area},
\[
 \int_{B(p,t)}|\nu-v|\dd\sigma
 \ge \sigma(B(p,t))\,|\bar\nu_{p,t}-v|
 \ge c\delta t^n .
\]

Apply the $5r$-covering lemma~\cite{Mattila} to the balls $B(p,t)$ obtained in
this way. We can select disjoint balls $B(p_i,t_i)$ so that each of the original
balls meets a selected ball with $t_i\ge t/2$. Since all the selected balls lie in
$B(p_0,8r)$, we obtain
\begin{equation}\label{eq:geo-packing}
 \sum_i t_i^n
 \le\frac{C}{\delta}\int_{B(p_0,8r)}|\nu-v|\dd\sigma
 \le C\frac{\gamma}{\delta} r^n .
\end{equation}
If the selected ball meets $B(p,t)$ and $t_i\ge t/2$, then \eqref{eq:geo-enlarged}
gives
\[
 |g_j(x)-p_i|\le Dt+t+t_i\le (2D+3)t_i\le 5Dt_i.
\]
For each selected ball consider the Borel set
\[
 S_i=M_j\cap B(y,ar)\cap
       g_j^{-1}\big(\overline B(p_i,5Dt_i)\big).
\]
The centers $p_i$ lie on $\Gamma$. Pulling the covering back by $g_j$ and
restricting it to the chart at $y$, we obtain from the preceding distance
estimate and $\Lip(g_j^{-1})\le2$ that
\[
 V_j\cap B(y,ar)\subset\bigcup_i S_i,\qquad
 \diam S_i\le 10Dt_i\Lip(g_j^{-1})\le20Dt_i .
\]
Let $\pi_y$ be the orthogonal projection onto $T_yM_j$. Since $ar<c_g r$, all the
sets $S_i$ lie on a single graph over this plane. The area formula for graphs
gives
\[
 \HH^n(S_i)\le \sqrt{1+C_g^2\gamma^2}\,\HH^n(\pi_y S_i)
       \le C(\diam S_i)^n\le C(Dt_i)^n .
\]
The selected family is at most countable. Summing and applying
\eqref{eq:geo-packing}, we obtain
\[
 \HH^n(V_j\cap B(y,ar))\le \sum_i\HH^n(S_i)
 \le CD^n\sum_i t_i^n\le CD^n\frac{\gamma}{\delta}r^n .
\]
We choose $\lambda_g$ first and then $b$ as above. Finally we take $\gamma$ so
small that all previous restrictions hold and $C D^n\gamma/\delta\le\epsilon a^n$.
This proves \eqref{eq:geo-sparse}. Only the choices of $r_0,s_*$ and the number of
steps depend on the particular surface.
\end{proof}

\subsection{Separation of scales and tangential distortion}

Besides rapid decay of the radii we need a sharper tangential estimate
than \eqref{eq:geo-step}. Indeed, $\cE^{1/4}$ is the distance in $\ell^4$
from the vector of logarithms of the singular values to the line of
constant vectors. This distance is $1$-Lipschitz. When $\cE^{1/4}\le s$,
an $O(\delta)$ change in the logarithms would give, on taking fourth
powers, only an $O(s^3\delta)=O(s^{13})$ bound for the energy error.
This need not be smaller than the gain of order $s^{22}$. The estimate
below reduces the bound to $O(s^3\delta^2)=O(s^{23})$, as shown
in Lemma~\ref{lem:propagation}.

\begin{lemma}\label{lem:geomquant}
Fix $P>10$ and $0<\epsilon<1$. There exists a constant $\alpha_g>0$ depending only
on $n$ such that, for all $s>0$ sufficiently small depending on $n,P,\epsilon$,
Proposition~\ref{prop:geometry} holds with
\begin{equation}\label{eq:geopowers}
 s=\gamma^{1/11},\qquad a=s^8,\quad\delta=s^{10},\quad\tau=e^{-\alpha_g/s}\le s^P,\quad L=1,\quad\ell=1/2 .
\end{equation}
In addition, for $0\le j<J$ the singular values of $Dg_j$ and the unit normal
$\nu_j$ to $M_j$ satisfy
\begin{equation}\label{eq:tangent}
 \max_i|\log\sigma_i(Dg_j)|\le C\delta^2,\qquad
 \|D\nu_j(y)\|\le C\gamma/r_j(y)\quad(y\in O_j).
\end{equation}
\end{lemma}

\begin{proof}
We check the smallness conditions in the proof of
Proposition~\ref{prop:geometry} that depend on the parameters.
We first replace the power bound for the change of normal by a logarithmic one.
Applying \eqref{eq:geo-angle} to successive concentric balls whose radii differ by
a factor of at most two and adding the resulting inequalities, we obtain
\begin{equation}\label{eq:dyadic}
 |e(p,t)-e(p,r)|\le C\gamma(1+\log(r/t))\quad(0<t\le r),
 \qquad e(p,r)=\bar\nu_{p,r}/|\bar\nu_{p,r}|.
\end{equation}
Keep the slope of the cones in Lemma~\ref{lem:geoenv} fixed, and denote by $C_d$
the constant in \eqref{eq:dyadic}. Choose $0<\alpha_g\le 1/(8C_d)$ and put
$b=\tau^2$. If $t\ge b r_j(p)$, $t\le r_j(p)$ and $t>0$, then
\[
 |e(p,t)-e(p,r_j(p))|
 \le C_d\gamma(1+2\alpha_g/s)
 = C_d(s+2\alpha_g)\delta\le\delta/2
\]
provided that $C_ds\le1/4$. Hence every stopping pair satisfies $t<br_j(p)$. Hence
we no longer need the condition $C\gamma b^{-n}<\delta/2$ used in the proof of
Lemma~\ref{lem:geoenv}. In particular, $r_{j+1}\circ g_j\le4br_j\le\tau r_j$.
Since $s\log(1/s)\to0$, we have $P s\log(1/s)\le\alpha_g$ for small $s$, which
gives $\tau\le s^P$. In comparing successive normals in
Lemma~\ref{lem:geotransition} we used only $\gamma=o(\delta)$, the smallness of
$b$ and the comparability of the radii in that comparison. We therefore still have
\eqref{eq:geo-step}--\eqref{eq:geo-radii}.

To check the area bound \eqref{eq:geo-sparse} separately, fix $y\in O_j$ and put $r=r_j(y)$. Let $p_0$ be a
nearest point on $\Gamma$. By \eqref{eq:geo-enlarged} and the distance estimates
that follow it, every stopping pair under consideration satisfies
\[
 |p-p_0|\le3ar,\qquad t\le2br,\qquad r/2<r_j(p)<2r .
\]
Here we have used $b=o(a)$ and $\gamma=o(a)$, keeping the slope of the cones
fixed. To avoid losing a factor $a^{-n}$ when we divide by $(ar)^n$,
we estimate the oscillation directly on $B(p_0,8ar)$. Take $v_a=e(p_0,8ar)$ as the reference normal. We first compare
$e(p,r_j(p))$ with $e(p_0,8r)$ and then sum the estimates for concentric balls.
The total error is at most $C\gamma(1+\log(1/a))=o(\delta)$. It follows that
$|\bar\nu_{p,t}-v_a|\ge\delta/2$. Since the disjoint balls selected above all lie
in $B(p_0,8ar)$, we have
\begin{equation}\label{eq:localpack}
 \sum_i t_i^n\le\frac C\delta\int_{B(p_0,8ar)}|\nu-v_a|\dd\sigma
 \le C\frac{\gamma}{\delta}(ar)^n=Cs(ar)^n .
\end{equation}
The covering argument in the proof of Proposition~\ref{prop:geometry}
now bounds the area in \eqref{eq:geo-sparse} by
$CD^ns(ar)^n\le\epsilon(ar)^n$, since $D$ and $\epsilon$ are fixed.

Fix $y\in O_j$ and put $r=r_j(y)$ and $v=e(p_0,8r)$, where $p_0$ is a nearest
point on $\Gamma$ to $y$. By \eqref{eq:geo-convolution} and the estimate
$|D^2r_j|\le C/r$ we can write a local defining function for $M_j$ in the form
\[
 F(z)=\Phi(q(z))+\mathcal R(z),\qquad
 q(z)=\frac{\langle z-p_0,v\rangle}{r_j(z)},\qquad
 |D^k\mathcal R|\le C\gamma r^{-k}\quad(0\le k\le 2).
\]
If $w\in T_yM_j$ is a unit vector, then \eqref{eq:geo-close} and
\eqref{eq:geo-normal} give $|q(y)|+|\langle w,v\rangle|\le C\gamma$.
Differentiating the identity $q r_j=\langle z-p_0,v\rangle$ in the fixed direction
$w$ at $y$, we obtain
\[
 \begin{aligned}
 rD_wq&=\langle w,v\rangle-qD_wr_j=O(\gamma),\\
 rD_w^2q&=-2D_wq\,D_wr_j-qD_w^2r_j=O(\gamma/r).
 \end{aligned}
\]
Here we used $|Dr_j|\le1/2$ and $\|D^2r_j\|\le C/r$. It follows that
\[
 |D^2F(y)[w,w]|
 \le |\Phi''(q)|(D_wq)^2+|\Phi'(q)D_w^2q|+|D_w^2\mathcal R|
 \le C\gamma/r^2 .
\]
Since $D\nu_j$ is self-adjoint on the tangent space, we obtain
\[
 \|D\nu_j(y)\|
 =\sup_{\substack{w\in T_yM_j\\|w|=1}}
 \frac{|D^2F(y)[w,w]|}{|\nabla F(y)|}
 \le C\gamma/r
\]
by \eqref{eq:speed} and the bound for $Dr_j$.

Put $z=g_j(y)=y+h\nu_j(y)$ and $w'=Dg_j(y)w$. The estimate $|h|\le C\gamma r$
gives $\|hD\nu_j(y)\|\le C\gamma^2$. On the other hand, \eqref{eq:geo-normal} and
\eqref{eq:geo-projection} imply
\[
 |w'|^2=|w+hD\nu_j(y)w|^2+|\langle w',\nu_j(y)\rangle|^2,
 \qquad |\langle w',\nu_j(y)\rangle|\le C\delta|w'|.
\]
The tangential error is $O(\gamma^2)$, and the normal error of order
$\delta$ enters the squared length only through its square. Hence
\[
 (1-C\gamma^2)|w|^2\le |w'|^2
 \le\frac{1+C\gamma^2}{1-C\delta^2}|w|^2 .
\]
Since $\gamma\le\delta$, we obtain \eqref{eq:tangent} by taking logarithms. At
points where $r_j=0$ the differential is the identity.
In particular, the error in the logarithms of the singular values is
$O(\delta^2)=O(s^{20})$ under \eqref{eq:geopowers}.
\end{proof}

\subsection{Approximation in higher codimension}\label{sub:highgeo}

We now adapt the construction to higher codimension. For $k\ge2$ we average the
projections onto the normal spaces and take the spectral projection corresponding
to the $k$ largest eigenvalues of the average.

\begin{proposition}\label{prop:highgeo}
Suppose that the hypotheses of Theorem~\ref{thm:high} hold. Then
Proposition~\ref{prop:geometry} holds for smooth $n$-manifolds
$M_j\subset\R^{n+k}$, with the radii defined on $\R^{n+k}$. We may choose the
parameters as in \eqref{eq:geopowers}. Moreover, \eqref{eq:tangent} holds if we
replace $D\nu_j$ by the second fundamental form of $M_j$. The constants may depend
on $n,k,A$ and, in the derivative estimates, also on the order of differentiation.
\end{proposition}

\begin{proof}
\textit{The defining equation.}\enspace
Let $N_x$ denote the orthogonal projection onto the normal space of $\Gamma$ at
$x$, and put $N(p,0)=N_p$. Suppose that $0<t\le R$ and $B(p,t)\subset B(q,R)$,
where both centers lie on $\Gamma$. For the first estimate, compare both $N(p,t)$
and $N(q,R)$ with $N_x$ and average over $B(p,t)$. For the second, sum the first
estimate over concentric balls at dyadic scales.
\[
 \|N(p,t)-N(q,R)\|\le C\gamma(R/t)^n,\qquad
 \|N(p,t)-N(p,R)\|\le C\gamma(1+\log(R/t)).
\]
The inversion argument preceding Lemma~\ref{lem:geoarea} works equally well for a
vector-valued graph. Near the origin the graph function $g$ satisfies
$g(u)=O(|u|^2)$ and $Dg(u)=O(|u|)$. Under inversion the horizontal coordinate
becomes $u/(|u|^2+|g(u)|^2)$. Thus, outside a compact set, $\Gamma$ is a graph of
bounded height over an $n$-plane $\Pi$, and its slope tends to zero at infinity.
In particular, $N_x$ is uniformly continuous and converges to $N_\Pi$ at infinity.

Let $\rho$ be a radius function as in Lemma~\ref{lem:geolevel} and put
$t=\rho(z)$. At points where $t>0$ and $\dist(z,\Gamma)<t/4$ we set
\[
 \langle a\rangle_{z,t}=
 \frac{\int_\Gamma a(w)\varphi((z-w)/t)\dd\sigma(w)}
      {\int_\Gamma \varphi((z-w)/t)\dd\sigma(w)},\qquad
 B=\langle N_w\rangle_{z,t},\quad V=\langle z-w\rangle_{z,t}.
\]
Here $\varphi$ is a smooth radial function supported in the closed unit ball of
$\R^{n+k}$ and positive in its interior. Let $\widehat N$ denote the spectral
projection of $B$ corresponding to its $k$ largest eigenvalues. In this region
$M[\rho]$ consists of the solutions of $\widehat N V=0$. We also include in
$M[\rho]$ the points of $\Gamma\cap\{\rho=0\}$.

Fix $p\in\Gamma$ and $r>0$, and put $N=N(p,8r)$. Assume that $|z-p|\le r/2$,
$r/2\le t\le2r$ and $\dist(z,\Gamma)<t/4$. Keeping $p,N$ fixed and treating $z,t$
as independent variables, we claim that
\[
 \begin{aligned}
 r^m\|D_{z,t}^m(B-N)\|+r^{m-1}|D_{z,t}^m(NV-N(z-p))|\le C_m\gamma,\\
 |D_{z,t}^m V|\le C_m r^{1-m}\quad(m\ge0).
 \end{aligned}
\]
To verify these estimates, write $D=D_{z,t}$ and denote by $Z$ the denominator in
the definition of the average. Let $w_0$ be a nearest point of $\Gamma$
to $z$. For $w\in\Gamma\cap B(w_0,t/4)$ we have $|z-w|<t/2$, so the
kernel is bounded below by a positive constant there. Applying the area
bounds on this ball and on $B(w_0,2t)$ gives $Z\asymp t^n\asymp r^n$.
The kernel is
supported in $B(p,8r)$, and its derivatives of order $m$ are bounded by
$C_mr^{-m}$. Differentiating first the kernel and then the identity $ZZ^{-1}=1$,
we get
\[
 |D^mZ|\le C_mr^{n-m},\qquad |D^m(Z^{-1})|\le C_mr^{-n-m}.
\]
In the numerators of $B-N$ and $NV-N(z-p)$ the corresponding factors are $N_w-N$
and $N(p-w)$, respectively. Hence \eqref{eq:highhyp} gives
\[
 \|D^m[Z(B-N)]\|\le C_m\gamma r^{n-m},\qquad
 |D^m[Z(NV-N(z-p))]|\le C_m\gamma r^{n+1-m}.
\]
We also have $|D^m(ZV)|\le C_mr^{n+1-m}$, since $|z-w|\le 2r$ on the support of
the kernel and $D_z(z-w)=I$. Multiplying by $Z^{-1}$ and applying the product rule
proves the claim.

The ordered eigenvalues of $B$ and $N$ differ by at most
$\|B-N\|\le C\gamma<1/4$. Since $N$ has rank $k$, precisely $k$
eigenvalues of $B$ lie inside $|\zeta-1|=1/2$, and both resolvents
are uniformly bounded on this circle. We can thus differentiate the
projection without choosing eigenvectors within this cluster. Indeed,
\[
 \widehat N-N=\frac{1}{2\pi i}\int_{|\zeta-1|=1/2}
 (\zeta I-B)^{-1}(B-N)(\zeta I-N)^{-1}\dd\zeta .
\]
Writing $R_\zeta=(\zeta I-B)^{-1}$, we have $DR_\zeta=R_\zeta(DB)R_\zeta$.
Repeated application of the product rule therefore gives $\|D^m(\widehat N-N)\|\le C_m\gamma r^{-m}$.
The range of $\widehat N$ varies with the point. Multiplication by $N$
lets us solve the equation in the fixed $k$-plane $\operatorname{im}N$.
Indeed, if $v\in\operatorname{im}\widehat N$, then
$|Nv|\ge(1-\|\widehat N-N\|)|v|\ge|v|/2$. In particular, $\widehat NV=0$ is
equivalent to $N\widehat NV=0$. Using the identity
\[
 N\widehat NV-N(z-p)=N(\widehat N-N)V+\bigl(NV-N(z-p)\bigr)
\]
and applying the chain rule with $t=\rho(z)$ and $|D^a\rho|\le C_a r^{1-a}$ for
$a\ge1$, we obtain
\begin{equation}\label{eq:highimplicit}
 N\widehat NV=N(z-p)+\mathcal R(z),\qquad |D^m\mathcal R|\le C_m\gamma r^{1-m}.
\end{equation}

At a zero $z_0$ with positive radius, put $r=\rho(z_0)$ and let $p$ be a
nearest point to $z_0$. By bilateral flatness the projection of $z_0$
onto $p+\ker N$ lies within distance $C\gamma r$ of $\Gamma$. Together
with the preceding estimate for the normal component this gives
$|z_0-p|\le C\gamma r$. Thus at any zero with $r>0$ the ratio
$\dist(z_0,\Gamma)/r$ is at most $C\gamma$, well below the threshold $1/4$ for
small $\gamma$.

For this choice of $p,r$, or for $p\in\Gamma$ and $r=\rho(p)>0$, consider
\[
 z=p+u+v,\qquad u\in\ker N,\quad v\in{\rm im}\,N,\qquad |u|,|v|\le r/10.
\]
In either case
\[
 |\rho(z)-r|\le (|z-p|+C\gamma r)/100,\qquad
 \dist(z,\Gamma)\le |v|+8\gamma r
\]
by the Lipschitz bound and bilateral flatness. Thus $\rho(z)\ge9r/10$
and $\dist(z,\Gamma)<\rho(z)/4$ throughout the cylinder.
By \eqref{eq:highimplicit}, $|\mathcal R|\le C\gamma r<r/10$ and
$\|D_v\mathcal R\|\le C\gamma<1/2$ there. For each $u$ the map
$v\mapsto-\mathcal R(p+u+v)$ is therefore a contraction of the closed
normal disk into itself. Its unique fixed point gives the graph
$z(u)=p+u+v(u)$. In the first case $z_0$ lies in the cylinder and hence
on this graph. Differentiation gives
\[
 \begin{aligned}
 (I+D_v\mathcal R)Dv&=-D_u\mathcal R,\qquad
 (I+D_v\mathcal R)D^2v&=-D^2\mathcal R[Dz,Dz],
 \end{aligned}
\]
where the derivatives of $\mathcal R$ are taken at $z(u)$. Since $\|D_v\mathcal R\|\le C\gamma<1/2$, it follows that $\|Dv\|+r\|D^2v\|\le C\gamma$. Further
differentiation yields $\|D^m v\|\le C_m\gamma r^{1-m}$, since each of the
remaining terms contains a derivative of $\mathcal R$ of order at least two.
Taking $u=0$ gives the reverse estimate in \eqref{eq:geo-close}. The curvature of
the graph is at most $C\gamma/r$ and its normal projection is within $C\gamma$ of
$N$. Writing the graph over its tangent plane gives the stated chart estimates.

\textit{The zero-radius set.}\enspace
Fix $p_*\in\Gamma\cap\{\rho=0\}$. Near $p_*$ choose local orthonormal frames and
use tubular coordinates $z=p+h$, where $p\in\Gamma$, $h\in{\rm im}\,N_p$ and
$|h|=\dist(z,\Gamma)$. For the moment regard $t$ as an independent variable. When
$t>0$ we write $h=tb$. We extend the integral formulas to $|b|\le1/4$
for the limiting argument. The zeros under consideration already satisfy
$|b|\le C\gamma<1/4$. We use graphs over the tangent planes that
depend smoothly on $p$. In the integrals make the substitution $w=p+tu+g_p(tu)$,
where $g_p(0)=Dg_p(0)=0$. On the support of the kernel we have $|u|\le1$. After
canceling the common factor $t^n$ in the area elements, we see from the identities
\[
 \frac{g_p(tu)}t=\int_0^1 Dg_p(\theta tu)u\dd\theta,\qquad
 \left.\frac{z-w}t\right|_{t=0}=b-u
\]
that $B$ and $V/t$ extend smoothly to $t=0$. Indeed, the limiting denominator
$\int_{T_p\Gamma}\varphi(b-u)\dd u$ has a positive lower bound for $|b|\le1/4$,
and radial symmetry gives $\int_{T_p\Gamma}u\varphi(b-u)\dd
u=0$. Hence $B=\widehat N=N_p$ and $V/t=b$ when $t=0$, so that
\[
 \mathcal L(p,b,t)=N_p\widehat N(p+tb,t)\frac{V(p+tb,t)}t,\qquad
 \mathcal L(p,b,0)=b,\qquad D_b\mathcal L(p,b,0)=I_k .
\]
For small $t>0$ the restriction of $N_p$ to ${\rm im}\,\widehat N$ is injective.
On a smaller neighborhood of $p_*$ the convergence $\mathcal L-b\to0$
is uniform on $|b|\le1/4$. Thus all solutions in this range approach the
unique zero $b=0$ of the limiting equation. The implicit function theorem
now places all solutions of $\mathcal L=0$ on a single smooth branch $b=b(p,t)$ with $b(p,0)=0$.

The local equation for $M[\rho]$ in tubular coordinates is therefore
\[
 \Psi(p,h)=h-\rho(p+h)b\big(p,\rho(p+h)\big)=0 .
\]
If $\rho(p+h)>0$, then $|b|<1/4$ on the branch just constructed, so the new
equation is equivalent to the original one. If $\rho(p+h)=0$, the equation reduces
to $h=0$. Since $t b(p,t)=O(t^2)$, we have $D_h\Psi=I_k$ and $D_p\Psi=0$ at points
with $h=0$ and $\rho(p)=0$. Applying the implicit function theorem once more, we
obtain a smooth normal graph tangent to $\Gamma$.

To prove closedness, suppose that $z_i\in M[\rho]$ and $z_i\to z$. Passing to the
limit in the distance estimate gives $\dist(z,\Gamma)\le C\gamma\rho(z)$. Thus
$z\in\Gamma$ if $\rho(z)=0$. If $\rho(z)>0$, the limit lies in the interior of the
region where the equation is defined and satisfies $\widehat NV=0$.

It remains to construct the initial graph. The Hausdorff distance between $\Gamma$
and $\Pi$ is finite. For a sufficiently large constant radius $r_0$ this distance
is at most $\gamma r_0$. Choose a compact set $K\subset\Gamma$ outside
which $\|N_w-N_\Pi\|\le\gamma$. For every $z$ we have
\[
 \int_{B(z,2r_0)}\|N_w-N_\Pi\|\dd\sigma
 \le 2\sigma(K)+C\gamma r_0^n\le C'\gamma r_0^n
\]
after increasing $r_0$ once more. Translate $\Pi$ so that it passes
through the origin. The proof
of \eqref{eq:highimplicit} now applies with $N=N_\Pi$ and $N(z-p)=N_\Pi z$
throughout the tube $\dist(z,\Gamma)<r_0/4$. Each normal disk of radius
$r_0/10$ over $\Pi$ lies in this tube by the Hausdorff bound. The contraction
argument gives one zero in each disk, and the height bound $C\gamma r_0$
puts every zero in one of these disks. This gives the global graph.
As before, applying the linear projection
to the second fundamental form of this graph gives the Hessian estimate for $H_0$.

We now use $N(p,t)$ in place of $e(p,t)$ in the stopping rule \eqref{eq:geo-stop}.
By uniform continuity we have $\|N(p,t)-N_p\|\le\gamma+\delta/40<\delta/20$ for
$t\le10s_*$ if $s_*>0$ is sufficiently small. When the parameters are fixed, the
inequality $C\gamma
b^{-n}<\delta/2$ excludes stopping pairs with $t\ge br_j(p)$. For the choice of
parameters in \eqref{eq:geopowers} we set $b=\tau^2$. If we choose
$\alpha_g=\alpha_g(n,k,A)>0$ sufficiently small in terms of the constant in the
dyadic comparison of projections, then $C\gamma(1+2\alpha_g/s)\le\delta/2$. Thus
the two estimates for projections give the same separation of scales as in
Lemmas~\ref{lem:geoenv} and~\ref{lem:geomquant}. Applying the construction of the
radii in $\R^{n+k}$, we obtain $M_j=M[r_j]$ and reach $r_J=0$ after finitely many
steps.

\textit{Projection between successive manifolds.}\enspace
Let $P_y^j$ denote the normal projection of $M_j$ at $y$. Fix $y\in M_j$ with
$r=r_j(y)>0$, and choose a nearest point $p_0\in\Gamma$. For $z\in M_{j+1}\cap
B(y,cr)$ let $p$ be a nearest point on $\Gamma$ and put $u=r_{j+1}(z)$. The
estimates in \eqref{eq:geo-near} still hold. We claim that for every $8u\le t\le r_j(p)$ we have
\[
 \|N(p,t)-P_y^j\|\le C\delta .
\]
Indeed, if $t\ge s_*$, a stop at $(p,t)$ would give $r_{j+1}(p)\ge t/2\ge4u$. This
contradicts $r_{j+1}(p)\le(1+C\gamma)u$, where we use $t/2>0$ if $u=0$. If
$0\le t<s_*$, we estimate the difference between $N(p,t)$ and
$N(p,\min\{s_*,r_j(p)\})$ by comparing each with $N_p$. The small-scale estimate
bounds the error by $\delta/10$. Finally, since $B(p,r_j(p))\subset B(p_0,8r)$,
both $N(p,r_j(p))$ and $P_y^j$ are within $C\gamma$ of $N(p_0,8r)$.

The graph estimate gives $\|P_z^{j+1}-N(p,8u)\|\le C\gamma$ when $u>0$. At $u=0$
we have $P_z^{j+1}=N_p=N(p,0)$ by tangency. In either case, taking $t=8u$ in the
preceding estimate gives $\|P_z^{j+1}-P_y^j\|\le C\delta$. Moreover, since
$p\in\Gamma\cap B(p_0,8r)$, it follows from \eqref{eq:highhyp} that
\[
 \begin{aligned}
 |P_y^j(z-y)|
 &\le \|P_y^j-N(p_0,8r)\|\,|z-y|+|z-p|+|y-p_0|\\
 &\quad +|N(p_0,8r)(p-p_0)|
 \le C\gamma(cr+u+r)+8\gamma r\le C'\gamma r .
 \end{aligned}
\]

Let $z,z'$ be two such points and put $d=|z-z'|>0$. We claim that
\begin{equation}\label{eq:highchord}
 |P_y^j(z-z')|\le C\delta d .
\end{equation}
Suppose first that $d<c'u$ for a fixed sufficiently small $c'>0$. The graph over
the tangent plane at $z$ gives $|P_z^{j+1}(z-z')|\le C\gamma d$, so the claim
follows from the estimate for the difference of the normal projections. In the
remaining case $r_{j+1}(z')\le u+d$. Choosing a nearest point $p'\in\Gamma$, we
obtain $|z-p|+|z'-p'|\le C\gamma d$. Choose $H>8/c'+4$ and then $c<1/(4H)$.
Since $d\ge c'u$ and both points lie in $B(y,cr)$,
\[
 8u\le Hd\le 2Hcr<r/2<r_j(p),\qquad
 |p-p'|\le(1+C\gamma)d<Hd.
\]
It follows from \eqref{eq:highhyp} that $|N(p,Hd)(p-p')|\le H\gamma d$.
Comparison of the projections at the intermediate scales gives
$\|N(p,Hd)-P_y^j\|\le C\delta$. Applying these estimates to the three terms in
$z-z'=(z-p)+(p-p')+(p'-z')$ proves \eqref{eq:highchord}.

Let $\pi$ denote orthogonal projection onto $y+T_yM_j$. Its restriction to
$M_{j+1}\cap B(y,cr)$ is injective by \eqref{eq:highchord} and locally invertible
by the angle estimate. If $z$ is a limit point of the patch and $|z-y|=cr$, the
height estimate gives
\[
 |\pi z-y|^2=c^2r^2-|P_y^j(z-y)|^2
 \ge(c^2-C^2\gamma^2)r^2>(cr/2)^2 .
\]
Let $D_y$ be the disk in the tangent plane of radius $cr/2$ and center $y$. By the
last estimate and compactness of the closure of the patch, the image of the open
patch meets $D_y$ in a relatively closed set. This set is open in $D_y$ by local
invertibility. To see that it is nonempty, first choose $p\in\Gamma$
with $|p-y|\le C\gamma r$ by \eqref{eq:geo-close}. Then
$r_{j+1}(p)\le C r_j(p)\le Cr$, so the reverse bound in
\eqref{eq:geo-close} gives $z\in M_{j+1}$ with $|z-p|\le C\gamma r$.
Thus $|z-y|\le C\gamma r<cr/2$ and $\pi(z)\in D_y$.
Connectedness gives the whole disk. The unique point $g_j(y)$ above $y$ satisfies
$|g_j(y)-y|\le C\gamma r$. We put $g_j(y)=y$ wherever $r_j=0$.

By \eqref{eq:geo-close} and \eqref{eq:geo-envelope}, each $z\in M_{j+1}$ satisfies
$\dist(z,M_j)\le C\gamma r_j(z)$. If $y$ is a nearest point to $z$ on $M_j$, then
$z-y$ is normal to $M_j$ at $y$. The distance bound places $z$ in the patch above,
so the uniqueness of the point over $y$ gives $g_j(y)=z$ when $r_j(y)>0$. If
$r_j(y)=0$, the distance bound and the Lipschitz bound for $r_j$ give $z=y$.
Thus $g_j$ is onto.

For fixed $y$ we found a unique nearby point of $M_{j+1}$ in the
normal plane at $y$. For fixed $z\in M_{j+1}$ we must still prove
uniqueness of the base point $y$. Since $|z-y|\le C\gamma r_j(y)$
implies $r_j(y)\asymp r_j(z)$, we have $y=z$ if $r_j(z)=0$.
For $r=r_j(y)>0$,
take a graph chart $\phi$ over the tangent plane at $y$ and put
$P(v)=P^j_{\phi(v)}$. Differentiating $P^2=P$, we see that
the diagonal blocks of $DP[a]$ vanish in the decomposition into tangent and normal
spaces. Differentiating $P D\phi=0$ gives
\[
 DP[a]D\phi\,b=-P D^2\phi[a,b]
 =-\mathrm{II}_{M_j}[D\phi\,a,D\phi\,b].
\]
Symmetry and the curvature estimate now imply $\|DP\|\le C\gamma/r$.
Differentiating $P=I-D\phi(D\phi^{\mathsf T}D\phi)^{-1}D\phi^{\mathsf T}$ twice
gives $\|D^2P\|\le C(\|D^3\phi\|+\|D^2\phi\|^2)\le C/r^2$.

Let the columns of $F_0$ be an orthonormal basis of $\operatorname{im}P(0)$. On a
smaller disk we have $F_0^{\mathsf T}PF_0\ge I_k/2$. Thus the normal frame
\[
 F=PF_0(F_0^{\mathsf T}PF_0)^{-1/2}
\]
is orthonormal and satisfies
\[
 \|DF\|\le C\|DP\|\le C\gamma/r,\qquad
 \|D^2F\|\le C(\|D^2P\|+\|DP\|^2)\le C/r^2 .
\]
On the cylinder $|v|,|h|<c''r$ the differential of $(v,h)\mapsto\phi(v)+F(v)h$
differs from its orthogonal value at the origin by at most $Cc''<1/2$. Integration
along segments proves injectivity. Since $r_j(y)\asymp r_j(z)$, the displacement
estimate places all possible base points in this chart. This proves uniqueness.
Differentiating the inverse twice, we see that the second derivative of the
ambient projection is bounded by $C/r$. The restriction of this projection to
$M_{j+1}$ is locally invertible by the angle estimate at positive radius and by
tangency at zero radius, as in Lemma~\ref{lem:geotransition}.

Differentiate $g_j(y)=y+Fh$, where $|h|\le C\gamma r$, and project onto the
tangent space. The term $F\dd h$ disappears under this projection.
Here the orthonormal normal frame $F$ replaces the unit normal, and $P_y^j$
projects onto its span. The bounds on the derivatives of the projection
and on the curvature suffice for the remaining estimates. Thus, for
$w'=Dg_j(y)w$, we obtain
\[
 |(I-P_y^j)w'-w|\le C\gamma^2|w|,\qquad |P_y^j w'|\le C\delta|w'|.
\]
The two components of $w'$ are orthogonal. Squaring the bounds for them and using
$\gamma\le\delta$ gives the singular value estimate in \eqref{eq:tangent}. The
same bounds give $|w'-w|\le C\delta|w|$. The estimates for chords and Hessians and
the chain rule estimate for $r_{j+1}\circ g_j$ now follow as in
Lemma~\ref{lem:geotransition}.

\textit{The area bound.}\enspace
For the stopping balls in \eqref{eq:geo-enlarged} we use the reference projection
$N_*=N(p_0,8ar)$. Comparing projections as above gives $\|N(p,r_j(p))-N_*\|\le
C\gamma(1+\log(1/a))\le\delta/4$. Hence
\[
 \int_{B(p,t)}\|N_w-N_*\|\dd\sigma(w)
 \ge(\|N(p,t)-N_*\|-\gamma)\sigma(B(p,t))\ge c\delta t^n .
\]
Summing over the disjoint balls contained in $B(p_0,8ar)$ yields $\sum_i t_i^n\le
C(\gamma/\delta)(ar)^n$. This gives \eqref{eq:localpack} for the parameters in
\eqref{eq:geopowers}. Since the area density on each graph over a tangent plane is
at most $(1+C\gamma^2)^{n/2}$, the same covering by Borel sets bounds the relative
measure by $CD^n\gamma/\delta$. For fixed parameters this is at most
$\epsilon$ once $\gamma$ is small enough. Under \eqref{eq:geopowers}
we have $b=o(a)$ and $\gamma=o(a)$, as required for the containment
of the stopping balls, while $D$ is fixed and
$CD^n\gamma/\delta=CD^ns\le\epsilon$. This proves \eqref{eq:geo-sparse}.
\end{proof}

\section{Rank-one variations of logarithmic distortion}\label{sec:rank}

When we change the coordinates locally, the differential $B$ is replaced by
$(I+Y)B$. We first treat the case in which the matrix representing the first
variation is nearly singular. Section~\ref{sec:div} treats the other case.
Here we seek a periodic matrix-valued function $Y$ of mean zero for which the
energy decreases at every point of the period. We begin by finding a rank-one
direction $X$ in which the first variation vanishes and the second variation is
negative. To second order the decrease is then the same for either sign of $tX$.

\subsection{Logarithmic strain and the choice of energy}

Let $B$ be an isomorphism of an $n$-dimensional Euclidean space onto $\R^n$, where
$n\ge3$. In our application the domain is a tangent space and hence varies from
point to point. Since we make the corrections in the target, it is convenient to
work with $BB^{\mathsf T}$, where $B^{\mathsf T}$ denotes the adjoint. We write
$A:B=\tr(A^{\mathsf T}B)$ for the Frobenius inner product and put
$|A|=(A:A)^{1/2}$. We denote the operator norm by $\|A\|$. Set
\begin{equation}\label{eq:energy}
 E(B)=\tfrac12\log(BB^{\mathsf T})
       -\tfrac1{2n}\log\det(BB^{\mathsf T})\,I,
 \qquad F(B)=\tr\big(E(B)^2\big).
\end{equation}
For a positive definite matrix we always take its real symmetric logarithm. The
matrix $E(B)$ is the trace-free part of the logarithmic strain in the target, in
the terminology of~\cite{Neff}. We denote the space of real symmetric trace-free
$n\times n$ matrices by $\mathcal S_0$. If $\sigma_i(B)$ are the singular values
of $B$, then the eigenvalues of $E(B)\in\mathcal S_0$ are
\[
 \ell_i=\log\sigma_i(B)-\frac1n\sum_{k=1}^n\log\sigma_k(B).
\]
Thus $F(B)=|E(B)|^2=\sum_i\ell_i^2$. Neither $E$ nor $F$ changes if we multiply
the map by a positive scalar or change the orthonormal frame in the domain. In
particular, we need no choice of orientation. If $F(B)\le R^2$, then
\[
 \cond B=\|B\|\|B^{-1}\|
       =\exp\big(\max_i\ell_i-\min_i\ell_i\big)\le e^{2R}.
\]

Put $A=BB^{\mathsf T}$. If $g$ is analytic, the derivative of $\tr g(A)$ in a
symmetric direction $V$ is $\tr(g'(A)V)$. This formula holds also for repeated
eigenvalues~\cite{Bhatia}. For the polynomials in the logarithm that occur here,
one can see this directly by expanding about a positive number greater than
$\|A\|$ and using the cyclic property of the trace in each term. Applying the
formula to $F(B)=\tfrac14\tr((\log A)^2)-\tfrac1{4n}(\tr\log A)^2$ with
$V=YA+AY^{\mathsf T}$, we obtain
\begin{equation}\label{eq:quadraticvar}
 DF(B)[YB]=\tr(E(B)A^{-1}V)=2E(B):Y .
\end{equation}

Near a similarity, the quadratic energy has strictly positive second
variation in every nonzero rank-one direction. Let $X=u\otimes v$ be
a rank-one matrix, where $(u\otimes v)w=u(v\cdot w)$. At the identity we have
$DE(I)[X]=\tfrac12(X+X^{\mathsf T})-\tfrac1n(\tr X)I$. Since $\tr(X^2)=(\tr X)^2$,
it follows that
\[
 D^2F(I)[X,X]=2|DE(I)[X]|^2
 =|X|^2+(1-2/n)(\tr X)^2\ge |X|^2 .
\]
The set of rank-one matrices of norm one is compact. Hence the second variation
remains strictly positive in all these directions in a neighborhood of $I$. This
rules out the required decrease for the quadratic energy near a similarity. In
Section~\ref{sub:large} we shall see that at large energy levels the quadratic
energy does admit a volume-preserving rank-one splitting.

This leads us to consider a centered quartic energy, since the second derivative
of $d^4$ vanishes at $d=0$.
\begin{equation}\label{eq:quartic}
 \cE(B)=\min_{b\in\R}\sum_{i=1}^n(\log\sigma_i(B)-b)^4=W(E(B)),
 \qquad W(E)=\min_{c\in\R}\tr\big((E-cI)^4\big).
\end{equation}
We regard $W$ as a function of the strain and $\cE$ as a function of the differential.
For each $E\in\mathcal S_0$ the function minimized in the second formula is
strictly convex and has a unique minimizer $c(E)$. Put $L=E-c(E)I$ and $Q(E)=L^3$,
and let $d_i$ denote the eigenvalues of $L$. Then
For $E=E(B)$ the two minimizing scalars in \eqref{eq:quartic} are related by
\[
 b_*=\frac1n\sum_{i=1}^n\log\sigma_i(B)+c(E(B)),\qquad
 d_i=\log\sigma_i(B)-b_* .
\]
\[
 \tr Q(E)=\sum_i d_i^3=0,\qquad W(E)=\sum_i d_i^4,\qquad
 W(E)^{1/4}\le |E|\le |L|\le n^{1/4}W(E)^{1/4}.
\]
To obtain the first inequality, take $c=0$. The second follows from the identity
$|L|^2=|E|^2+nc(E)^2$, and the last from the comparison of the $\ell^2$ and
$\ell^4$ norms. In particular,
\[
 \log\cond B=\max_i d_i-\min_i d_i\le2\cE(B)^{1/4}
 \qquad(E=E(B)).
\]

With the left perturbation $Y$ as the independent variable, define $f_E(Y)=\cE((I+Y)\exp E)$ for $\|Y\|<1$. Since $BB^{\mathsf T}=(\det(BB^{\mathsf T}))^{1/n}\exp(2E(B))$, we have $\cE((I+Y)B)=f_{E(B)}(Y)$. If
$E\ne0$, then $\partial_c\tr((E-cI)^3)|_{c=c(E)}=-3\tr(L^2)<0$. The implicit
function theorem therefore shows that $c,Q,W$ are smooth away from the origin.

Assume first that $E(B)\ne0$. With $A,V$ as in \eqref{eq:quadraticvar}, put $Q_0=Q(E(B))$.
The derivatives of the trace normalization in $E(B)$ and of the shift
$c(E(B))I$ are scalar matrices. Both are orthogonal to $Q_0$ since
$\tr Q_0=0$. Also, $Q_0$ commutes with $A$ because it is a polynomial
in $\log A$ with scalar coefficients. In a
common orthonormal eigenbasis write $A=\diag(\lambda_i)$ and $Q_0=\diag(q_i)$. The
power series for the logarithm shows that the diagonal entries of $D\log(A)[V]$
are $V_{ii}/\lambda_i$, even in the presence of repeated eigenvalues. Hence
\[
 \begin{aligned}
 D\cE(B)[YB]
 &=2\tr\big(Q_0\,D\log(A)[V]\big)
 =2\sum_i q_i V_{ii}/\lambda_i=2\tr(Q_0 A^{-1}V)=4Q_0:Y .
 \end{aligned}
\]
For the first identity below, take $B=\exp E$ in the preceding formula. For the
second, keep $B$ arbitrary and take $Y=PB^{-1}$. This gives
\begin{equation}\label{eq:variation}
 Df_E(0)[Y]=4Q(E):Y,\qquad
 D\cE(B)[P]=(4Q(E(B))B^{-\mathsf T}):P .
\end{equation}
For $E\ne0$, homogeneity and compactness of the unit sphere give
$|D^j W(E)|\le C_j|E|^{4-j}$ for $0\le j\le3$. For $j=1,2,3$ we have
\[
 \frac{|D^{j-1}W(E)|}{|E|}\le C|E|^{4-j}\longrightarrow0
 \qquad(E\to0).
\]
Thus, successively, the extensions by zero have derivative zero at
the origin, and the bound for $D^3W$ gives continuity there. Hence
$W\in C^3(\mathcal S_0)$ and \eqref{eq:variation} holds also at
$E=0$, without any differentiability assumption on $c$ at zero.

We use $D_{(E,Y)}^j$ for joint derivatives, including mixed derivatives,
and $Df_E,D^2 f_E$ for differentiation with respect to $Y$ alone.
The map $(S,Y)\mapsto E((I+Y)\exp S)$ is smooth near the origin and vanishes
there. Fix $C_*>0$. For $|E|+\|Y\|\le C_*s$ its value at $(E,Y)$ is
$O(s)$ and its first three derivatives are bounded. In the third derivative
of the composition with $W$, the terms containing $D^3W$, $D^2W$ and $DW$
are consequently of orders $O(s)$, $O(s^2)$ and $O(s^3)$, respectively.
The same chain rule at lower orders and the cubic homogeneity of $Q$
give, for all sufficiently small $s>0$,
\begin{equation}\label{eq:smooth}
 |D^j_{(E,Y)} f_E(Y)|\le C_j s^{4-j}\quad(1\le j\le3),\qquad
 \|Q(E)\|\le Cs^3,\qquad \|DQ(E)\|\le Cs^2 .
\end{equation}
The constants in these estimates may depend on $C_*$.

The smallest singular value of the matrix representing the first variation in
\eqref{eq:variation} determines which correction we shall use. Indeed, for
$\beta>0$ we have
\[
 \sigma_{\min}(4Q(E))=4\min_i|d_i|^3,\qquad
 \sigma_{\min}(4Q(E))\le4\beta^3s^9\ \Longleftrightarrow\ \min_i|d_i|\le\beta s^3 .
\]

\begin{theorem}\label{thm:quartic-rank}
Let $n\ge3$. There exist constants $s_0,\beta,c_1,c_4,C>0$ depending only on $n$
with the following property. Assume that $0<s\le s_0$, $E_0\in\mathcal S_0$ and
$s^4/2\le W(E_0)\le s^4$. Let $d_i$ denote the eigenvalues of $E_0-c(E_0)I$.

\textup{(I)} Suppose that $\min_i|d_i|\le\beta s^3$. Then we can find a rank-one matrix
$X=u_0\otimes v$ for which
\begin{equation}\label{eq:quartic-neg}
 \begin{gathered}
 |v|=1,\qquad |u_0|\le C,\qquad |Q(E_0)v|\ge c_1s^4,\\
 Df_{E_0}(0)[X]=0,\qquad D^2f_{E_0}(0)[X,X]\le -c_1s^6 .
 \end{gathered}
\end{equation}
For this choice of $X$ and either choice of sign we have
\begin{equation}\label{eq:quartic-step}
 f_{E_0}(\pm tX)\le f_{E_0}(0)-\tfrac14 c_1s^6t^2
 \qquad (0<t\le c_4s^5).
\end{equation}
\textup{(II)} If $\min_i|d_i|>\beta s^3$, then $Q(E_0)$ is invertible and
$\|Q(E_0)^{-1}\|\le\beta^{-3}s^{-9}$.
\end{theorem}

The lower bound on $|Q(E_0)v|$ in case~\textup{(I)} allows us to construct
the second harmonic in Lemma~\ref{lem:band}. In case~\textup{(II)} we use
the inverse bound to control the size of the correction obtained from
the divergence inequality.

\subsection{The second variation in three singular directions}

We now compute the second variation when the perturbation acts in only three
singular directions. This calculation explains why the threshold in
Theorem~\ref{thm:quartic-rank} is of order $s^3$.

Choose three distinct eigenvalues $d_1>d_2>d_3$ of $L$. Complete the corresponding
unit eigenvectors to an orthonormal eigenbasis of $E$. Choose nonzero numbers
$a_1,a_2,a_3$ satisfying $\sum_{i=1}^3 d_i^3a_i=0$ and put
\[
 b_i=e^{d_i},\qquad x_i=\sqrt{b_i|a_i|},\qquad
 y_i=\operatorname{sgn}(a_i)\sqrt{|a_i|/b_i},\qquad X=x\otimes y .
\]
All other components of $x,y$ are taken to be zero.
Since $x_iy_i=a_i$, it follows
from \eqref{eq:variation} that $Df_E(0)[X]=0$.

By scale invariance we may replace $\exp E$ by
$\exp L=e^{-c(E)}\exp E$ in $f_E(tX)$. Write $D=\diag(b_1,b_2,b_3)$ and
$P=(X_{ij})_{i,j=1}^3D$. For $i=1,2,3$ let $\sigma_i(t)$ be the singular
value of $D+tP$ with $\sigma_i(0)=b_i$, and put $\ell_i(t)=\log\sigma_i(t)$.
Each branch is simple in this block, even when its value occurs also in
the complementary block. The singular values of the latter block are
constant, so we set $\ell_i(t)=d_i$ for $i>3$. Thus, in terms of the
eigenvalues $\ell_i$ of $E$ in Section~3.1, we have
\[
 \ell_i(0)=\ell_i-c(E)=d_i,\qquad \sum_{i=1}^n\ell_i(0)^3=0 .
\]

Put $A(t)=\left(\begin{smallmatrix}0&D+tP\\(D+tP)^{\mathsf
T}&0\end{smallmatrix}\right)$. The unit eigenvectors $w_j^\pm=(e_j,\pm e_j)/\sqrt2$ of $A(0)$ have eigenvalues $\pm b_j$, respectively. Choose a smooth
unit eigenvector $w_i(t)$ for $\sigma_i(t)$ with $w_i(0)=w_i^+$. Differentiating
the eigenvector equation and the normalization condition, we obtain
\[
 \begin{gathered}
 \sigma_i'(0)=P_{ii}=b_i a_i,\qquad w_i'(0)\perp w_i^+,\\
 \langle w_i'(0),w_j^\pm\rangle
   =\frac{\langle A'(0)w_i^+,w_j^\pm\rangle}{b_i\mp b_j}
   =\frac{P_{ji}\pm P_{ij}}{2(b_i\mp b_j)}
 \quad(w_j^\pm\ne w_i^+).
 \end{gathered}
\]
The coefficient of $w_i^-$ vanishes since
$\langle A'(0)w_i^+,w_i^-\rangle=(P_{ii}-P_{ii})/2=0$.
Differentiating again, using $A''(0)=0$ and expanding $w_i'(0)$ in
this orthonormal basis, we get
\[
 \sigma_i''(0)=2\langle A'(0)w_i^+,w_i'(0)\rangle
  =\sum_{j\ne i} \left(
 \frac{(P_{ij}+P_{ji})^2}{2(b_i-b_j)}+\frac{(P_{ij}-P_{ji})^2}{2(b_i+b_j)}\right).
\]
Our choice of $x,y$ ensures that $|P_{ij}|=|P_{ji}|$. Indeed,
$P_{ij}=\operatorname{sgn}(a_j)\sqrt{b_i b_j|a_i a_j|}$. Thus if $a_i,a_j$ have
the same sign, only the first fraction contributes. If their signs are opposite,
only the second contributes. Since $\sigma_i'(0)=b_i a_i$, we have
$\ell_i'(0)=a_i$ for $1\le i\le3$. To compute the second derivative, we substitute
\[
 \frac{2b_j}{b_i-b_j}=\coth\frac{d_i-d_j}{2}-1,\qquad
 \frac{2b_j}{b_i+b_j}=1-\tanh\frac{d_i-d_j}{2}
\]
into $\ell_i''(0)=\sigma_i''(0)/b_i-a_i^2$. The constant term in the
$j$th summand is $-|a_ia_j|$ for equal signs and $+|a_ia_j|$ for opposite
signs. In either case it equals $-a_ia_j$. Including $-a_i^2$ gives
\[
 \ell_i''(0)=-a_i\sum_{j=1}^3a_j+\sum_{j\ne i}|a_i a_j|L_{ij},\qquad
 L_{ij}=\begin{cases}
 \coth((d_i-d_j)/2),&a_ia_j>0,\\
 -\tanh((d_i-d_j)/2),&a_ia_j<0.
 \end{cases}
\]

Denote by $\xi(t)$ the value that minimizes $\sum_{i=1}^n(\ell_i(t)-\xi)^4$ over
$\xi$. Then $\xi(0)=0$, and differentiating the identity
$\sum_i(\ell_i(t)-\xi(t))^3=0$ gives
\[
 \xi'(0)=\frac{\sum_{i=1}^3 d_i^2 a_i}{\sum_{i=1}^n d_i^2}.
\]
In the second derivative of the minimum, the term involving $\xi''(0)$
vanishes since $-\xi''(0)\sum_i d_i^3=0$. Although $\ell_i'(0)=0$ for
$i>3$, the shift $\xi$ acts on every branch. Indeed,
\[
 \sum_{i=1}^n d_i^2(\ell_i'(0)-\xi'(0))^2
 =\sum_{i=1}^3 d_i^2a_i^2-2\xi'(0)\sum_{i=1}^3d_i^2a_i
   +\xi'(0)^2\sum_{i=1}^n d_i^2 .
\]
In the sum $\sum_i d_i^3\ell_i''(0)$ the first term vanishes
by the first-variation condition $\sum_{i=1}^3 d_i^3a_i=0$. Indeed,
\[
 -\left(\sum_{j=1}^3a_j\right)\left(\sum_{i=1}^3d_i^3a_i\right)=0.
\]
Pairing $(i,j)$ with $(j,i)$ in the remaining sum and using
$L_{ij}=-L_{ji}$ gives
\begin{equation}\label{eq:quartic-hess}
 \begin{aligned}
 \tfrac14D^2f_E(0)[X,X]
 &=3\sum_{i=1}^n d_i^2(\ell_i'(0)-\xi'(0))^2+\sum_{i=1}^3d_i^3\ell_i''(0)\\
 &=3\sum_{i=1}^3d_i^2a_i^2
 -3\frac{(\sum_{i=1}^3 d_i^2a_i)^2}{\sum_{i=1}^n d_i^2}+\sum_{1\le i<j\le3}(d_i^3-d_j^3)|a_i a_j|L_{ij}.
 \end{aligned}
\end{equation}

The symmetric case in dimension three explains both the size of the
outer coefficients and the threshold $s^3$. Let $p,b>0$ and take
\[
 (d_1,d_2,d_3)=(p,0,-p),\qquad (a_1,a_2,a_3)=(b,-1,b).
\]
We then have $\sum_i d_i^3a_i=0$ and $\xi'(0)=b$. Thus the weighted sum of squares
of the differences $\ell_i'(0)-\xi'(0)$ in \eqref{eq:quartic-hess} vanishes. Each
pair of coefficients $a_i,a_j$ of opposite signs contributes $-p^3b\tanh(p/2)$,
whereas the pair of like signs contributes $2p^3b^2\coth p$. It follows that
\[
 \begin{aligned}
 D^2f_E(0)[X,X]
 &=8p^3b\bigl(b\coth p-\tanh(p/2)\bigr)=8p^3b\coth p\,\bigl(b-1+1/\cosh p\bigr).
 \end{aligned}
\]
The second variation is therefore negative precisely when $0<b<1-1/\cosh p$.
Choosing $b=p^2/4$ and using the expansions $\coth p=p^{-1}+O(p)$ and $1-1/\cosh
p=p^2/2+O(p^4)$, we obtain
\[
 D^2f_E(0)[X,X]=-\tfrac12p^6+O(p^8)\qquad(p\downarrow0).
\]
Since $W(E)=2p^4$, the negative term is of order $s^6$ in the range of energies in
Theorem~\ref{thm:quartic-rank}. This suggests taking the outer coefficients of order $s^2$. In the general case we take $d_2=w$ and $a_2=-1$.
The middle term in $3\sum_i d_i^2a_i^2$ is then $3w^2$, which is at most
$3\beta^2s^6$ provided that $|w|\le\beta s^3$.

\begin{proof}[Proof of Theorem~\ref{thm:quartic-rank}]
Set $p=\max_i d_i$ and $-r=\min_i d_i$. From the identity $\sum_i d_i^3=0$ and the
bounds on the energy we get
\[
 s(2n)^{-1/4}\le\max(p,r)\le s,\qquad
 \max(p,r)^3\le(n-1)\min(p,r)^3 .
\]
In particular, $p,r\asymp s$. In case~\textup{(I)} choose $(d_1,d_2,d_3)=(p,w,-r)$
with $|w|\le\beta s^3$. Put $c_n=(2n)^{-1/4}(n-1)^{-1/3}$. If $\beta s^2\le c_n/2$, then
\[
 \min\{p-w,w+r\}\ge\min\{p,r\}-|w|\ge c_ns/2 .
\]
Thus the three eigenvalues are distinct, although they may have higher
multiplicity in the full matrix.

With $a_2=-1$ the condition on the first variation is $p^3a_1-r^3a_3=w^3$.
We first balance the two outer terms with coefficients of order $s^2$,
then adjust $a_3$ to account for $w^3$. For $\alpha>0$ set
\begin{equation}\label{eq:quartic-a}
 a_1=\alpha s^2\frac{r^3}{p^3+r^3},\qquad a_2=-1,\qquad
 a_3=\alpha s^2\frac{p^3}{p^3+r^3}-\frac{w^3}{r^3}.
\end{equation}
This gives $p^3a_1+w^3a_2-r^3a_3=0$. Since $|w|^3/r^3\le C\beta^3s^6$, for fixed
$\alpha,\beta$ and sufficiently small $s$ we have
$c\alpha s^2\le a_1,a_3\le C\alpha s^2$ with constants depending only on the
dimension. Define $x,y,X$ as above. To obtain an upper bound in
\eqref{eq:quartic-hess}, we drop the nonpositive term involving
$(\sum_{i=1}^3 d_i^2a_i)^2$ and estimate the remaining terms as follows.
\begin{align*}
 3\sum_{i=1}^3 d_i^2 a_i^2 \le C(\alpha^2+\beta^2)s^6,\qquad
 (p^3+r^3)a_1 a_3\coth((p+r)/2)\le C\alpha^2s^6,\\
 -(p^3-w^3)a_1\tanh((p-w)/2)\le -c\alpha s^6,\qquad
 -(w^3+r^3)a_3\tanh((w+r)/2)\le -c\alpha s^6.
\end{align*}
Here we have used $p-w,w+r\asymp s$ and the inequalities $\tanh h\ge h/2$ and
$\coth h\le2/h$ for $0<h\le1$. Adding these bounds, we find
\[
 \tfrac14D^2 f_{E_0}(0)[X,X]\le [2C\alpha^2+C\beta^2-2c\alpha]s^6 .
\]
First choose $\alpha$ so small that the sum of the two terms
$C\alpha^2$ is at most $c\alpha/2$. Then choose $\beta$ so that
$C\beta^2\le c\alpha/2$. Finally take $s_0$ small enough for all the preceding
bounds to hold. Let $v=y/|y|$ and $u_0=|y|x$. We have $|x|,|y|\asymp1$
and, since $b_1=e^p\asymp1$ and $\alpha$ is now fixed,
\[
 |v_1|=\frac{\sqrt{a_1/b_1}}{|y|}\asymp s,\qquad
 |Q(E_0)v|\ge p^3|v_1|\ge cs^4 .
\]
Taking the smaller of the constants in this lower bound and in the
bound for $-D^2f_{E_0}(0)[X,X]$ proves \eqref{eq:quartic-neg}.

For $0<t\le s$ we can decrease $s_0$ to ensure that $t\|X\|\le1/2$. By
\eqref{eq:smooth} and Taylor's formula,
\[
 f_{E_0}(\pm tX)-f_{E_0}(0)
 \le-\tfrac12c_1s^6t^2+Cst^3 .
\]
We now take $c_4\le\min\{1,c_1/(4C)\}$ to obtain \eqref{eq:quartic-step}. In
case~\textup{(II)} the eigenvalues $d_i^3$ of $Q(E_0)$ give the asserted bound for the
inverse.
\end{proof}

Notice that $\tr X=-1+O(s^2)$ in this construction, by \eqref{eq:quartic-a}. We
can allow the determinant to change since the energy depends only on the relative
sizes of the singular values.

\subsection{A periodic perturbation with pointwise energy decrease}

A single sine wave gives no gain at its zeros.
In view of $\sin^2\theta=(1-\cos(2\theta))/2$, we cancel the
$\cos(2\theta)$ term in the second variation by the first variation
of a second harmonic. We need the coefficients to depend smoothly on $E$.

\begin{lemma}\label{lem:band}
Fix $C_0>0$ and let $\beta$ be as in Theorem~\ref{thm:quartic-rank}.
There exists $s_0=s_0(n,C_0)>0$ such that the following assertions hold
for every $0<s\le s_0$ and every $E_0\in\mathcal S_0$ with
$s^4/2\le W(E_0)\le s^4$. Write $d_i$ for the eigenvalues of
$E_0-c(E_0)I$.
\begin{enumerate}[label=\textup{(\Roman*)}]
\item Suppose that $\min_i|d_i|\le\beta s^3$. There exist a fixed unit vector $v$,
smooth vector fields $u,z$ and a smooth real-valued function $h$ defined on a
neighborhood of $\{E\in\mathcal S_0:|E-E_0|\le C_0s^8\}$ such that
\[
 \begin{gathered}
 u\cdot Q(E)v=0,\qquad 4z\cdot Q(E)v=1,\qquad
 h=D^2f_E(0)[u\otimes v,u\otimes v],\\
 |u|\le C,\qquad |z|\le Cs^{-4},\qquad -Cs^2\le h\le -c s^6,\\
 \|Du\|\le Cs^{-2},\qquad \|Dz\|\le Cs^{-6},\qquad \|Dh\|\le C .
 \end{gathered}
\]
For $\theta\in\R$ and $0\le t\le s^8$ let
\begin{equation}\label{eq:wave}
 Y(t,\theta,E)=\left(tu(E)\sin\theta+\tfrac14t^2 h(E)z(E)\cos(2\theta)\right)\otimes v .
\end{equation}
Then there exists a dimensional constant $c_2>0$ such that
\begin{equation}\label{eq:wavegain}
 \|Y\|\le Ct,\qquad
 f_E(Y)\le f_E(0)-c_2s^6t^2 .
\end{equation}
\item In the remaining case, $\min_i|d_i|>\beta s^3$, we have $\|Q(E_0)^{-1}\|\le Cs^{-9}$.
\end{enumerate}
The constants $c,C$ and $c_2$ in the estimates depend only on $n$.
\end{lemma}

\begin{proof}
The second assertion is immediate from Theorem~\ref{thm:quartic-rank}. To prove
the first, fix $u_0,v$ as in \eqref{eq:quartic-neg}.
The direction $v$ is chosen at $E_0$ and stays fixed throughout the neighborhood.
We need only preserve the lower bound on $|Q(E)v|$ up to a constant factor,
so we need not classify $E$ again. Projecting $u_0$ onto
$(Q(E)v)^\perp$ avoids the need to choose eigenvectors smoothly at a multiple
eigenvalue. Set
\[
 q=Q(E)v,\qquad
 u(E)=u_0-\frac{u_0\cdot q}{|q|^2}q,\qquad
 z(E)=\frac{q}{4|q|^2}.
\]
If $|E-E_0|\le 2C_0s^8$, then $|E|\asymp s$. Hence \eqref{eq:smooth} gives
\[
 |q-Q(E_0)v|\le CC_0s^{10},\qquad |q|\ge c_1s^4/2,\qquad
 |u(E)-u_0|\le CC_0s^6 .
\]
For the last estimate we used $u_0\cdot Q(E_0)v=0$. To compare $h(E)$
with $h(E_0)$, first hold $u$ fixed. The mixed third derivative bound
in \eqref{eq:smooth} gives an error at most $Cs|E-E_0|$. Replacing
$u$ by $u_0$ in the two arguments of the resulting bilinear form costs
at most $Cs^2|u-u_0|$. Thus, for $s$ small enough depending on $C_0$,
\[
 |h(E)-h(E_0)|\le CC_0(s\cdot s^8+s^2\cdot s^6)\le c_1s^6/2 .
\]
In particular, $h\le-c_1s^6/2$ and $|h|\le Cs^2$. Since $\|Dq\|\le Cs^2$, we also
have
\[
 \|Du\|\le C\frac{\|Dq\|}{|q|}\le Cs^{-2},\quad
 \|Dz\|\le C\frac{\|Dq\|}{|q|^2}\le Cs^{-6},\quad
 \|Dh\|\le C(s+s^2\|Du\|)\le C.
\]
Write $Y=Y_1+Y_2$, where the two terms are the harmonics in \eqref{eq:wave}. We
have $\|Y_1\|\le Ct$, $\|Y_2\|\le Cs^{-2}t^2$ and $\|Y\|\le Ct$. By
\eqref{eq:variation} the first variations are $Df_E(0)[Y_1]=0$ and
$Df_E(0)[Y_2]=\tfrac14 t^2h(E)\cos(2\theta)$. Moreover, \eqref{eq:smooth} gives
\[
 \begin{aligned}
 |D^2f_E(0)[Y_1,Y_2]|+\tfrac12|D^2f_E(0)[Y_2,Y_2]|
 &\le Cs^2(t\cdot s^{-2}t^2+s^{-4}t^4)\le C(t^3+s^{-2}t^4)\le C't^3 .
 \end{aligned}
\]
The remainder in Taylor's formula is bounded by $Cs\|Y\|^3\le Cst^3$.
Combining terms gives, uniformly in $\theta$,
\[
 \begin{aligned}
 f_E(Y)-f_E(0)
 &=\tfrac14 t^2h(E)\cos(2\theta)+\tfrac12 t^2h(E)\sin^2\theta+O(t^3)\\
 &=\tfrac14 t^2h(E)+O(t^3)
 \le -\tfrac18c_1s^6t^2+Cs^8t^2 .
 \end{aligned}
\]
For $0<t\le s^8$ we used $t^3\le s^8t^2=o(s^6t^2)$ as $s\to0$.
For $t=0$ the inequality is immediate.
Choosing $c_2=c_1/16$ and taking $s$ sufficiently small gives \eqref{eq:wavegain}.
\end{proof}

For fixed $t,E$ the vector multiplying $v^{\mathsf T}$ in \eqref{eq:wave} has the
periodic primitive
\begin{equation}\label{eq:primitive}
 -t u(E)\cos\theta+\tfrac18t^2 h(E)z(E)\sin(2\theta).
\end{equation}
We use this primitive with $v$ fixed on each coordinate chart in
Section~\ref{sec:correction}.

\subsection{A volume-preserving variation at large quadratic energy}\label{sub:large}

This subsection is independent of the proofs of
Theorems~\ref{thm:main}--\ref{thm:high}.
We return to the quadratic energy $F$ defined in \eqref{eq:energy}. Martin, Ghiba
and Neff~\cite[Proposition~5.2 and (5.5)]{MGN} gave an example of a rank-one
direction in which the first variation vanishes and the second variation is
negative in dimensions $n\ge3$. We show that, for all $B$ with $F(B)$ sufficiently
large and $E(B)$ singular, one can choose a determinant-preserving rank-one
perturbation with a uniform step size. By scaling and orthogonal invariance it
suffices to consider matrices of determinant one. Let
\[
 \mathcal C_R=\{B\in\R^{n\times n}:\det B=1,\ F(B)\le R^2\}.
\]
For these matrices the eigenvalues of $E(B)$ are simply the numbers
$\log\sigma_i(B)$, since their sum is zero. Thus $E(B)$ is singular
precisely when some singular value of $B$ equals one.

\begin{theorem}\label{thm:rank}
For $n\ge3$ put
\[
 K_n=32n^3,\qquad
 R_0=\sqrt n\,(n-1)\max\{128,8\log(4n)\},\qquad
 \tau_0=\frac{1}{256n^3},\qquad c_n=\frac{1}{2\sqrt n\,(n-1)} .
\]
Suppose that $R\ge R_0$, $B\in\mathcal C_R$, $F(B)=R^2$ and that $\sigma_i(B)=1$
for some $i$. Then there exists a rank-one matrix $X=u\otimes v$ such that
\[
 |v|=1,\qquad \|X\|\le K_n,\qquad \tr X=0,\qquad
 u\cdot E(B)v=0,\qquad E(B)v\ne0 .
\]
Moreover, $\det((I+\tau X)B)=1$ for every real $\tau$, and for this same $X$ we
have
\begin{equation}\label{eq:split}
 F((I\pm\tau X)B)\le F(B)-c_n R\tau^2
 \qquad(0<\tau\le\tau_0).
\end{equation}
Thus the two endpoints have midpoint $B$ and differ by a rank-one matrix.
\end{theorem}

\textit{Construction of the direction.}\enspace
Under the assumptions of Theorem~\ref{thm:rank} put $p=\max_i\log\sigma_i(B)$ and
$-r=\min_i\log\sigma_i(B)$. Since $\sum_i\log\sigma_i(B)=0$ and
$\sum_i\log^2\sigma_i(B)=R^2>0$, we have
\[
 0<p\le(n-1)r,\qquad 0<r\le(n-1)p,\qquad \max(p,r)\ge R/\sqrt n.
\]
It follows that
\begin{equation}\label{eq:extremes}
 \min(p,r)\ge \frac{R}{\sqrt n\,(n-1)},\qquad
 t=\frac pr\in[1/(n-1),n-1].
\end{equation}
Choose a singular value decomposition $B=U\Sigma V^{\mathsf T}$ with
$D=\diag(e^p,1,e^{-r})$ as the leading block of $\Sigma$. If a singular value is
repeated, choose one direction in the corresponding singular subspace. With $M=4n$
put
\[
 x=(M,1,M^{-1})^{\mathsf T},\qquad
 y=(M^{-1},-(1+t),Mt)^{\mathsf T},\qquad Z=x\otimes y.
\]
A direct computation gives
\[
 y^{\mathsf T}x=1-(1+t)+t=0,\qquad x^{\mathsf T}(\log D)y=p-rt=0 .
\]
By \eqref{eq:extremes} and the choice $M=4n$, we have
\[
 \begin{aligned}
 |x|^2&=M^2+1+M^{-2}\le2M^2,\\
 |y|^2&=M^{-2}+(1+t)^2+M^2t^2
        \le M^{-2}+n^2+M^2(n-1)^2\le2M^2n^2.
 \end{aligned}
\]
Extend $x,y$ by zeros to vectors $\widetilde x,\widetilde y\in\R^n$ and put
\[
 u=|y|\,U\widetilde x,\qquad v=U\widetilde y/|y|,\qquad X=u\otimes v .
\]
Then $|v|=1$ and $\|X\|=\|Z\|=|x|\,|y|\le2M^2n=K_n$. Since
$E(B)=U(\log\Sigma)U^{\mathsf T}$, we get
\[
 \tr X=u\cdot v=0,\qquad u\cdot E(B)v=0,\qquad
 |E(B)v|^2=\frac{p^2M^{-2}+r^2M^2t^2}{|y|^2}>0.
\]
By the formula for the determinant of a rank-one perturbation, $\det(I+\tau X)=1+\tau v\cdot u=1$. Writing $D_\tau=(I_3+\tau Z)D$, we obtain
\[
 U^{\mathsf T}(I+\tau X)BV=D_\tau\oplus\Sigma',\qquad
 D_\tau^{-\mathsf T}=(I_3-\tau Z^{\mathsf T})D^{-1},
\]
where $\Sigma'$ denotes the unchanged block of $\Sigma$. We omit this block if
$n=3$. The second identity follows from $Z^2=0$. Since the determinant
remains one, the change in $F$ is the change in the sum of the three
squared logarithms of the singular values of $D_\tau$, even if the two
blocks have singular values in common.

The next lemma allows us to estimate $\log\|D_\tau\|$ and $\log\|D_\tau^{-\mathsf T}\|$ by considering just one column of each matrix. The errors are quadratic in
$\tau$.

\begin{lemma}\label{lem:column}
Let $K>0$ and suppose that $Y\in\R^{3\times3}$ satisfies $\|Y\|\le K$. Assume that
$|\tau|K\le1/4$ and $0<\zeta\le\eta\le e^{-2}$. If $T=(I_3+\tau Y)\diag(1,\eta,\zeta)$, then
\begin{equation}\label{eq:column}
 0\le\log\|T\|-\tfrac12\log |(I_3+\tau Y)e_1|^2
 \le12K^2\tau^2\eta^2 .
\end{equation}
\end{lemma}

\begin{proof}
Write
\[
 T^{\mathsf T}T=
 \begin{pmatrix}a&b^{\mathsf T}\\ b&G\end{pmatrix},
 \qquad a=|(I_3+\tau Y)e_1|^2 .
\]
The inequalities $1-|\tau|K\le |(I_3+\tau Y)e_1|$ and $\|I_3+\tau Y\|\le1+|\tau|K$
give
\[
 a\ge9/16,\qquad \|G\|\le(5/4)^2\eta^2\le1/8 .
\]
Projecting $(I_3+\tau Y)^{\mathsf T}(I_3+\tau Y)e_1$ onto the last two coordinates
and multiplying them by $\eta,\zeta$, respectively, gives $b$. Hence
\[
 |b|\le\eta\|\tau(Y+Y^{\mathsf T})+\tau^2Y^{\mathsf T}Y\|
      \le\eta(2+|\tau|K)K|\tau|\le\tfrac94\eta K|\tau| .
\]
Put $q=\|T\|^2$. Since $q\ge a>\|G\|$, we may normalize a corresponding
eigenvector to have the form $(1,w^{\mathsf T})^{\mathsf T}$. The last two
equations give $w=(qI_2-G)^{-1}b$. Substituting into the first equation, we obtain
\[
 0\le q-a=b^{\mathsf T}(qI_2-G)^{-1}b
      \le \frac{|b|^2}{a-\|G\|}.
\]
It follows that
\[
 0\le \tfrac12\log\frac qa
 \le\frac{q-a}{2a}
 \le\frac{|b|^2}{2a(a-\|G\|)}
 \le\frac{72}{7}K^2\tau^2\eta^2\le12K^2\tau^2\eta^2 .
 \qedhere
\]
\end{proof}

\begin{proof}[Completion of the proof of Theorem~\ref{thm:rank}]
Recall $D_\tau=(I_3+\tau Z)D$. Choose $X$ as above and suppose that $0<|\tau|\le\tau_0$. By \eqref{eq:extremes}
and the choice of constants in the theorem,
\[
 \min(p,r)\ge\max\{128,8\log(4n)\},\qquad
 \max\{1,t\}|\tau|\le K_n|\tau|\le K_n\tau_0=1/8 .
\]
Put
\[
 A=\log\|D_\tau\|-p,\qquad H=\log\|D_\tau^{-\mathsf T}\|-r .
\]
The logarithms of the extreme singular values of $D_\tau$ are $p+A$ and $-r-H$.
Since $\log\det D_\tau=p-r$, the logarithm of the middle singular value is
$(p-r)-(p+A)-(-r-H)=H-A$. It follows that
\begin{equation}\label{eq:energy-change}
 \begin{aligned}
 F((I+\tau X)B)-F(B)
 &=(p+A)^2+(H-A)^2+(-r-H)^2-p^2-r^2\\
 &=2pA+2rH+A^2+(H-A)^2+H^2 .
 \end{aligned}
\end{equation}
Since $p=rt$, the linear terms in $2p\log(1+\tau)+2r\log(1-t\tau)$
cancel. After factoring out $2p$, we must therefore estimate the errors in
$A$ and $H$ with weights $1$ and $t^{-1}$, respectively.

Let $P$ be the matrix interchanging the first and third coordinates. The
identities
\[
 \begin{aligned}
 e^{-p}D_\tau&=(I_3+\tau Z)\diag(1,e^{-p},e^{-p-r}),\\
 P(e^{-r}D_\tau^{-\mathsf T})P^{\mathsf T}
   &=(I_3-\tau PZ^{\mathsf T}P^{\mathsf T})\diag(1,e^{-r},e^{-p-r})
 \end{aligned}
\]
and the estimate $\|Z\|=\|PZ^{\mathsf T}P^{\mathsf T}\|\le K_n$ allow us to apply
Lemma~\ref{lem:column} to both matrices. Since $Ze_1=x/M$ and
$Z^{\mathsf T}e_3=y/M$, the squared norms of the first columns of the two
normalized matrices above are
\[
 \begin{aligned}
 |e_1+\tau x/M|^2&=(1+\tau)^2+(M^{-2}+M^{-4})\tau^2,\\
 |e_3-\tau y/M|^2&=(1-t\tau)^2+\big((1+t)^2M^{-2}+M^{-4}\big)\tau^2.
 \end{aligned}
\]
For $|w|\le1/8$ and $d\ge0$ we have
\[
 0\le\tfrac12\log\big((1+w)^2+d\tau^2\big)-\log(1+w)
 =\tfrac12\log\left(1+\frac{d\tau^2}{(1+w)^2}\right)
 \le\tfrac{32}{49}d\tau^2 .
\]
We also have
\[
 12K_n^2 e^{-2\min(p,r)}
 \le\frac{12(32n^3)^2}{(4n)^{16}}
 =\frac{3}{2^{20}n^{10}}\le\frac1{32n}.
\]
Put $e_A=A-\log(1+\tau)$ and $e_H=H-\log(1-t\tau)$. Combining the preceding
estimates with \eqref{eq:column} gives
\begin{equation}\label{eq:extreme-shifts}
 \begin{aligned}
 0\le e_A&\le\left(M^{-2}+M^{-4}+\frac1{32n}\right)\tau^2,\\
 0\le e_H&\le\left((1+t)^2M^{-2}+M^{-4}+\frac1{32n}\right)\tau^2 .
 \end{aligned}
\end{equation}
By \eqref{eq:extremes}, \eqref{eq:extreme-shifts} and the assumption $n\ge3$, we
obtain
\begin{align*}
 0\le e_A+t^{-1}e_H
 &\le\left(\frac{3+t+t^{-1}}{M^2}
       +\frac{1+t^{-1}}{M^4}+\frac{1+t^{-1}}{32n}\right)\tau^2\\
 &\le\left(\frac{2n+1}{16n^2}+\frac{n}{(4n)^4}+\frac1{32}\right)\tau^2
 \le\left(\frac7{144}+\frac3{12^4}+\frac1{32}\right)\tau^2
 <\frac{\tau^2}{8}.
\end{align*}
We use the weighted sum to bound $2pA+2rH$. For the separate estimates
of $|A|$ and $|H|$, nonnegativity gives
\[
 0\le e_A\le\tau^2/8,\qquad 0\le e_H\le t\tau^2/8 .
\]
When $|w|\le1/8$, the integral identities
\[
 \log(1+w)=w\int_0^1\frac{\dd v}{1+vw}
          =w-w^2\int_0^1\frac{v\dd v}{1+vw}
\]
imply $|\log(1+w)|\le8|w|/7$ and $\log(1+w)\le w-4w^2/9$. The first inequality and
the nonnegativity of $e_A,e_H$ give
\[
 \begin{aligned}
 |A|&\le\tfrac87|\tau|+\tfrac18\tau^2\le 2|\tau|,\qquad
 |H|&\le\tfrac87 t|\tau|+\tfrac18 t\tau^2\le 2t|\tau| .
 \end{aligned}
\]
Using the second inequality and the identity $rt=p$, we obtain
\begin{align*}
 2pA+2rH
 &\le2(p-rt)\tau-\tfrac89(p+rt^2)\tau^2+2p(e_A+t^{-1}e_H)\\
 &\le-\tfrac89p(1+t)\tau^2+\tfrac14p\tau^2
 \le-\tfrac{23}{36}p(1+t)\tau^2 .
\end{align*}

It remains to bound the three squares in \eqref{eq:energy-change}.
Now $(1+t)/p=1/p+1/r\le1/64$, so that
\begin{align*}
 A^2+(H-A)^2+H^2
 &\le 4\big(1+(1+t)^2+t^2\big)\tau^2\le8(1+t)^2\tau^2\le\tfrac18p(1+t)\tau^2.
\end{align*}
Substituting these bounds into \eqref{eq:energy-change} and using
\eqref{eq:extremes}, we get
\begin{align*}
 F((I+\tau X)B)-F(B)
 &\le-\left(\tfrac{23}{36}-\tfrac18\right)p(1+t)\tau^2
 =-\tfrac{37}{72}p(1+t)\tau^2\\
 &\le-\tfrac12p\tau^2\le-\frac{R\tau^2}{2\sqrt n\,(n-1)} .
\end{align*}
This holds for every $0<|\tau|\le(256n^3)^{-1}$. Thus the same matrix $X$ gives
\eqref{eq:split} for both signs. If $0<\tau\le\tau_0$, the difference of the two
endpoints is $2\tau XB$, which has rank one since $B$ is invertible.
\end{proof}

\section{A one-sided divergence estimate}\label{sec:div}

We return to case~\textup{(II)} of Lemma~\ref{lem:band} and to the quartic
energy $\cE$. By \eqref{eq:variation}, $D\cE(B)$ is invertible in this case.
Using orthonormal coordinates at the center of a patch, we freeze $B$ there
and put $T=\bigl((D\cE(B))^{\mathsf T}\bigr)^{-1}$. Both matrices are
constant throughout the cube, so differentiating $TU$ produces no derivative
of $T$. For any vector field $U$ we have
\[
 D\cE(B):D(TU)=\tr\bigl((D\cE(B))^{\mathsf T}TDU\bigr)=\Div U .
\]
Lemma~\ref{lem:local-combined} estimates the error from replacing the
actual differential by its value at the center.
Thus, if we subtract a small multiple of $TU$ from the coordinate map, the first
variation of the energy is negative wherever $\Div U$ is positive. We need this
decrease only on the small set where we continue the construction. If the field
vanishes on the boundary of a cube $Q$, we have $\int_Q\Div U=0$. We must
therefore allow some negative divergence off this set if the set has positive
measure.

\begin{theorem}\label{thm:div}
Let $n\ge2$, let $Q\subset\R^n$ be an open cube, and fix $0<\eps<1$. Suppose that
$E\subset Q$ is measurable and $|E|\le(\eps/4)|Q|$. Then there exists a vector
field $U\in
W^{1,\infty}(Q;\R^n)$ whose continuous representative vanishes on $\partial Q$ and
for which
\begin{equation}\label{eq:div-main}
 \Div U\ge \mathbf{1}_E-\eps\quad\text{a.e. in }Q,\qquad
 \|DU\|_\infty\le C_n\eps^{-(n+1)} .
\end{equation}
Its extension by zero is Lipschitz on $\R^n$ with the same bound.
\end{theorem}

The difference $\Div U-(\mathbf{1}_E-\eps)$ is nonnegative and has integral
$\eps|Q|-|E|$. Since we seek a lower bound for $\Div U$, it suffices in the dual
problem to test against nonnegative functions. We use this positivity to control
the mass near $\partial Q$. For related endpoint estimates and for the divergence
equation at the critical exponent we refer to~\cite{Ornstein,BB}. In this section
we use the Frobenius norm for matrices.

\subsection{A dual formulation}
By translating, rotating and rescaling the cube we may assume for the moment that
$Q=(0,1)^n$. Denote by $\mathcal V$ the space of Lipschitz maps $\overline Q\to\R^n$ that vanish on $\partial Q$. Set
\[
 Z=\{DV:V\in\mathcal V\},\qquad
 N(f)=\sup_{\substack{V\in\mathcal V\\\|DV\|_\infty\le1}}
             \int_Q f\Div V\qquad (f\in L^1(Q)).
\]
Our aim is the dual estimate
\[
 \int_Q f(\mathbf{1}_E-\eps)\le C_n\eps^{-(n+1)}N(f)
 \qquad(f\in L^1(Q),\ f\ge0).
\]
By homogeneity we may normalize a nonzero $f\ge0$ by $\int_Q f=1$.
Since $N$ vanishes on constants, $N(f)=N(f-1)$. The positive and negative
parts of $f-1$ have equal integrals, since $|Q|=1$. Hence
\[
 \begin{aligned}
 \int_Q f(\mathbf{1}_E-\eps)
 &= |E|-\eps+\int_E(f-1)\\
 &\le |E|-\eps+\int_Q(1-f)_+
 \le -3\eps/4+\int_Q(1-f)_+ .
 \end{aligned}
\]
Here we used $|E|\le\eps/4$. The term $-3\eps/4$ absorbs an error
of order $\eta$ if we take $\eta$ to be a sufficiently small multiple
of $\eps$. It therefore suffices to prove that for $0<\eta<1/(8(n+1))$,
\begin{equation}\label{eq:deficit}
 \int_Q(1-f)_+\le C_n\big(\eta+\eta^{-n-1}N(f)\big).
\end{equation}

\begin{lemma}\label{lem:representation}
The space $Z$ is weak-star closed. Moreover, for every $f\in L^1(Q)$ we can find
$M\in L^1(Q;\R^{n\times n})$ with $\|M\|_1\le 2N(f)$ such that $\nabla f=\Div M$
in $\mathcal D'(Q)$. Here we take the divergence of each row separately.
\end{lemma}

\begin{proof}
\textit{The range of the gradient.}\enspace
A bounded matrix field $G$ belongs to $Z$ if and only if its extension by zero
$\widetilde G$ satisfies
\[
 \partial_k\widetilde G_{ij}=\partial_j\widetilde G_{ik}
 \quad\text{in }\mathcal D'(\R^n),\qquad 1\le i,j,k\le n.
\]
For necessity, write $G=DV$ with $V\in\mathcal V$ and extend $V$ by zero. The
extension is Lipschitz with the same bound, as one sees by considering the first
point at which a segment leaves $Q$. Its gradient is $\widetilde G$ almost
everywhere, so each row of $\widetilde G$ is curl-free in the sense of
distributions.

Conversely, convolve $\widetilde G$ with a smooth approximate identity. Each row
of the resulting matrix field is curl-free. For a smooth curl-free row $g$ the
function
\[
 v(x)=\int_0^1g(x_*+t(x-x_*))\cdot(x-x_*)\dd t
\]
has gradient $g$. This follows by differentiating under the integral sign and
integrating with respect to $t$. Choose the same point $x_*\notin\overline Q$ for
all rows and all radii. Denote the resulting vector potentials by $v_a$.
They have a common Lipschitz bound and
$|v_a(x)|\le C\|G\|_\infty|x-x_*|$. A diagonal application of the
Arzel\`a--Ascoli theorem on compact balls gives a subsequence converging
locally uniformly to $v$. For $\phi\in C_c^\infty(\R^n)$,
\[
 \int v_i\,\partial_j\phi
 =\lim_{a\to0}\int (v_a)_i\,\partial_j\phi
 =-\lim_{a\to0}\int (Dv_a)_{ij}\phi
 =-\int \widetilde G_{ij}\phi ,
\]
where the limits are taken along this subsequence and the last equality
uses convergence of the mollifications in distributions. Since $n\ge2$, the
exterior of the closed cube is connected. The limiting map has zero gradient
there and vanishes at $x_*$, so it is zero throughout the exterior and, by
continuity, on the boundary. This proves
the characterization. Each curl equation defines a weak-star closed set, since
testing the equation involves only pairings with $L^1$ functions.

\textit{The representation of $\nabla f$.}\enspace
Let $Z_\perp$ be the preannihilator of $Z$ in $L^1$. By weak-star closedness we have $(Z_\perp)^\perp=Z$.
The unit ball of $Z$ is symmetric about zero, so taking the absolute value of the
pairing does not change its supremum. The duality theorem for the
quotient space $L^1/Z_\perp$ (see~\cite{Rudin}) gives
\[
 N(f)=\sup_{\substack{G\in Z\\\|G\|_\infty\le1}}\int_Q fI:G
      =\inf_{H\in Z_\perp}\|fI-H\|_1.
\]
Choose $H\in Z_\perp$ so that $M=fI-H$ satisfies $\|M\|_1\le2N(f)$. If $N(f)=0$,
we may take $H=fI$ since $Z_\perp$ is closed. For $\phi\in C_c^\infty(Q)$
take $V=\phi e_i$. As $DV\in Z$ and $H$ annihilates $Z$,
\[
 \int_Q f\,\partial_i\phi=\int_Q M:DV
 =\sum_j\int_Q M_{ij}\partial_j\phi .
\]
This proves the first identity below. Differentiating it in $x_i$ and
summing over $i$ gives the second.
\begin{equation}\label{eq:pressure}
 \partial_i f=\sum_j\partial_j M_{ij},\qquad
 \Delta f=\sum_{i,j}\partial_i\partial_jM_{ij}
 \quad\text{in }\mathcal D'(Q).
\end{equation}
\end{proof}

\subsection{The mass near the boundary and the interior average}

Put $d(x)=\dist(x,\partial Q)$, $Q_a=\{x\in Q:d(x)>a\}$ and
$x_0=(1/2,\ldots,1/2)$. Choose a nonnegative radial function $\varphi\in C_c^\infty(B(0,1))$ with integral one. Let $\varphi_a(x)=a^{-n}\varphi(x/a)$ and
$f_a=f*\varphi_a$, where we extend $f$ by zero before taking the convolution.

\begin{lemma}\label{lem:interior}
Suppose that $0<\eta<1/(8(n+1))$, $f\ge0$ and $\int_Q f=1$. Then we have
\[
 \int_{Q\setminus Q_{2\eta}} f\le C_n(\eta+N(f)),\qquad
 \inf_{Q_\eta} f_\eta\ge1-C_n\big(\eta+\eta^{-n-1}N(f)\big).
\]
\end{lemma}

\begin{proof}
To estimate the mass near the boundary, consider the test field
\[
 V(x)=(x_0-x)\min\{d(x),2\eta\}\in\mathcal V,\qquad\|DV\|_\infty\le C_n .
\]
Wherever there is a unique nearest face we have $(x_0-x)\cdot\nabla d=1/2-d$. Thus
almost everywhere in the cube,
\[
 \Div V=
 \begin{cases}
 1/2-(n+1)d\ge1/4,& d<2\eta,\\
 -2n\eta,&d>2\eta .
 \end{cases}
\]
Using this field in the definition of $N(f)$, we obtain
\begin{equation}\label{eq:collar}
 \tfrac14\int_{Q\setminus Q_{2\eta}}f
 \le \int_Q f\Div V+2n\eta\le C_nN(f)+2n\eta .
\end{equation}
Choose $M$ as in Lemma~\ref{lem:representation} and put $M_a=M*\varphi_a$,
extending the matrix field by zero before convolution. In $Q_\eta$,
\eqref{eq:pressure} gives $\partial_i f_\eta=\sum_j M_{ij}*\partial_j\varphi_\eta$,
where $\|\nabla\varphi_\eta\|_\infty=\eta^{-n-1}\|\nabla\varphi\|_\infty$.
Also, by Fubini's theorem,
\[
 \int_{Q_\eta} f_\eta(x)\dd x
 =\int_Q f(y)\left(\int_{Q_\eta}\varphi_\eta(x-y)\dd x\right)\dd y .
\]
The inner integral equals one for $y\in Q_{2\eta}$, since
$B(y,\eta)\subset Q_\eta$. Using $\|M\|_1\le2N(f)$ and
\eqref{eq:collar}, we find
\[
 \|\nabla f_\eta\|_{L^\infty(Q_\eta)}\le C_n\eta^{-n-1}N(f),\qquad
 \int_{Q_\eta} f_\eta\ge\int_{Q_{2\eta}} f\ge 1-C_n(N(f)+\eta).
\]
Since $Q_\eta$ is convex, the gradient bound controls the
oscillation of $f_\eta$ on $Q_\eta$. The infimum of $f_\eta$ is at least its
average minus this oscillation. Using $|Q_\eta|\le1$, we obtain
\begin{equation}\label{eq:lower-mean}
 \inf_{Q_\eta}f_\eta\ge1-C_n\big(\eta+\eta^{-n-1}N(f)\big).
\end{equation}
\end{proof}

\subsection{A weak type estimate for the Hessian of a potential}

We use \eqref{eq:pressure} and the next lemma to compare $f$ with $f_\eta$. Let
$\mathcal G$ denote the radial fundamental solution normalized by
$\Delta\mathcal G=\delta_0$. For $n=2$ it is a multiple of $\log|x|$, and for
$n>2$ it is a multiple of $|x|^{2-n}$. Set
$T_{ij}g=\partial_i\partial_j(\mathcal G*g)$. We recall the following weak type
$(1,1)$ estimate of Calder\'on and Zygmund~\cite{CZ,Stein}.
We include the proof for the normalization $\Delta\mathcal G=\delta_0$ used below.

\begin{lemma}\label{lem:weak}
If $g\in C_c^\infty(\R^n)$ and $1\le i,j\le n$, then
\begin{equation}\label{eq:weak}
 |\{x:|T_{ij}g(x)|>\lambda\}|\le C_n\lambda^{-1}\|g\|_1\qquad(\lambda>0).
\end{equation}
\end{lemma}

\begin{proof}
Put $h=\mathcal G*g$. Two integrations by parts give
\[
 \int_{\R^n}|D^2h|^2=\int_{\R^n}|\Delta h|^2=\int_{\R^n}|g|^2.
\]
The boundary term is bounded in absolute value by $C_n\int_{\partial B(0,A)}|\nabla h|\,|D^2h|$. This bound tends to zero, since the two factors in the
integrand are $O_g(A^{1-n})$ and $O_g(A^{-n})$, respectively. The same estimates
hold for the logarithmic kernel when $n=2$. Thus $T_{ij}$ extends to a bounded
operator on $L^2$. Away from the origin its kernel
$K_{ij}=\partial_i\partial_j\mathcal G$ satisfies $|\nabla K_{ij}(x)|\le
C_n|x|^{-n-1}$.

Choose the maximal dyadic cubes $P$ on which the average of $|g|$ is greater than
$\lambda$. These cubes are pairwise disjoint and their total volume is at most
$\|g\|_1/\lambda$. Comparing each cube with its parent, we see that the average on
the cube is at most $2^n\lambda$. Replace $g$ on each $P$ by its average $g_P$.
Denote the resulting function by $g_0$ and put $b_P=(g-g_P)\mathbf{1}_P$. By the
dyadic differentiation theorem, $|g|\le\lambda$ almost everywhere outside the
cubes. Hence
\[
 \|g_0\|_2^2\le2^n\lambda\|g\|_1,\qquad
 \int_P b_P=0,\qquad\sum_P\|b_P\|_1\le2\|g\|_1 .
\]
The $L^2$ estimate gives $|\{|T_{ij}g_0|>\lambda/2\}|\le C_n\|g\|_1/\lambda$.

Let $P^*$ be the cube obtained by dilating $P$ by a factor of $4\sqrt n$ about its
center $z_P$. For $x\notin
P^*$ we have
\[
 \begin{aligned}
 |T_{ij}b_P(x)|&=\left|\int_P\big(K_{ij}(x-y)-K_{ij}(x-z_P)\big)b_P(y)\dd y\right|\\
 &\le C_n\frac{\ell(P)}{|x-z_P|^{n+1}}\|b_P\|_1 ,
 \end{aligned}
\]
where $\ell(P)$ is the side length of the cube. The integral representation
follows by smooth approximation and convergence in $L^2$ off the support.
The radial integral is bounded independently of $P$, since
$\ell(P)\int_{c_n\ell(P)}^\infty r^{-2}\dd r=1/c_n$. Summing gives
\[
 \int_{\R^n\setminus\bigcup_P P^*}\left|T_{ij}\sum_P b_P\right|
 \le C_n\sum_P\|b_P\|_1\le C_n\|g\|_1 .
\]
Indeed, disjointness and subtraction of the mean give
\[
 \sum_P\|b_P\|_2^2=\sum_P\left(\int_P |g|^2-|P|\,|g_P|^2\right)
 \le\|g\|_2^2 .
\]
The partial sums thus converge in $L^2$, and so do their images under
$T_{ij}$. Passing to a subsequence converging almost everywhere, we
obtain the asserted bound by Fatou's lemma. Chebyshev's inequality and the estimate for the volume of
$\bigcup_P P^*$ now give \eqref{eq:weak}.
\end{proof}

\subsection{From the estimate for densities to the divergence inequality}

The identity for $\nabla f$ holds only in $Q$. To avoid boundary terms when
applying Lemma~\ref{lem:weak}, we use a kernel supported in a ball of radius
$\eta$, namely the fundamental solution minus its mollification.

\begin{proof}[Proof of Theorem~\ref{thm:div}]
Put $L_\eta=\mathcal G-\mathcal G*\varphi_\eta$. By radial symmetry of the
mollifier and the mean value property for harmonic functions,
\[
 \supp L_\eta\subset\overline{B(0,\eta)},\qquad\Delta L_\eta=\delta_0-\varphi_\eta .
\]
If $0<a<\eta$ and $x\in Q_{\eta+a}$, then $\overline{B(x,\eta)}\subset
Q_a$. Thus no derivative across $\partial Q$ is taken. We first use
$\Delta L_\eta=\delta_0-\varphi_\eta$ and substitute \eqref{eq:pressure}
for $\Delta f_a$ within this ball. Only then do we expand $L_\eta$ and
transfer the two derivatives to the fundamental solution on $\R^n$.
This gives
\[
 \begin{aligned}
 f_a-f_a*\varphi_\eta
 &=L_\eta*\Delta f_a=\sum_{i,j} L_\eta*\partial_i\partial_j(M_a)_{ij}=\sum_{i,j} T_{ij}\big((M_a)_{ij}-(M_a)_{ij}*\varphi_\eta\big).
 \end{aligned}
\]
Each function to which we apply the operator in the last line
is smooth and compactly supported, and its $L^1$ norm is at most $2\|M\|_1$.
Applying \eqref{eq:weak} on $\R^n$ to each summand with threshold $\lambda/n^2$ and using
$\|M\|_1\le2N(f)$, we obtain
\[
 \big|\{x\in Q_{\eta+a}:|f_a(x)-(f_a*\varphi_\eta)(x)|>\lambda\}\big|
 \le C_n N(f)/\lambda \qquad(\lambda>0).
\]

We now keep $\eta$ and $\lambda$ fixed and choose $0<a_k<\eta$ with $a_k\downarrow0$. For the
extension by zero of $f$ we have $f_{a_k}\to f$ almost everywhere and in
$L^1(\R^n)$. Hence
\[
 \|f_{a_k}*\varphi_\eta-f_\eta\|_\infty
 \le \|f_{a_k}-f\|_1\|\varphi_\eta\|_\infty\longrightarrow0 .
\]
Since $Q_{\eta+a_k}\uparrow Q_\eta$ and the inequality defining the superlevel
sets is strict, we have almost everywhere
\[
 \mathbf{1}_{Q_\eta}\mathbf{1}_{\{|f-f_\eta|>\lambda\}}
 \le\liminf_{k\to\infty}\mathbf{1}_{Q_{\eta+a_k}}
       \mathbf{1}_{\{|f_{a_k}-f_{a_k}*\varphi_\eta|>\lambda\}} .
\]
Integrating and applying Fatou's lemma, we get
\[
 |\{x\in Q_\eta:|f(x)-f_\eta(x)|>\lambda\}|\le C_n N(f)/\lambda .
\]

We now take $\lambda=\eta$. The part of the cube within this distance of the
boundary has measure at most $2n\eta$. There and on the exceptional set we use the
bound $(1-f)_+\le1$, since $f\ge0$. On the remainder of $Q$ we have $f\ge
f_\eta-\eta$. Thus \eqref{eq:lower-mean} gives
\[
 \int_Q(1-f)_+
 \le 2n\eta+\frac{C_n}{\eta}N(f)+\eta+
          C_n\big(\eta+\eta^{-n-1}N(f)\big).
\]
This proves \eqref{eq:deficit} since $\eta<1$. Recalling that $\int_Q(f-1)=0$, we
obtain
\[
 \begin{aligned}
 \int_Q f(\mathbf{1}_E-\eps)
 &\le |E|-\eps+\int_Q(f-1)_+=|E|-\eps+\int_Q(1-f)_+\\
 &\le -3\eps/4+C_n\eta+C_n\eta^{-n-1}N(f).
 \end{aligned}
\]

Choose $\eta=c_n\eps$ so that $C_nc_n\le1/4$ and $c_n<1/(8(n+1))$. For a nonzero
nonnegative $f\in L^1(Q)$, apply the preceding estimate to $f/\|f\|_1$ and
multiply by $\|f\|_1$. The case $f=0$ is immediate. Thus
\begin{equation}\label{eq:separation}
 \int_Q f(\mathbf{1}_E-\eps)\le A N(f)
 \quad(f\in L^1(Q),\ f\ge0),\qquad A=C'_n\eps^{-n-1}.
\end{equation}

To recover the vector field, set
\[
 \mathcal K=\{\Div V:V\in\mathcal V,\ \|DV\|_\infty\le A\}.
\]
Our goal is $\mathbf{1}_E-\eps\in\mathcal K-L^\infty_+(Q)$.
This is equivalent to finding a divergence in $\mathcal K$ that dominates
$\mathbf{1}_E-\eps$ almost everywhere.
By Lemma~\ref{lem:representation}, $Z$ is weak-star closed. Hence its closed ball
of radius $A$ is weak-star compact by the Banach--Alaoglu theorem. The trace is
weak-star continuous, so $\mathcal K$ is weak-star compact as well. Its sum with
the weak-star closed cone $-L^\infty_+(Q)$ is therefore weak-star closed.

We separate in the topology $\sigma(L^\infty,L^1)$, whose continuous
linear functionals are integration against $L^1$ functions. If
$\mathbf{1}_E-\eps$ did not belong to this sum, the strict separation
theorem~\cite{Rudin} would give $f\in L^1(Q)$ such that
\[
 \int_Q f(\mathbf{1}_E-\eps)>
 \sup_{g\in\mathcal K-L^\infty_+(Q)}\int_Q fg .
\]
The supremum is finite. Hence $f\ge0$ almost everywhere, as we see by taking
$g=-m\mathbf{1}_{\{f<0\}}$ and letting $m\to\infty$. The supremum over
the negative cone is now attained at zero. Writing $V=AW$ in the
definition of $\mathcal K$, we see that the remaining supremum is
$A N(f)$, contrary to \eqref{eq:separation}. It follows that
$\mathbf{1}_E-\eps\in\mathcal K-L^\infty_+(Q)$. Thus some $U\in\mathcal V$ with
$\|DU\|_\infty\le A$ satisfies $\Div U\ge\mathbf{1}_E-\eps$ almost everywhere in
$Q$. This proves \eqref{eq:div-main} for the unit cube.

For an arbitrary cube use the change of variables $x=b+\ell Oy$, where $O$ is
orthogonal. Let $U_0$ be the solution obtained on the unit cube and put $U(x)=\ell O U_0(y)$. Then $DU(x)=O DU_0(y)O^{\mathsf T}$, so both the divergence and the
norm are preserved.
The affine change of variables preserves the zero boundary values.
The segment argument in Lemma~\ref{lem:representation} gives the same
Lipschitz bound for the extension by zero.
\end{proof}

\section{Local correction of distortion}\label{sec:correction}

Consider one step $g_j:M_j\to M_{j+1}$ in Proposition~\ref{prop:geometry}. By
\eqref{eq:tangent}, composing a coordinate map with $g_j^{-1}$ changes the
logarithm of each singular value by at most $C\delta^2$. When the energy is $s^4$,
the resulting increase in energy is at most $Cs^3\delta^2=Cs^{23}$, as we shall
verify in Section~\ref{sec:iteration}.

Before composing with $g_j^{-1}$, we lower the energy at the points of $M_j$ that
remain active at the next step. We use the periodic perturbation
\eqref{eq:wave} in case~\textup{(I)} of Lemma~\ref{lem:band} and the
divergence estimate of Theorem~\ref{thm:div} in case~\textup{(II)}.
With $c_2$ as in
\eqref{eq:wavegain}, put
\begin{equation}\label{eq:correction-parameters}
 \gamma=s^{11},\qquad \delta=s^{10},\qquad a=\lambda=s^8,\qquad
 c_3=\min\{1/2,c_2/4\},\qquad \mu=c_3s^{22}.
\end{equation}
The parameter $a$ fixes the chart size and $\lambda$ the oscillation amplitude.
At full amplitude the gain is of order $s^6\lambda^2=s^6(s^8)^2=s^{22}$,
which determines the size of $\mu$.
For the divergence correction the relative change in the differential
is of order $\mu s^{-9}=c_3s^{13}$.
Throughout this section we use the notation
\[
 M=M_j,\quad r=r_j|_M,\quad O=O_j=\{r>0\},\quad
 \rho=r_{j+1}\circ g_j,\quad A=A_j=g_j^{-1}(O_{j+1})=\{\rho>0\}.
\]

\begin{proposition}\label{prop:correction}
There exist dimensional constants $\epsilon_*,C_{\rm new}>0$ such that for each
$M_*\ge1$ we can choose constants $s_{\rm loc},C>0$ and an integer $N\ge1$,
depending only on $n,M_*$, with the following property. Suppose that the step
under consideration satisfies the estimates of Proposition~\ref{prop:geometry}
with the parameters in \eqref{eq:correction-parameters}, where $0<s\le s_{\rm loc}$, $0<\epsilon\le\epsilon_*$ and $0<\tau\le s^{10}$. Let $H:M\to\R^n$ be a
bi-Lipschitz homeomorphism that is smooth on $O$ and satisfies
\begin{equation}\label{eq:q6ind}
 \cE(DH)\le s^4,\qquad r\|\nabla^2H\|\le M_*\|DH\|\qquad (p\in O).
\end{equation}
Then there exists a bi-Lipschitz homeomorphism $\widetilde H:M\to\R^n$ that agrees
with $H$ on $M\setminus O$, is smooth on $A$ and satisfies
\begin{align}
 \Lip(\widetilde H\circ H^{-1}-\id)&\le Cs^8,\qquad
 |\widetilde H-H|\le Ca r\|DH\|\quad(p\in O),\label{eq:displ}\\
 \cE(D\widetilde H)&\le s^4-\mu/2\qquad(p\in A),\label{eq:gain}\\
 \|\nabla^2\widetilde H\|&\le
 \left(\frac{s^{-N}}{r}+\frac{C_{\rm new}s^{13}}{\rho}\right)\|DH\|
 \qquad(p\in A).\label{eq:hess}
\end{align}
In particular, $N$ is independent of $\tau$, of the number $J$ of steps in the
approximation of $\Gamma$, and of the bi-Lipschitz constant of $H$.
\end{proposition}

The proof gives $N=2+48D$, where $D$ is the number of colors in the
covering constructed in Section~5.1 and depends only on $n$.
Only points of $A$ are carried into the next active set. In \eqref{eq:displ}
the Lipschitz bound is global and the displacement bound holds on $O$.
We need \eqref{eq:gain} and \eqref{eq:hess} only on $A$.
The choice of $\ell$ enters only through the Lipschitz bound in
\eqref{eq:geo-radii}. For the enlargement factor $L$ we use only
the inclusion $A\subset V_j$.
The bound $\tau\le s^{10}$ suffices here. We use the exponential decay
in \eqref{eq:geopowers} in Section~\ref{sec:iteration}.

The first term in \eqref{eq:hess} accounts for derivatives of the amplitudes
and the phase. We smooth the amplitudes at radius $\kappa l_i$, with
$l_i\asymp ar$ on the chart. The second term comes from smoothing the
divergence correction at radius $b_0\rho$. After multiplication by $\rho$, the two
coefficients in \eqref{eq:hess} are bounded by $\tau s^{-N}$ and
$C_{\rm new}s^{13}$, respectively.

If $O=\varnothing$, we may take $\widetilde H=H$. We assume from now on that
$O\ne\varnothing$. We use $C_n$ for constants depending only on the dimension and
allow $C$ to depend also on $M_*$. Since $A\subset V_j$,
Proposition~\ref{prop:geometry} gives
\[
 0\le\rho\le\tau r,\qquad
 \HH^n(A\cap B(p,a r(p)))\le\epsilon(a r(p))^n\qquad(p\in O).
\]
In the graph coordinates $\phi$ over a tangent plane, the Lipschitz constant of
$\rho\circ\phi$ is bounded by a dimensional constant, and
$\|D^2(\rho\circ\phi)\|\le
C_n/(\rho\circ\phi)$ wherever the function is positive. We take all covariant
derivatives with respect to the induced metric.

\subsection{Variation of the differential on a coordinate patch}

We choose the coordinate patches so that the strain varies by at most $C_0s^8$ on
each patch, as required in Lemma~\ref{lem:band}. We then color the patches and use
one frequency for each color.

Put $l(p)=c_{\rm ch} a r(p)$, where $c_{\rm ch}>0$ depends only on the dimension.
Choose a maximal disjoint family of ambient balls $B(p_i,l(p_i)/100)$ with centers
$p_i\in O$. Write $l_i=l(p_i)$ and $Q_i=(-l_i,l_i)^n$, so
$|Q_i|=(2l_i)^n$. Identify $T_{p_i}M$
isometrically with $\R^n$, and denote the corresponding graph parametrization by
\[
 \phi_i:4Q_i\longrightarrow M,\qquad \phi_i(0)=p_i .
\]
First choose $c_{\rm ch}$ sufficiently small and then impose a dimensional upper
bound on $a$. The charts then extend to a neighborhood of $\overline{4Q_i}$, are
$2$-bi-Lipschitz and map the closed cube into $B(p_i,a r(p_i))\subset\R^{n+1}$.
Since $r(p_i)/2\le r\circ\phi_i\le2r(p_i)$ throughout the chart, its image is
contained in $O$.

Put $B_i^*=B(p_i,9\sqrt n\,l_i)$. This ball contains the image of the closed cube.
If $B_i^*\cap B_j^*\ne\varnothing$, then
\[
 |l_i-l_j|\le9\sqrt n\,\Lip(l)(l_i+l_j)
 \le (l_i+l_j)/3,\qquad l_i/2\le l_j\le2l_i .
\]
Given $p\in O$, maximality gives an $i$ for which the balls of radii
$l(p)/100$ and $l_i/100$ meet. The same comparison yields
\[
 |p-p_i|<(l(p)+l_i)/100\le3l_i/100<c_g r(p_i).
\]
Thus $p$ belongs to the single graph at $p_i$. Its inverse coordinate
is the orthogonal projection of $p-p_i$ onto $T_{p_i}M$, so
$\|\phi_i^{-1}(p)\|_\infty\le|p-p_i|<l_i/2$ and $p\in\phi_i(\tfrac12 Q_i)$.

Fix $i$. For every $j$ with $B_j^*\cap B_i^*\ne\varnothing$, the ball
$B(p_j,l_j/100)$ lies in $B(p_i,28\sqrt n\,l_i)$. Since these balls are disjoint,
\[
 \sum_{j:\,B_j^*\cap B_i^*\ne\varnothing}(l_i/200)^{n+1}
 \le (28\sqrt n\,l_i)^{n+1}.
\]
The family is countable and locally finite in $O$, since $l$ is locally bounded
away from zero there and the same comparison of radii holds near each point.
Coloring the charts successively, we need at most $D=D(n)$ colors to ensure that
the images of the closed cubes of any one color are disjoint. In particular the
multiplicity is at most $D$. From now on $D$ denotes this coloring bound,
independent of $s$ and $M_*$.
The images of the half cubes cover $O$. We support each cutoff or
divergence field in $\overline Q_i$, smooth within $2Q_i$ and estimate
derivatives on $4Q_i$. Disjointness within one color lets us add the
oscillations simultaneously. The bound $D$ controls the sum when we
combine the two corrections.

We estimate the variation of $DH$ on a chart in terms of its norm at the center.
Put
\[
 H_i=H\circ\phi_i,\qquad B_i=DH_i(0),\qquad m_i=\|B_i\|,\qquad E_i=E(B_i).
\]

\begin{lemma}\label{lem:frozen-differential}
If $s$ is sufficiently small, then $\cond B_i\le e^{2s}$ and the following
estimates hold on $4Q_i$.
\begin{align}
 \|DH_i-B_i\|+l_i\|D^2H_i\|&\le C_n(1+M_*)a m_i,\notag\\
 |E(DH(\phi_i(y)))-E_i|&\le C_n(1+M_*)a .\label{eq:q6freeze}
\end{align}
\end{lemma}

\begin{proof}
The lower Lipschitz bound for $H$ implies that $DH$ is invertible throughout $O$.
Since $D\phi_i(0)$ is an isometry, it follows from \eqref{eq:quartic} and
\eqref{eq:q6ind} that $\log\cond B_i\le2s$. The estimates for the graph give the
following bounds for the metric $\mathfrak g_i=D\phi_i^{\mathsf T}D\phi_i$ and its
Christoffel symbols.
\[
 \|D\mathfrak g_i\|+|\Gamma(\mathfrak g_i)|\le C_n/r(p_i).
\]
For $H_i=H\circ\phi_i$ the coordinate formula is
\[
 \partial_{\alpha\beta}H_i=
 \nabla^2H[\partial_\alpha\phi_i,\partial_\beta\phi_i]
 +\sum_{\ell=1}^n\Gamma^\ell_{\alpha\beta}(\mathfrak g_i)\partial_\ell H_i .
\]
Since $(D\phi_i)^{-1}$ is the restriction of an orthogonal projection,
$\|DH(\phi_i(y))\|\le\|DH_i(y)\|$. Thus \eqref{eq:q6ind} gives
\[
 \|D^2H_i(y)\|\le C_n(1+M_*)\|DH_i(y)\|/r(p_i).
\]
Since $DH_i$ is smooth and invertible, the function $t\mapsto\log\|DH_i(ty)\|$ is
absolutely continuous on $[0,1]$. For almost every $t$ we have
\[
 \left|\frac{\dd}{\dd t}\log\|DH_i(ty)\|\right|
 \le\frac{\|D^2H_i(ty)\|\,|y|}{\|DH_i(ty)\|}
 \le C_n(1+M_*)a .
\]
Taking the right hand side to be less than $\log 2$, we get
$m_i/2\le\|DH_i\|\le2m_i$. Substituting this into the estimate for $D^2H_i$ and
integrating along the same segment gives the first line of \eqref{eq:q6freeze}.

To prove the second line we must also estimate the change in the metric away from
the center. The matrix $E(DH(\phi_i(y)))$ is the trace-free part of one half of
the logarithm of
\[
 m_i^{-2}DH_i(y)\mathfrak g_i(y)^{-1}DH_i(y)^{\mathsf T}.
\]
The scalar factor $m_i^{-2}$ makes no contribution to the trace-free part.
Since $\sigma_{\min}(B_i)\ge e^{-2s}m_i$ and
$\|DH_i-B_i\|\le C_n(1+M_*)a m_i$, we have
$\sigma_{\min}(DH_i)\ge m_i/2$ for small $s$. Together with
$\mathfrak g_i(0)=I$ and $\|\mathfrak g_i-I\|\le C_na$, this shows that the matrices in the
display lie in a fixed compact subset of the cone of positive definite matrices.
Each is within distance $C_n(1+M_*)a$ of the matrix at the center. The estimate
follows from smoothness of the logarithm on this set. We also record the bound
$m_i\le2\|DH(\phi_i(y))\|$, which follows from the first line of
\eqref{eq:q6freeze} and the estimate $\|D\phi_i\|\le1+C_na$.
\end{proof}

For each $i$ with $W(E_i)\ge s^4/2$, put $i\in\mathcal I_1$ if
$\sigma_{\min}(4Q(E_i))\le4\beta^3s^9$, and $i\in\mathcal I_2$ otherwise, as in
Lemma~\ref{lem:band}. Set
\[
 I_b=\bigcup_{i\in\mathcal I_b}\phi_i(\tfrac12 Q_i)\qquad (b=1,2).
\]
The index classes are disjoint, but their associated regions may overlap.
Given $p\in O$ with $\cE(DH(p))>3s^4/4$, choose $i$ with
$p\in\phi_i(\tfrac12 Q_i)$. By \eqref{eq:smooth} and \eqref{eq:q6freeze},
the energy on this chart differs from $W(E_i)$ by at most $Cs^3a<s^4/4$
for small $s$. Thus $W(E_i)>s^4/2$ and $i$ belongs to one of the two
classes. This proves
\begin{equation}\label{eq:selected-charts}
 \{p\in O:\cE(DH(p))>3s^4/4\}\subset I_1\cup I_2.
\end{equation}

\subsection{Oscillations in a rank-one direction}

On the patches indexed by $\mathcal I_1$ we use the periodic primitive constructed
in Section~\ref{sec:rank}. We smooth only the amplitudes. This allows us to
estimate the second derivatives of the perturbation without taking third
derivatives of the coordinate map.

\begin{lemma}\label{lem:local-oscillation}
There exists a smooth map $\bar H:O\to\R^n$ for which
\begin{align}
 \cE(D\bar H)&\le \cE(DH)-2\mu\mathbf{1}_{I_1}+Cs^{24},\label{eq:firstgain}\\
 \|(D\bar H-DH)(DH)^{-1}\|&\le C_n s^8,\qquad
 \|\nabla^2\bar H\|\le s^{-1-48D}\|DH\|/r .\notag
\end{align}
\end{lemma}

\begin{proof}
\textit{Induction and the range of the strain.}\enspace
We start with $G=H$. The data $B_i=DH_i(0)$, $E_i=E(B_i)$ and the
classes $\mathcal I_1,\mathcal I_2$ are determined by $H$ and remain
fixed, as does the direction $v$ chosen at $E_i$ for each
$i\in\mathcal I_1$. At each color we compute the strain $E_y$ and
phase $\theta_i$ using the current map $G$. We write $G^+$ for the
map after this correction and $\bar H$ for the map after all $D$ colors.

By \eqref{eq:wavegain} there is a dimensional
constant $C_{\rm osc}$ such that $\|Y(t,\theta,E)\|\le C_{\rm osc}t$
for $0\le t\le\lambda$. We shall arrange that after treating $q$ colors
we have
\begin{equation}\label{eq:color-induction}
 \|(DG-DH)(DH)^{-1}\|\le (1+C_{\rm osc}\lambda+s^{21})^q-1,\qquad
 \|\nabla^2G\|\le s^{-N_q}\|DH\|/r,\quad N_q=1+48q.
\end{equation}
For $q=0$ these estimates hold provided that $sM_*\le1$.
We estimate the energy separately by summing the increments
$\cE(DG^+)-\cE(DG)$ over the colors.

Suppose that $q<D$. Of the charts of color $q+1$ we use only those with
$i\in\mathcal I_1$. If there are no such charts, we leave $G$ unchanged. Otherwise
fix one such index $i$ and put $G_i=G\circ\phi_i$ and $E_y=E(DG(\phi_i(y)))$. By
\eqref{eq:color-induction} the norm of the relative change $Z=(DG-DH)(DH)^{-1}$ is
at most $C_nD\lambda\le1/2$ for small $s$. In particular,
\[
 DG_i=(I+Z)DH_i,\qquad
 \|(DG_i)^{-1}\|\le 2\|(DH_i)^{-1}\|,
\]
where $Z$ is evaluated at $\phi_i(y)$. We need only pointwise
invertibility of the differential at this stage.
Since $E(DG)=E((I+Z)\exp E(DH))$, smoothness of the strain
and \eqref{eq:q6freeze} give
\[
 |E_y-E_i|\le C_n\big((1+M_*)a+D\lambda\big)\le C_0s^8 .
\]
The term in $a$ measures spatial variation by \eqref{eq:q6freeze}, and
the term in $D\lambda$ accounts for the preceding corrections by
\eqref{eq:color-induction}. Since $q\le D$, we choose $C_0$ independently of $q$ and only then choose $s$ in
Lemma~\ref{lem:band}. Thus the functions $u,h,z$ and the fixed vector $v$
furnished by that lemma can be used throughout $2Q_i$. By \eqref{eq:q6freeze} and
\eqref{eq:color-induction} we have, for small $s$,
\[
 \|DG_i\|\le 2m_i,\qquad \|(DG_i)^{-1}\|\le C_n/m_i .
\]
Expressing the covariant Hessian in coordinates and using
\eqref{eq:color-induction} gives
\[
 \frac{l_i}{m_i}\|D^2G_i\|
 \le C\frac{l_i}{r(p_i)}(1+s^{-N_q})\le Cs^{-N_q}.
\]

To estimate $DE_y$, set $\mathcal A_i=m_i^{-2}DG_i\mathfrak g_i^{-1}DG_i^{\mathsf T}$.
As in Lemma~\ref{lem:frozen-differential}, $DG_i\mathfrak g_i^{-1}DG_i^{\mathsf T}$
is the product of the intrinsic differential of $G$ with its adjoint.
The scalar factor $m_i^{-2}$ drops out upon taking the trace-free part of
$\tfrac12\log\mathcal A_i$, which is therefore $E_y$.
Using $D(\mathfrak g_i^{-1})=-\mathfrak g_i^{-1}(D\mathfrak g_i)\mathfrak g_i^{-1}$,
we obtain
\[
 l_i\|D\mathcal A_i\|
 \le C l_i\bigl(m_i^{-1}\|D^2G_i\|+\|D\mathfrak g_i\|\bigr)
 \le Cs^{-N_q}.
\]
The bounds for $DG_i$, its inverse and the metric imply $cI\le\mathcal A_i\le CI$.
Differentiating the integral representation of the matrix logarithm gives
\[
 \begin{aligned}
 D\log(\mathcal A_i)[P]
 &=\int_0^\infty(\mathcal A_i+tI)^{-1}P(\mathcal A_i+tI)^{-1}\dd t,\\
 \|D\log(\mathcal A_i)[P]\|
 &\le\|P\|\int_0^\infty(c+t)^{-2}\dd t=c^{-1}\|P\|.
 \end{aligned}
\]
It follows that
$l_i\|DE_y\|\le Cs^{-N_q}$.

\textit{The perturbation for one color.}\enspace
Choose a smooth function $0\le\psi\le1$ supported in $(-1,1)^n$ and equal to one
on the concentric cube of half the side length. Put
\[
 t_i=\lambda\psi(y/l_i),\qquad
 \theta_i=\frac{k}{m_i l_i}\,v\cdot(G_i(y)-G_i(0)),\qquad
 A_i=t_i u(E_y),\quad B'_i=\tfrac18t_i^2h(E_y)z(E_y).
\]
Here $B'_i$ denotes the amplitude of the second harmonic.
The identity
\[
 D\theta_i(DG_i)^{-1}=kv^{\mathsf T}/(m_i l_i)
\]
makes the leading term in target coordinates exactly the wave
\eqref{eq:wave} before smoothing.
Extend $A_i,B'_i$ by zero. The cutoff vanishes near the boundary, so this
does not increase the Lipschitz constants. We have $l_i\|Dt_i\|\le C\lambda$.
For derivatives with respect to $E$, Lemma~\ref{lem:band} gives
$\|Du\|\le C_ns^{-2}$, $\|Dh\|\le C_n$ and $\|Dz\|\le C_ns^{-6}$. Hence
\[
 |hz|\le Cs^{-2},\qquad
 \|D(hz)\|\le\|Dh\|\,|z|+|h|\,\|Dz\|\le Cs^{-4}.
\]
Combining these bounds with the estimate for $l_i\|DE_y\|$ and putting
$L_q=N_q+8$, we obtain
\begin{align*}
 \|A_i\|_\infty+\|B'_i\|_\infty&\le C_n(\lambda+s^{-2}\lambda^2)\le C_n\lambda,\\
 l_i(\Lip A_i+\Lip B'_i)
 &\le C\big[\lambda(1+s^{-2-N_q})+\lambda^2(s^{-2}+s^{-4-N_q})\big]\le s^{-L_q}.
\end{align*}
An error of at most $s^{21}$ in the relative differential costs only
$O(s^{24})$ in energy by the $O(s^3)$ derivative bound in \eqref{eq:smooth}.
This is smaller than the gain of order $s^{22}$ where $t_i=\lambda$.

We use the same normalized frequency $k$ on all charts of this color.
The oscillation has length scale comparable to $l_i/k$, and the smoothing
radius is $\kappa l_i$. As we show below, smoothing and differentiating
the amplitudes contribute errors of order $s^{-L_q}\kappa$ and
$s^{-L_q}k^{-1}$, respectively. To balance them and allow three powers
of $s$ to absorb the constants, we set
\begin{equation}\label{eq:color-frequency}
 \kappa=s^{L_q+24},\qquad k=\kappa^{-1}.
\end{equation}
For $P=A_i,B'_i$ denote by $P^\sharp$ the convolution of the amplitude with a
fixed smooth probability kernel rescaled to $B(0,\kappa l_i)$. Then
\[
 \|P^\sharp-P\|_\infty\le C_n s^{-L_q}\kappa,\qquad
 l_i\|DP^\sharp\|_\infty+\kappa l_i^2\|D^2P^\sharp\|_\infty\le C_n s^{-L_q}.
\]
For the second derivative bound we differentiate the kernel once and $P$ once.

Using the primitive \eqref{eq:primitive}, we put on $2Q_i$
\[
 V_i=\frac{m_i l_i}{k}
 \left(-A_i^\sharp\cos\theta_i+(B'_i)^\sharp\sin(2\theta_i)\right).
\]
Since $\kappa<1/4$, the support of $V_i$ is contained in $\tfrac54 Q_i$.
Differentiating and using the phase identity gives
\begin{align*}
 DV_i(DG_i)^{-1}
 &=\left(A_i^\sharp\sin\theta_i+2(B'_i)^\sharp\cos(2\theta_i)\right)\otimes v+\frac{m_i l_i}{k}
 \left(-DA_i^\sharp\cos\theta_i+D(B'_i)^\sharp\sin(2\theta_i)\right)(DG_i)^{-1}.
\end{align*}
Put $Y=Y(t_i,\theta_i,E_y)$. Replacing the smoothed amplitudes in the first term
by the original amplitudes gives $Y$, with an error of at most $Cs^{-L_q}\kappa$.
The term containing derivatives of the amplitudes is bounded by $Cs^{-L_q}k^{-1}$.
Hence
\begin{equation}\label{eq:oscerror}
 \|\mathcal R_i\|\le Cs^{-L_q}(\kappa+k^{-1})\le s^{21},
 \qquad \mathcal R_i=DV_i(DG_i)^{-1}-Y .
\end{equation}
Indeed, $s^{-L_q}\kappa=s^{-L_q}k^{-1}=s^{24}$, so the sum is bounded
by $2Cs^{24}\le s^{21}$ for small $s$. Increasing $k$ further would
increase the term $\lambda k$ in the Hessian bound \eqref{eq:wave-hessian}.

To estimate the second derivative, observe that each term of $kV_i/(m_i l_i)$ is
of the form $P^\sharp\omega(\theta_i)$, where $\omega(\theta)=-\cos\theta$ or
$\sin(2\theta)$. Thus
\[
 \begin{aligned}
 \|D^2(P^\sharp \omega(\theta_i))\|
 &\le C\big(\|D^2P^\sharp\|
       +\|DP^\sharp\|\,|D\theta_i|
       +|P^\sharp|\,|D\theta_i|^2+|P^\sharp|\,\|D^2\theta_i\|\big).
 \end{aligned}
\]
Here $|D\theta_i|\le2k/l_i$ and
$\|D^2\theta_i\|\le k\|D^2G_i\|/(m_i l_i)\le Cks^{-N_q}/l_i^2$.
After multiplication by $l_i^2/k$, the terms containing $|D\theta_i|^2$
and $\|D^2\theta_i\|$ are bounded by $C\lambda k$ and
$C\lambda s^{-N_q}$, respectively. In the order displayed above we obtain
\begin{equation}\label{eq:wave-hessian}
 \frac{l_i}{m_i}\|D^2V_i\|\le
 C\left(\frac{s^{-L_q}}{\kappa k}+s^{-L_q}+\lambda k+\lambda s^{-N_q}\right)
 \le C s^{-L_q-16}.
\end{equation}
Here we used $\kappa k=1$ and $\lambda k=s^8s^{-L_q-24}=s^{-L_q-16}$.

\textit{Updating the derivative bounds.}\enspace
Extend each $V_i\circ\phi_i^{-1}$ by zero and let $G^+$ be the sum of $G$ and
these extensions for the current color. The supports are disjoint since the sets
$\phi_i(\overline{4Q_i})$ of a given color are disjoint. In the chart we have
$D(G^+\circ\phi_i)=(I+Y+\mathcal R_i)DG_i$. In fact, at $p=\phi_i(y)$,
\[
 D(V_i\circ\phi_i^{-1})(p)(DG(p))^{-1}
 =DV_i(y)(D\phi_i(y))^{-1}(DG(p))^{-1}
 =DV_i(y)(DG_i(y))^{-1}.
\]
Thus $DG^+=(I+Y+\mathcal R_i)DG$ and, by Section~3.1,
$\cE(DG^+)=f_{E_y}(Y+\mathcal R_i)$. Writing
$Z^+=(DG^+-DH)(DH)^{-1}$, we get
\[
 \begin{aligned}
 Z^+&=Z+(Y+\mathcal R_i)(I+Z),\\
 1+\|Z^+\|&\le(1+C_{\rm osc}\lambda+s^{21})(1+\|Z\|).
 \end{aligned}
\]
Outside these charts $Z^+=Z$. This proves the first inequality in
\eqref{eq:color-induction} for $q+1$ colors.

It follows from \eqref{eq:wavegain} and \eqref{eq:oscerror} that $\|DV_i\|\le C(\lambda+s^{21})m_i\le C\lambda m_i$. In the coordinates $\phi_i$ the components
of the covariant Hessian of $V_i\circ\phi_i^{-1}$ are
\[
 \partial_{\alpha\beta}V_i-
 \sum_{\ell=1}^n\Gamma^\ell_{\alpha\beta}(\mathfrak g_i)\partial_\ell V_i .
\]
If $p=\phi_i(y)$, then $l_i\asymp_n s^8r(p)$ and $m_i\le2\|DH(p)\|$. Combining the
bound for the Christoffel symbols with \eqref{eq:wave-hessian}, we obtain
\[
 \begin{aligned}
 \frac{r(p)\|\nabla^2(V_i\circ\phi_i^{-1})(p)\|}{\|DH(p)\|}
 &\le C\left(\frac{r(p)}{m_i}\|D^2V_i(y)\|
                   +\frac{\|DV_i(y)\|}{m_i}\right)\\
 &\le C\left(s^{-8}s^{-L_q-16}+\lambda\right).
 \end{aligned}
\]
At most one term of this color contributes at $p$.
Since $L_q=N_q+8$ and $L_q+16+8=N_q+32$, the choice $N_{q+1}=N_q+48$
leaves a factor $s^{16}$ to absorb the constant. Indeed,
\[
 s^{-N_q}+C(s^{-L_q-24}+\lambda)
 \le s^{-N_q-48}\bigl(s^{48}+Cs^{16}+Cs^{N_q+56}\bigr)
 \le s^{-N_{q+1}}
\]
for all sufficiently small $s$, uniformly in $q<D$.

\textit{The cumulative energy change.}\enspace
For $0\le b\le1$ we have
$\|Y+b\mathcal R_i\|\le C_{\rm osc}\lambda+s^{21}\le Cs^8$ and $|E_y|\le C_ns$.
Applying \eqref{eq:smooth} along this segment and using \eqref{eq:wavegain}, we
obtain
\begin{align*}
 f_{E_y}(Y+\mathcal R_i)-f_{E_y}(0)
 &=f_{E_y}(Y)-f_{E_y}(0)
 +\int_0^1 Df_{E_y}(Y+b\mathcal R_i)[\mathcal R_i]\dd b\\
 &\le -c_2s^6t_i^2+Cs^{24}.
\end{align*}
Denote the final map by $\bar H$. If $p\in I_1$, then $p\in\phi_i(\tfrac12 Q_i)$
for some $i\in\mathcal I_1$. On this smaller cube the cutoff equals one, so
$t_i=\lambda$ when we treat the color of $i$. Thus, before accounting for the
error terms, the energy decreases by at least $c_2s^6\lambda^2\ge2\mu$.
At each color the left side of the preceding estimate is the actual
increment $\cE(DG^+)-\cE(DG)$ on the chart, and the increment vanishes
off the charts of that color. The sum telescopes, with total error at
most $CDs^{24}$. Together with \eqref{eq:color-induction} for $q=D$
this proves the lemma.
\end{proof}

\subsection{The divergence correction on the active set}

For $i\in\mathcal I_2$ we evaluate the first variation at the fixed matrix $B_i$.
By \eqref{eq:variation} we have
\[
 D_i=D\cE(B_i)=4Q(E_i)B_i^{-\mathsf T},\qquad
 T_i=(D_i^{\mathsf T})^{-1}=\tfrac14 Q(E_i)^{-1}B_i .
\]
Lemma~\ref{lem:band} and the identity $D_i^{\mathsf T}T_i=I$ give
\begin{equation}\label{eq:div-matrix}
 \|T_i\|\le C_ns^{-9}m_i,\qquad
 D_i:(T_iP)=\tr P\quad(P\in\R^{n\times n}).
\end{equation}
Thus at $B_i$ the first-order contribution of the correction $-\mu T_iU$ is
$-\mu\Div U$. Since $\|B_i^{-1}\|\le e^{2s}/m_i$, the relative
change in the differential is bounded by
\[
 \mu\|T_i\|\,\|DU\|\,\|B_i^{-1}\|
 \le C_n\mu(s^{-9}m_i)m_i^{-1}\|DU\|
 =C_nc_3s^{13}\|DU\|.
\]

To keep the total loss $2D\varepsilon_0$ below $1/8$, choose
$0<\varepsilon_0<1/(16D)$ depending only on $n$, and put
$\epsilon_*=(2c_{\rm ch})^n\varepsilon_0/4$ and $\rho_i=\rho\circ\phi_i$. Since
$\tau/a\le s^2$, we can make $\tau/a$ as small as needed in the argument below.

\begin{lemma}\label{lem:local-divergence}
Suppose that $\epsilon\le\epsilon_*$ and that $\tau/a$ is sufficiently small
depending only on $n$. For every $i\in\mathcal I_2$ there exists a Lipschitz map
$U_i^\sharp:\R^n\to\R^n$ supported in $\tfrac32Q_i$ with $\Lip U_i^\sharp\le2C_U$.
The map is smooth on $2Q_i\cap\{\rho_i>0\}$ and satisfies
\begin{equation}\label{eq:q6smooth}
 \left.
 \begin{aligned}
  \Div U_i^\sharp(y)&\ge\mathbf{1}_{\frac12 Q_i}(y)-2\varepsilon_0,\\
  \|D^2U_i^\sharp(y)\|&\le C_{\sharp}/\rho_i(y)
 \end{aligned}
 \ \right\}
 \qquad y\in2Q_i,\quad \rho_i(y)>0 .
\end{equation}
At points where $\rho_i(y)=0$ we shall use only the global Lipschitz estimate. The
constants $C_U,C_{\sharp}$ depend only on $n$.
\end{lemma}

\begin{proof}
The area density of the graph parametrization $\phi_i$ is at least one. Since
$\phi_i(Q_i)\subset B(p_i,a r(p_i))$, we get
\[
 E'_i=Q_i\cap\phi_i^{-1}(A),\qquad
 |E'_i|\le\epsilon(a r(p_i))^n\le(\varepsilon_0/4)|Q_i| .
\]
Applying Theorem~\ref{thm:div} and extending by zero, we obtain a Lipschitz map
$U_i:\R^n\to\R^n$ such that
\[
 \supp U_i\subset\overline Q_i,\qquad
 \Lip U_i\le C_U=C_n\varepsilon_0^{-n-1},\qquad
 \Div U_i\ge\mathbf{1}_{E'_i}-\varepsilon_0
 \quad\text{almost everywhere in }\R^n .
\]
The derivative of the extension vanishes almost everywhere outside the cube. To
keep the divergence positive on $E'_i\cap\tfrac12 Q_i$ after smoothing, we choose
the smoothing radius proportional to $\rho_i$.

Let $C_\rho$ be a dimensional upper bound for both $\Lip\rho_i$ on $4Q_i$ and
$\rho_i\|D^2\rho_i\|$ wherever $\rho_i>0$. Fix $b_0>0$ so small that
\[
 b_0C_\rho\le1/4,\qquad nC_U b_0 C_\rho\le\varepsilon_0 .
\]
For $y\in 2Q_i$ put
\[
 d_i(y)=b_0\rho_i(y),\qquad
 U_i^\sharp(y)=\int_{\R^n} U_i(y-d_i(y)w)\chi(w)\dd w ,
\]
where $\chi$ is a fixed smooth nonnegative function of integral one with compact
support in the unit ball. In particular, $U_i^\sharp(y)=U_i(y)$ if $d_i(y)=0$.
Since $\rho_i\le2\tau r(p_i)$, the condition $\tau\le \min\{1,c_{\rm ch}a/(16b_0)\}$ ensures that $d_i\le l_i/8$. Thus $U_i^\sharp$ is supported in
$\tfrac32Q_i$. Its Lipschitz constant is at most $C_U(1+b_0C_\rho)\le2C_U$
throughout $2Q_i$, including the zero set of $\rho_i$. Hence the extension of
$U_i^\sharp$ by zero has the same Lipschitz bound.

Let $y\in2Q_i$ with $\rho_i(y)>0$ and let $w\in\supp\chi$. The point $y-d_i(y)w$
belongs to $4Q_i$ and satisfies
\[
 \rho_i(y-d_i(y)w)\ge(1-b_0C_\rho)\rho_i(y)>0.
\]
If in addition $y\in\tfrac12 Q_i$, the points $y-d_i(y)w$ lie in $Q_i$. Since
$\rho_i$ is positive at these points, they belong to $E'_i$. For every $y\in 2Q_i$
with $\rho_i(y)>0$, differentiation gives
\[
 DU_i^\sharp(y)=\int_{\R^n} DU_i(y-d_i(y)w)
       \big(I-w\otimes\nabla d_i(y)\big)\chi(w)\dd w .
\]
To justify this formula, fix such a $y$. Since $d_i(y)>0$, the affine map
$w\mapsto y-d_i(y)w$ is invertible. Thus the preimage of the null set where $U_i$
fails to be differentiable or to satisfy the divergence inequality has measure
zero. The Lipschitz bound controls the difference quotients, so we can apply
dominated convergence. This argument applies at every $y\in 2Q_i$
with $\rho_i(y)>0$. At zero radius we retain only the Lipschitz bound.
For any matrix $P$ we have
\[
 \tr\big(P(I-w\otimes\nabla d_i)\big)
 =\tr P-\nabla d_i\cdot(Pw).
\]
With $P=DU_i(y-d_i(y)w)$, the first term costs $\varepsilon_0$ by
Theorem~\ref{thm:div}, and the absolute value of the second is at most
$nC_Ub_0C_\rho\le\varepsilon_0$ by the choice of the smoothing
radius. Thus at every point of positive radius in $2Q_i$,
\begin{align*}
 \Div U_i^\sharp(y)
 &\ge\int_{\R^n}\mathbf{1}_{E'_i}(y-d_i(y)w)\chi(w)\dd w
                 -\varepsilon_0-nC_Ub_0C_\rho\ge\mathbf{1}_{\frac12Q_i}(y)-2\varepsilon_0 .
\end{align*}
Indeed, in $\tfrac12 Q_i$ every point sampled by the kernel belongs to
$E'_i$, so the integral is one. On the rest of $2Q_i$ its nonnegativity
still gives the lower bound $-2\varepsilon_0$ needed on overlapping charts.
Both assertions concern points with $\rho_i(y)>0$.

To prove the second estimate, first keep the convolution radius $d>0$ independent
of the center and denote the convolution by $P(y,d)$. The kernel is
$d^{-n}\chi((y-z)/d)$, where $z$ is the variable of integration. Its derivatives
of orders $j=1,2$ with respect to $(y,d)$ have integral zero and $L^1$ norm at
most $C_n d^{-j}$. We may therefore subtract $U_i(y)$ from $U_i(z)$ after
differentiating the kernel. The difference is bounded by $C_Ud$ on the support of
the kernel. This bounds the first and second derivatives of $P$ by $C_n
C_U$ and $C_n C_U/d$, respectively. Substituting $d=d_i(y)>0$ and applying the
chain rule gives
\[
 \|D^2U_i^\sharp(y)\|\le
 C_n C_U\left(\frac{(1+b_0C_\rho)^2}{b_0\rho_i(y)}
                 +\frac{b_0 C_\rho}{\rho_i(y)}\right).
\]
In particular, $C_{\sharp}$ depends only on $n,C_U,b_0,C_\rho$. The kernel
representation also shows that $U_i^\sharp$ is smooth wherever $\rho_i>0$.
\end{proof}

\subsection{The energy after both corrections}

We computed the first variation at the original differential $B_i$ at the center
of each chart. We now estimate the error in using this value after the
oscillations have been added, allowing for overlaps between charts. On $O$ put
\begin{equation}\label{eq:total-correction}
 \widetilde H=\bar H-\mu\sum_{i\in\mathcal I_2}
 T_i\big(U_i^\sharp\circ\phi_i^{-1}\big).
\end{equation}
Each summand is extended by zero outside $\phi_i(2Q_i)$. For $p\in O$ let
\[
 \mathcal I_b(p)=\{i\in\mathcal I_b:p\in\phi_i(2Q_i)\}\quad (b=1,2),
 \qquad \#\mathcal I_1(p)+\#\mathcal I_2(p)\le D .
\]
The sum is locally finite on $O$. If $p\in A$ and $i\in\mathcal I_2(p)$, then
$\rho_i(\phi_i^{-1}(p))=\rho(p)>0$. Hence by Lemma~\ref{lem:local-divergence} the
resulting map is smooth on $A$.

\begin{lemma}\label{lem:local-combined}
At each point of $A$ we have
\begin{equation}\label{eq:both}
 \cE(D\widetilde H)
 \le \cE(DH)-\mu(2\mathbf{1}_{I_1}+\mathbf{1}_{I_2})
                +2D\varepsilon_0\mu+Cs^{23}.
\end{equation}
\end{lemma}

\begin{proof}
Fix $p\in A$ and write $E'=E(D\bar H(p))$. In this proof we sum over $i\in\mathcal I_2(p)$. Set
\[
 y_i=\phi_i^{-1}(p),\quad
 \bar B_i=D(\bar H\circ\phi_i)(y_i),\quad
 Y_i=-\mu T_iDU_i^\sharp(y_i)(\bar B_i)^{-1}.
\]
All the $Y_i$ act on the same target space $\R^n$. Since
$\bar B_i=D\bar H(p)D\phi_i(y_i)$, it follows from \eqref{eq:total-correction} that
\[
 D\widetilde H(p)=\left(I+\sum_i Y_i\right)D\bar H(p).
\]
By Lemmas~\ref{lem:frozen-differential} and~\ref{lem:local-oscillation} we have
\[
 \frac{\|\bar B_i-B_i\|}{m_i}+m_i\|(\bar B_i)^{-1}-B_i^{-1}\|
       +|E'-E_i|\le C(a+\lambda).
\]
For the estimate on the inverses we use $\bar B_i^{-1}-B_i^{-1}=\bar B_i^{-1}(B_i-\bar B_i)B_i^{-1}$ and $\|B_i^{-1}\|\le e^{2s}/m_i$. The bound for
$E'$ follows from smooth dependence of the strain on relative changes of the
differential, as in the proof of Lemma~\ref{lem:local-oscillation}. In particular,
$\|Y_i\|\le C_n\mu s^{-9}$.

We freeze only the coefficients of the first variation at the chart
center. We evaluate $DU_i^\sharp$ at $y_i=\phi_i^{-1}(p)$, the point
where we shall apply \eqref{eq:q6smooth}. Thus \eqref{eq:div-matrix} gives
\[
 \begin{aligned}
 4Q(E_i):[T_iDU_i^\sharp(y_i)B_i^{-1}]
 &=(4Q(E_i)B_i^{-\mathsf T}):(T_iDU_i^\sharp(y_i))\\
 &=D_i:(T_iDU_i^\sharp(y_i))=\Div U_i^\sharp(y_i).
 \end{aligned}
\]
Subtracting this first variation, with its factor $-\mu$, from the one
at $p$ gives
\begin{align*}
 4Q(E'):Y_i+\mu\Div U_i^\sharp(y_i)
 &=4(Q(E')-Q(E_i)):Y_i-4\mu Q(E_i):\big[T_iDU_i^\sharp(y_i)((\bar B_i)^{-1}-B_i^{-1})\big].
\end{align*}
By \eqref{eq:smooth} we have $\|Q(E')-Q(E_i)\|\le Cs^2(a+\lambda)$ and
$\|Q(E_i)\|\le C_ns^3$.
The change of strain contributes $O(\mu s^{-9}s^2s^8)=O(s^{23})$.
The change of inverse contributes $O(\mu s^{-9}s^3s^8)=O(s^{24})$.
Together these give the bound
\[
 C \mu s^{-9}\big(s^2+s^3\big)(a+\lambda)\le Cs^{23}.
\]
Since $\rho_i(y_i)=\rho(p)>0$, we may apply the divergence bound in
\eqref{eq:q6smooth} at each $y_i$. Summing and using the definition of $I_2$, we
get
\[
 \sum_i\Div U_i^\sharp(y_i)
 \ge\sum_i\mathbf{1}_{\frac12Q_i}(y_i)-2\varepsilon_0\#\mathcal I_2(p)
 \ge\mathbf{1}_{I_2}(p)-2D\varepsilon_0 .
\]
Put $Y=\sum_iY_i$. We expand in the sum of the perturbations, so the
remainder includes all mixed terms. Since $\|Y\|\le C_n\mu s^{-9}\le C_ns^{13}$,
\eqref{eq:smooth} bounds this remainder by $Cs^2\|Y\|^2\le Cs^{28}$. Thus
\begin{align*}
 \cE(D\widetilde H(p))-\cE(D\bar H(p))
 &=4Q(E'):Y+\int_0^1(1-t)D^2f_{E'}(tY)[Y,Y]\dd t\\
 &\le -\mu\sum_i\Div U_i^\sharp(y_i)+Cs^{23}+Cs^2\|Y\|^2\\
 &\le -\mu\mathbf{1}_{I_2}(p)+2D\varepsilon_0\mu+Cs^{23}+Cs^{28}.
\end{align*}
Combining this estimate with \eqref{eq:firstgain} proves \eqref{eq:both}.
\end{proof}

\Needspace{12\baselineskip}
\subsection{Derivative bounds and global invertibility}

\begin{proof}[Proof of Proposition~\ref{prop:correction}]
\textit{The energy bound.}\enspace
Put $\widetilde H=H$ on $M\setminus O$. Since $2D\varepsilon_0<1/8$ and
$\mu=c_3s^{22}$, we may choose $s$ so small that $Cs^{23}\le\mu/8$ and $\mu\le
s^4/4$. The error $2D\varepsilon_0\mu+Cs^{23}$ in \eqref{eq:both}
is then at most $\mu/4$. On $I_1\cup I_2$ we use
$2\mathbf{1}_{I_1}+\mathbf{1}_{I_2}\ge\mathbf{1}_{I_1\cup I_2}$.
Off this union, \eqref{eq:selected-charts} gives $\cE(DH)\le3s^4/4$.
Thus for $p\in A$,
\[
 \cE(D\widetilde H(p))\le
 \begin{cases}
  s^4-\mu+\mu/4,&p\in I_1\cup I_2,\\
  3s^4/4+\mu/4,&p\notin I_1\cup I_2 .
 \end{cases}
\]
In either case we obtain \eqref{eq:gain}.

\textit{The Hessian bound.}\enspace
Suppose that $p\in A$ and $i\in\mathcal I_2(p)$. The contribution of the $i$th
summand in \eqref{eq:total-correction} to the covariant Hessian at $p$, including
the factor $\mu$, has norm at most
\[
 C_n\mu s^{-9}m_i\left(\frac{C_{\sharp}}{\rho}+\frac{C_U}{r}\right)
 \le C_n s^{13}\left(\frac1{\rho}+\frac1r\right)\|DH\|.
\]
Indeed, the matrix $T_i$ is constant, we have $m_i\le2\|DH\|$ throughout the
chart, and \eqref{eq:q6smooth} gives the bound for the ordinary second
derivatives. The term containing $1/r$ comes from the Christoffel symbols.
Summing over $i\in\mathcal I_2(p)$ and using Lemma~\ref{lem:local-oscillation},
we bound the coefficient of $\|DH\|/r$ by
\[
 s^{-1-48D}+C_nDs^{13}
 =s^{-2-48D}(s+C_nDs^{15+48D})\le s^{-2-48D}.
\]
This gives \eqref{eq:hess} with $N=2+48D$. The coefficient $C_{\rm new}$
of $s^{13}\|DH\|/\rho$
depends only on the dimensional estimates for the charts, the bounds in
\eqref{eq:div-matrix} and the constants $D,C_U,C_{\sharp}$ and $c_3$. Hence it can
be chosen before $M_*$.

\textit{The relative Lipschitz bound.}\enspace
The amplitude bounds and the estimate for the extension of $U_i$ by zero give
\[
 \|V_i\|_\infty\le C_n m_i l_i\lambda/k,\qquad
 \|U_i^\sharp\|_\infty\le C_n C_U l_i,\qquad
 \mu\|T_i U_i^\sharp\|_\infty\le C_n s^{13}m_i l_i .
\]
At each $p\in O$ at most $D$ terms contribute. Summing these terms and using
$l_i\le2c_{\rm ch}a r(p)$ and $m_i\le2\|DH(p)\|$, we obtain the displacement bound
in \eqref{eq:displ}. As $p$ approaches $M\setminus O$, $r(p)$ tends to
zero and $\|DH(p)\|\le\Lip H$. Thus the corrections extend continuously
by zero across this boundary. At points of $O\setminus A$ only the next
radius $\rho$ vanishes, and the correction may still be nonzero.

The correction is locally Lipschitz on $O$. By Rademacher's theorem~\cite{EG} each
$U_i^\sharp$ is differentiable almost everywhere in $2Q_i$. The images of the
exceptional sets under the charts form a countable union of sets of
$\HH^n$-measure zero. At any other point $p\in O$ put $y_i=\phi_i^{-1}(p)$ for
$i\in\mathcal I_2(p)$. By \eqref{eq:q6freeze} we have $\|(DH_i(y_i))^{-1}\|\le
C_n/m_i$. The global Lipschitz estimate now gives
\[
 \mu\sum_{i\in\mathcal I_2(p)}
 \big\|T_iDU_i^\sharp(y_i)(DH_i(y_i))^{-1}\big\|
 \le C_n D C_U\mu s^{-9}.
\]
In particular this estimate holds almost everywhere on $O\setminus A$,
since it uses only the global Lipschitz bound for $U_i^\sharp$.
Together with Lemma~\ref{lem:local-oscillation} it gives
\[
 \|(D\widetilde H-DH)(DH)^{-1}\|\le C_n(\lambda+\mu s^{-9})\le C_n' s^8
 \quad\text{almost everywhere on }O .
\]

We pass to target coordinates so that we can work along Euclidean segments.
Put $V=(\widetilde H-H)\circ H^{-1}$. Then $V$ is continuous and vanishes outside
$H(O)$. It is locally Lipschitz on $H(O)$, since $H^{-1}$ is smooth there. The map
$H$ takes null sets to null sets. Hence the chain rule gives $\|DV\|\le C_n's^8$
almost everywhere in $H(O)$.

Consider a closed segment contained in $H(O)$. Convolve $V$ with a nonnegative
probability kernel whose radius is smaller than the distance from the segment to
the complement. The derivative of each convolution satisfies the same bound on the
segment. Integrating along the segment and letting the radius tend to zero gives
the desired Lipschitz estimate for the endpoints.

Suppose now that $[x,y]$ meets the complement of $H(O)$. Denote by $x',y'$ the
first and last points of intersection as we go from $x$ to $y$. By continuity the
estimate extends to the endpoints of both $[x,x']$ and $[y',y]$. Since
$V(x')=V(y')=0$, we get
\[
 |V(x)-V(y)|\le C_n's^8\big(|x-x'|+|y-y'|\big)\le C_n's^8|x-y|.
\]
This proves \eqref{eq:displ}. Taking $L=C_n's^8<1/2$, we have
\[
 (1-L)|x-y|\le|(\id+V)(x)-(\id+V)(y)|\le(1+L)|x-y| .
\]
\textit{Surjectivity.}\enspace
For any $y\in\R^n$ the contraction $x\mapsto y-V(x)$ has a unique fixed point in
$\R^n$. Hence $\id+V$ is surjective. We conclude that $\widetilde H=(\id+V)\circ H$ has all the required properties.
\end{proof}

\section{Quasisymmetric parametrizations and the ambient extension}\label{sec:iteration}

The estimate \eqref{eq:cond} compares the stretching factors in different tangent
directions at one point. For \eqref{eq:qbound} we must also compare the norms of
the differentials at the two stages of the construction corresponding to two
chords with a common endpoint. Both arguments apply in higher codimension. In the
case of hypersurfaces we then construct the extension of $H^{-1}$ to the ambient
space.

\subsection{Uniform estimates along the sequence of manifolds}

Recall that $A_j=g_j^{-1}(O_{j+1})$. We use the parameters in
\eqref{eq:geopowers} and \eqref{eq:correction-parameters} and start
with the orthogonal projection $H_0$. Whenever $H_j$ satisfies
\eqref{eq:q6ind} on $O_j$, define
\begin{equation}\label{eq:update}
 H_{j+1}=\widetilde H_j\circ g_j^{-1},
\end{equation}
where $\widetilde H_j$ is the map given by Proposition~\ref{prop:correction}.

\begin{lemma}\label{lem:propagation}
Suppose that $H_j:M_j\to\R^n$ is a bi-Lipschitz homeomorphism, smooth on $O_j$,
and that \eqref{eq:q6ind} holds there. Then $H_{j+1}$ is a bi-Lipschitz
homeomorphism and is smooth on $O_{j+1}$. Moreover, for each $z\in O_{j+1}$ we
have
\begin{align}
 \cE(DH_{j+1}(z))&\le s^4-\mu/2+Cs^{23},\label{eq:transport}\\
 \frac{r_{j+1}(z)\|\nabla^2H_{j+1}(z)\|}{\|DH_{j+1}(z)\|}
 &\le C_*\big(\tau s^{-N}+C_{\rm new}s^{13}+C_g\big),\label{eq:carry}
\end{align}
where $C_*$ is independent of $M_*$, the frequencies of the perturbations and the
number $J$ of approximation steps.
\end{lemma}

\begin{proof}
Put $P_j=g_j^{-1}$, $p=P_j(z)\in A_j$, $r=r_j(p)$ and $\rho=r_{j+1}(z)$. The
smoothness and bi-Lipschitz assertions follow by composition. Let
$B=D\widetilde H_j(p)$. The min--max characterization of singular
values~\cite{Bhatia}, applied first to $BDP_j(z)$ and then to
$B=(BDP_j(z))Dg_j(p)$, gives
\[
 \frac{\sigma_i(B)}{\|Dg_j(p)\|}
 \le\sigma_i(BDP_j(z))\le\sigma_i(B)\|DP_j(z)\|.
\]
By \eqref{eq:tangent} we have
\[
 e^{-C\delta^2}\sigma_i(B)\le\sigma_i(BDP_j(z))\le e^{C\delta^2}\sigma_i(B).
\]
Recall from \eqref{eq:quartic} that $\cE^{1/4}$ is the distance in $\ell^4$ from
the vector of logarithms of the singular values to the line of constant vectors.
Distance to this line is $1$-Lipschitz in the $\ell^4$ norm. Hence
\[
 \left|\cE(BDP_j(z))^{1/4}-\cE(B)^{1/4}\right|
 \le C n^{1/4}\delta^2.
\]
Since $\delta^2=s^{20}\le s$, taking fourth powers and using
\eqref{eq:gain} gives
\[
 \cE(DH_{j+1}(z))\le\left((s^4-\mu/2)^{1/4}+Cn^{1/4}\delta^2\right)^4
 \le s^4-\mu/2+Cs^3\delta^2.
\]
Since $s^3\delta^2=s^{23}$, we obtain \eqref{eq:transport}.

To estimate the denominator in \eqref{eq:carry}, put
$Z_j=\widetilde H_j\circ H_j^{-1}-\id$. This map is smooth near
$H_j(p)$ and $\|DZ_j(H_j(p))\|\le Cs^8$ by \eqref{eq:displ}. Now
\[
 DH_{j+1}(z)=(I+DZ_j(H_j(p)))DH_j(p)DP_j(z),\qquad
 \|DH_j(p)DP_j(z)\|\ge\frac{\|DH_j(p)\|}{\|Dg_j(p)\|}.
\]
Since the least singular value of the first factor is at least
$1-Cs^8$, we obtain
\[
 \|D\widetilde H_j(p)\|\le(1+Cs^8)\|DH_j(p)\|,\quad
 \|DH_{j+1}(z)\|\ge e^{-C\delta^2}(1-Cs^8)\|DH_j(p)\|.
\]
Applying the covariant chain rule at $z$ to tangent vectors $v,w$, we obtain
\[
 \nabla^2H_{j+1}[v,w]=\nabla^2\widetilde H_j[DP_jv,DP_jw]
                  +D\widetilde H_j\,\nabla^2P_j[v,w] .
\]
Choose the parameters so that $Cs^8\le1/2$ and $e^{C\delta^2}\le2$. Then
$\|DP_j(z)\|\le2$ and
\[
 \|D\widetilde H_j(p)\|\le 2\|DH_j(p)\|,\qquad
 \|DH_{j+1}(z)\|\ge\tfrac14\|DH_j(p)\|.
\]
Taking the supremum over unit vectors $v,w$ and using \eqref{eq:hess} and
\eqref{eq:geo-hessian}, we get
\[
 \begin{aligned}
 \frac{\rho\|\nabla^2 H_{j+1}(z)\|}{\|DH_{j+1}(z)\|}
 &\le 4\rho\left(4\frac{\|\nabla^2\widetilde H_j(p)\|}{\|DH_j(p)\|}
                    +2\|\nabla^2P_j(z)\|\right)\\
 &\le16\left(\frac{\rho}{r}s^{-N}+C_{\rm new}s^{13}\right)+8C_g .
 \end{aligned}
\]
Since $\rho/r\le\tau$, we can take $C_*=16$ in \eqref{eq:carry}.
\end{proof}

The local corrections may increase the second derivatives. To keep the Hessian
bound uniform throughout the iteration, we choose the constants in the following
order.

We first fix the geometric constants, the number $D$ of colors and the
dimensional constants $\varepsilon_0,\epsilon_*,C_{\rm new}$ in
Proposition~\ref{prop:correction} and its proof. Choose $0<\epsilon\le\epsilon_*$
with $\epsilon<1$. In this section $C_*=16$ is the chain rule constant
in \eqref{eq:carry}. Thus $C_*,C_{\rm new}$ and $C_g$ are fixed
independently of $M_*$. We next choose $M_*$, take the exponent $N$
from Section~5.5 and then choose $P$ so that

\[
 M_*\ge\max\{1,2C_g,2C_*(1+C_{\rm new}+C_g)\},\qquad
 N=2+48D,\qquad P>N+10 .
\]

The remaining constants in the local estimates affect only how small
$s$ must be.
Finally choose $s>0$ sufficiently small for Lemma~\ref{lem:geomquant},
Proposition~\ref{prop:correction} and the preceding estimates to hold. We also
require $Cs\le
c_3/2$ for the constant in \eqref{eq:transport}. Since $\mu=c_3s^{22}$ and
$\tau\le s^P$, we have
\[
 \begin{aligned}
 s^4-\mu/2+Cs^{23}&\le s^4,\\
 C_*(\tau s^{-N}+C_{\rm new}s^{13}+C_g)
 &\le C_*(s^{P-N}+C_{\rm new}+C_g)\le M_*/2 .
 \end{aligned}
\]
Thus, if \eqref{eq:q6ind} holds at step $j$, it holds at step $j+1$. The smallness
condition is independent of the number $J$ of steps.

To start the induction, identify $\Pi$ isometrically with $\R^n$. The slope
estimate for the initial graph gives
\[
 (1+C_g^2\gamma^2)^{-1/2}\le\sigma_i(DH_0)\le1,\qquad
 \cE(DH_0)\le \tfrac n{16}\log^4(1+C_g^2\gamma^2)\le s^4 .
\]
For the second estimate we take the shift in \eqref{eq:quartic} to be zero. Since
$\|DH_0\|\ge1/2$, it follows from Proposition~\ref{prop:geometry}\textup{(i)} that
\[
 r_0\|\nabla^2H_0\|\le C_g\le2C_g\|DH_0\|\le M_*\|DH_0\|.
\]
Thus \eqref{eq:update} defines $H_j$ at every step, and induction gives
\eqref{eq:q6ind} on every $O_j$.

\subsection{The condition number on the final manifold}

So far we have estimated $DH_j$ only on $O_j$. Since $O_J=\varnothing$, we cannot
apply this estimate directly to the final map. Instead, we estimate the condition
number when a point first leaves the active set. From then on, neither the point
nor its coordinates change.

Since $A_j\subset O_j$, we have the disjoint union
\[
 M_{j+1}\setminus O_{j+1}=g_j(O_j\setminus A_j)\ \dot\cup\ g_j(M_j\setminus O_j).
\]
The first set consists of newly inactive points, the second of previously
inactive points. For $p\in O_j\setminus A_j$, we estimate the change at $g_j(p)$ using the global bound on $Z_j=\widetilde H_j\circ H_j^{-1}-\id$. By
\eqref{eq:displ} we have $\Lip Z_j\le Cs^8$. For almost every
$p\in O_j\setminus A_j$ the map $Z_j$ is differentiable at $H_j(p)$, since
$H_j^{-1}$ takes null sets to null sets. Writing $z=g_j(p)$, we obtain
\[
 \begin{aligned}
 DH_{j+1}(z)&=(I+DZ_j(H_j(p)))\,DH_j(p)\,Dg_j^{-1}(z),\\
 \cond DH_{j+1}(z)&\le \frac{1+Cs^8}{1-Cs^8}\,e^{2s}e^{2C\delta^2}
 \le 1+C's .
 \end{aligned}
\]
The bounds for the three factors in the second line follow from \eqref{eq:displ},
\eqref{eq:q6ind} and \eqref{eq:tangent}, respectively.

On $M_j\setminus O_j$ we have
\[
 g_j(p)=p,\qquad (H_{j+1}\circ g_j)(p)=H_j(p).
\]
Two locally Lipschitz maps that agree on a measurable set have the same
differential almost everywhere on that set. Indeed, consider a point of density
one at which both maps are differentiable. If their differentials were different,
the values of the maps would differ by at least $c|h|$ for all sufficiently small
increments $h$ in some open cone. This contradicts the density assumption.
Applying this observation in local coordinates to the two identities above, with
$p\mapsto p$ viewed as the inclusion into the ambient space, we obtain
\[
 Dg_j(p)v=v,\qquad DH_{j+1}(g_j(p))Dg_j(p)v=DH_j(p)v
 \quad(v\in T_pM_j)
\]
almost everywhere on $M_j\setminus O_j$. The first identity identifies
the two $n$-dimensional tangent spaces isometrically. By the second,
$DH_{j+1}(g_j(p))$ and $DH_j(p)$ have the same singular values. In
particular, the condition number is unchanged almost everywhere on this set.

Each $g_j$ and its inverse preserve null sets. Thus pulling back the exceptional sets through the finitely many steps
still gives a null set. Since $O_0=M_0$, $O_J=\varnothing$
and $J<\infty$, the preceding argument gives \eqref{eq:cond} for $H=H_J$.
\subsection{Comparison of chords at different scales}

An estimate for the condition number alone gives no bound on the size of the
differential. To obtain the multiplicative constant in \eqref{eq:qbound} we
compare the chords directly on the successive manifolds. For related results on
strong $A_\infty$ weights see~\cite{DS,S3}, and for connections between metric
distortion, modulus and upper gradients see~\cite{HK95,HK,HKST,Tyson,V}.

Given $p\in\Gamma$, put $p_J=p$, $p_k=g_k^{-1}(p_{k+1})$ and $R_k(p)=r_k(p_k)$. By
\eqref{eq:geo-radii} we have $R_{k+1}(p)\le\tau R_k(p)$. Summing the displacement
estimates in \eqref{eq:geo-step} gives
\begin{equation}\label{eq:path}
 R_{k+1}(p)\le\tau R_k(p),\qquad
 |p-p_k|\le C_g\gamma\sum_{l=k}^{J-1}R_l(p)
 \le \frac{C_g\gamma}{1-\tau}R_k(p)\quad (k<J).
\end{equation}
For $k=J$ the displacement is zero. We define $m_k(p)=\|DH_k(p_k)\|$ only when
$R_k(p)>0$. The positive radii form an initial segment of the sequence by \eqref{eq:path}. If $R_{k+1}(p)>0$, then $p_k\in A_k$, so \eqref{eq:displ},
\eqref{eq:tangent} and \eqref{eq:update} give
\[
 (1-Cs^8)e^{-C\delta^2}\le\frac{m_{k+1}(p)}{m_k(p)}
 \le(1+Cs^8)e^{C\delta^2}.
\]
Since $\delta^2=s^{20}$, taking logarithms yields
\begin{equation}\label{eq:mdrift}
 |\log m_{k+1}(p)-\log m_k(p)|\le C s^8 .
\end{equation}

For a chord of length $d$, consider the first step at which the radius is at most
$d/s$. We apply the Hessian estimate at the preceding step, or use the initial
graph if the threshold is already met at step zero. We then sum the remaining
displacements.

\begin{lemma}\label{lem:compare}
Fix $p\in\Gamma$ and for $d>0$ put
\[
 j(d)=\min\{0\le k\le J:R_k(p)\le d/s\},\qquad i(d)=\max\{j(d)-1,0\}.
\]
Then for every $x\in\Gamma$ such that $|x-p|=d$ we have
\begin{equation}\label{eq:localdist}
 |H(x)-H(p)|=(1+O(s))\,m_{i(d)}(p)d .
\end{equation}
\end{lemma}

\begin{proof}
Write $j=j(d)$ and $i=i(d)$. The index $j$ is well defined since
$R_J(p)=0$. At level $j$ the bound $R_j(p)\le d/s$ gives
$|p-p_j|\le C\gamma d/s$ by \eqref{eq:path}. If $j>0$, then
$R_i(p)$ may be much larger than $d/s$, so \eqref{eq:path} alone
need not give a small displacement relative to $d$ at level $i$.
But $d/R_i(p)<s$, which allows us to linearize $H_i$. We therefore
compare chord lengths at level $j$ and pass back one step by
\eqref{eq:geo-step}. If $j=0$, we use the initial graph directly.
In either case $m_i(p)$ is defined, since $R_i(p)>0$ when $j>0$
and $O_0=M_0$.

By \eqref{eq:path} and the bound $\Lip r_j\le1/2$ we obtain
\[
 \begin{aligned}
 R_j(x)&\le R_j(p)+\tfrac12|x_j-p_j|,\\
 \big||x_j-p_j|-d\big|&\le C\gamma(R_j(p)+R_j(x))
 \le C\gamma(2d/s+\tfrac12|x_j-p_j|).
 \end{aligned}
\]
Absorbing the term $\tfrac12 C\gamma|x_j-p_j|$ gives $|x_j-p_j|=(1+O(\gamma/s))d$.
In particular, $R_j(x)\le (s^{-1}+2)d$.

Suppose first that $j>0$. It follows from \eqref{eq:geo-step} that
\[
 |x_i-p_i|=(1+O(\gamma/s+\delta))d\le2d<c_gR_i(p).
\]

We now compare the image chord with its linear approximation on this chart.
Let $\phi$ be the graph parametrization centered at $p_i$ given by
Proposition~\ref{prop:geometry}\textup{(i)}, and write $x_i=\phi(u)$. Since
$|u|\le2d$ and $\|D\phi\|\le2$, for $0\le v\le1$ we have
\[
 r_i(\phi(vu))\ge R_i(p)-\tfrac12|\phi(vu)-p_i|
 \ge R_i(p)-2d\ge R_i(p)/2 .
\]
Thus the lift of the segment is contained in $O_i$. Put $F=H_i\circ\phi$. By the
second derivative bound for the chart, \eqref{eq:q6ind} and the estimate
$\|(D\phi)^{-1}\|\le1$, we have along the segment
\[
 \begin{aligned}
 \|D^2F\|&\le \|\nabla^2H_i\|\|D\phi\|^2+\|DH_i\|\|D^2\phi\|\le C(1+M_*)R_i(p)^{-1}\|DF\| .
 \end{aligned}
\]
Here $(D\phi(u))^{-1}$ is the restriction to $T_{\phi(u)}M_i$ of the orthogonal
projection onto $T_{p_i}M_i$. Since $D\phi(0)$ is an isometry,
$\|DF(0)\|=m_i(p)$. Integrating $D^2F$ along the segment gives
\[
 \|DF(vu)\|\le m_i(p)+
 \frac{C(1+M_*)|u|}{R_i(p)}\int_0^v\|DF(tu)\|\dd t
 \qquad(0\le v\le1).
\]
Gronwall's inequality and a second use of the integral bound yield
\[
 \begin{aligned}
 \|DF(vu)\|&\le m_i(p)\exp\big(C(1+M_*)|u|/R_i(p)\big)\le 2m_i(p),\\
 \|DF(vu)-DF(0)\|&\le C(1+M_*)s\,m_i(p).
 \end{aligned}
\]
In particular, $m_i(x)\le\|DF(u)\|\le2m_i(p)$. Using $\cond DH_i(p_i)\le e^{2s}$,
we obtain
\[
 \begin{aligned}
 e^{-2s}m_i(p)|u|\le |DF(0)u|\le m_i(p)|u|,\\
 |F(u)-F(0)-DF(0)u|\le Cs\,m_i(p)|u|.
 \end{aligned}
\]
Now $|u|=(1+O(\gamma^2))|x_i-p_i|$, so $|H_i(x_i)-H_i(p_i)|=(1+O(s))m_i(p)d$.
Here the relative length error before applying $H_i$ is $O(\gamma/s+\delta)$
and the Taylor error is $O(s)m_i(p)d$.

The correction from level $i$ to level $j$ costs only a relative $O(s^8)$. By
\eqref{eq:update} and the first estimate in \eqref{eq:displ} we get
\[
 \big||H_j(x_j)-H_j(p_j)|-|H_i(x_i)-H_i(p_i)|\big|
 \le Cs^8|H_i(x_i)-H_i(p_i)|.
\]

Suppose next that $j=0$. Then $H_0$ is the orthogonal projection of a global graph
of slope at most $C_g\gamma$. Hence $m_0(x),m_0(p)$ and
$|H_0(x_0)-H_0(p_0)|/|x_0-p_0|$ all lie between $(1+C_g^2\gamma^2)^{-1/2}$ and
$1$. In either case we have
\[
 |H_j(x_j)-H_j(p_j)|=(1+O(s))m_i(p)d,\qquad m_i(x)\le2m_i(p).
\]

We now estimate the total displacement in the remaining steps. Fix $w\in\{p,x\}$
and $j\le k<J$. If $R_k(w)=0$, then $w_{k+1}=w_k$ and $H_{k+1}(w_{k+1})=H_k(w_k)$,
and all subsequent increments vanish. If $R_k(w)>0$, each radius from step $i$
through step $k$ is positive. Taking $e^{Cs^8}\le2$ in \eqref{eq:mdrift} and using
\eqref{eq:path}, we get
\[
 m_k(w)\le 2^{k-i}m_i(w)\le 2^{k-i+1}m_i(p),\qquad
 R_k(w)\le\tau^{k-j}(s^{-1}+2)d .
\]
Since $j-i\le1$, the product is bounded by
\[
 m_k(w)R_k(w)\le4(2\tau)^{k-j}(s^{-1}+2)d\,m_i(p).
\]
By \eqref{eq:update} and \eqref{eq:displ}, at each such step
\[
 \begin{aligned}
 |H_{k+1}(w_{k+1})-H_k(w_k)|
 &=|\widetilde H_k(w_k)-H_k(w_k)|\le CaR_k(w)m_k(w).
 \end{aligned}
\]
Summing and using $2\tau\le1/2$ and $a/s=s^7$, we obtain
\[
 \begin{aligned}
 |H(w)-H_j(w_j)|
 &\le\sum_{k=j}^{J-1}|H_{k+1}(w_{k+1})-H_k(w_k)|\\
 &\le Ca(s^{-1}+2)d\,m_i(p)\sum_{l\ge0}(2\tau)^l
 \le Cs^7d\,m_i(p).
 \end{aligned}
\]
If $j=J$, the sum is empty and no value of $m_J$ is needed. Applying this estimate to the two endpoints of the
chord proves \eqref{eq:localdist}.
\end{proof}

\begin{proof}[Proof of \eqref{eq:qbound} in Theorem~\ref{thm:main}]
We now estimate the number of steps between the scales associated with two chords.
For $0<d_1\le d_2$ put $j_a=j(d_a)$ and $i_a=i(d_a)$, $a=1,2$. Then $j_1\ge j_2$.
If $j_1>j_2$, we have
\[
 d_1/s<R_{j_1-1}(p)\le\tau^{j_1-1-j_2} R_{j_2}(p)
 \le\tau^{j_1-1-j_2}d_2/s .
\]
If $j_1=j_2$, we have $i_1=i_2$. Thus in either case
\[
 0\le i_1-i_2\le j_1-j_2\le 1+\frac{\log(d_2/d_1)}{\log(1/\tau)}.
\]
Substituting $\log(1/\tau)=\alpha_g/s$ from \eqref{eq:geopowers} gives
\[
 i_1-i_2\le 1+\frac{s}{\alpha_g}\log(d_2/d_1).
\]
Since $R_{i_1}(p)>0$, we can apply \eqref{eq:mdrift} at each intervening step to
obtain
\[
 \big|\log m_{i_1}(p)-\log m_{i_2}(p)\big|
 \le\sum_{k=i_2}^{i_1-1}|\log m_{k+1}(p)-\log m_k(p)|
 \le Cs^8(i_1-i_2).
\]

Let $p,y,z\in\Gamma$ be distinct. Put $t=|p-y|/|p-z|$ and label the two distances
in increasing order, $d_1\le d_2$. Applying \eqref{eq:localdist} to the two chords
with common endpoint $p$ and subtracting the logarithms, we obtain
\begin{equation}\label{eq:logratio}
 \begin{aligned}
 \left|\log\frac{|H(p)-H(y)|}{|H(p)-H(z)|}-\log t\right|
 &\le Cs+Cs^8\left(1+\frac{|\log t|}{\log(1/\tau)}\right)\\
 &\le C's+C's^9|\log t|.
 \end{aligned}
\end{equation}
Since
\[
 t\exp(C's^9|\log t|)=\max\{t^{1-C's^9},t^{1+C's^9}\},
 \qquad \exp(C's)\le1+C''s,
\]
substituting $s=\gamma^{1/11}$ gives \eqref{eq:qbound}.
\end{proof}

\begin{proof}[Proof of Theorem~\ref{thm:high}]
We replace Proposition~\ref{prop:geometry} and Lemma~\ref{lem:geomquant} by
Proposition~\ref{prop:highgeo}. The calculations in Sections~\ref{sec:rank}
and~\ref{sec:div} apply without change, since both the tangent spaces
and the target of the coordinate maps have dimension $n$. In the volume
comparison of Section~5.1 the ambient balls now have dimension $n+k$
in place of $n+1$. Thus we may use $D=D(n,k,A)$ colors.

In the proof of Proposition~\ref{prop:correction} we used only the induced metric,
the estimates for the derivatives of the charts, the bounds for the radii and the
area estimate \eqref{eq:geo-sparse}. Thus \eqref{eq:displ}--\eqref{eq:hess} hold
with constants that may also depend on $k,A$. We repeat the choice of
parameters following Lemma~\ref{lem:propagation} with this value of $D$.
After fixing $M_*$, take $N=2+48D$ and $P>N+10$, then choose $s$.
The induction and the argument on the inactive sets give \eqref{eq:cond}.
Finally, \eqref{eq:qbound} follows from Lemma~\ref{lem:compare} and
\eqref{eq:logratio}.
\end{proof}

\subsection{Extension across the horizontal plane}\label{sub:ext}

We return to codimension one. Azzam, Badger and Toro~\cite[Sections~8--9]{ABT}
give conditions for extending almost affine maps $E\to\R^N$ from closed sets $E\subset\R^n$ to all of $\R^n$.
Here our map is already defined on the entire horizontal plane, and we
must extend it in the normal direction as well.
Tukia and V\"ais\"al\"a~\cite{TV84} studied the extension of embeddings that are
close to similarities. In our setting the height estimate in \eqref{eq:cassc}
gives control of the normal component of the error when we approximate $H^{-1}$ by
a similarity on a ball.

\begin{proof}[Completion of the proof of Theorem~\ref{thm:main}]
Put $G=H^{-1}$. For distinct $x,y,z\in\R^n$ let
\[
 t=\frac{|x-y|}{|x-z|},\qquad T=\frac{|G(x)-G(y)|}{|G(x)-G(z)|}.
\]
In \eqref{eq:logratio} applied to $G(x),G(y),G(z)$ the ratio in the
domain of $H$ is $T$ and the image ratio is $t$. Hence
\[
 \begin{aligned}
 |\log T-\log t|&\le Cs+Cs^9|\log T|\le Cs+Cs^9|\log t|+Cs^9|\log T-\log t|.
 \end{aligned}
\]
Choose $s$ so that $Cs^9\le1/2$. Absorbing the term $Cs^9|\log T-\log t|$ into the
left-hand side gives $|\log T-\log t|\le 2Cs+2Cs^9|\log t|$. Exponentiating and
increasing $C$ if necessary, we obtain for $0<t\le6$
\[
 e^{-Cs}\min_{\pm}t^{1\pm Cs^9}
 \le T\le e^{Cs}\max_{\pm}t^{1\pm Cs^9}.
\]
In the normalized ball $|u|\le5$ we will compare distances to both
$0$ and $e_i$. Thus we need an additive error uniform down to zero for
ratios $t\le6$.
If $s$ is so small that $1\pm Cs^9\in[1/2,3/2]$, the mean value theorem applied to
the exponent gives
\[
 |t^{1\pm Cs^9}-t|
 \le Cs^9\sup_{1/2\le a\le3/2}t^a|\log t|\le C's^9 .
\]
Consequently, $|T-t|\le Cs$ uniformly for $0<t\le6$.

Fix $x\in\R^n$ and $R>0$, and put
\[
 L_R=|G(x+Re_1)-G(x)|,\qquad g(u)=\frac{G(x+Ru)-G(x)}{L_R}.
\]
For $|u|\le5$, apply the ratio estimate with base point $0$ and comparison points
$u,e_1$ in the rescaled coordinates. Since $|g(e_1)|=1$, this gives
$\big||g(u)|-|u|\big|\le Cs$. Next use $e_i$ as the base point and $u,0$ as the
comparison points. Since $|g(e_i)|=1+O(s)$, we obtain
\[
 \frac{|g(u)-g(e_i)|}{|g(e_i)|}=|u-e_i|+O(s),\qquad
 |g(u)-g(e_i)|=|u-e_i|+O(s).
\]
By continuity the estimates hold also when some of the points coincide.
Polarization gives
\[
 2\langle g(u),g(e_i)\rangle
 =|u|^2+1-|u-e_i|^2+O(s)=2u_i+O(s).
\]
Taking $u=e_j$, we see that the Gram matrix of $g(e_1),\ldots,g(e_n)$ is $I+O(s)$.

Polarization determines the tangential coordinates to order $s$.
The squared distances alone would give only an $O(\sqrt{s})$ bound on
the normal component. We use the height estimate to improve it.
For $|u|\le5$ we have $G(x+Ru)\in B(G(x),7L_R)$. Let $\Pi$ be the
orthogonal complement of the average normal on this ball. The average
has length at least $1-\gamma$, so \eqref{eq:cassc} gives
$\dist(g(u),\Pi)\le C\gamma$. Projecting two such vectors onto $\Pi$
changes their inner product by at most $C\gamma^2$, the product of
the bounds for their normal components.

Let $A$ have columns $P_\Pi g(e_i)$. Thus $A^{\mathsf T}A=I+O(s)$ and
$A^{\mathsf T}g(u)=u+O(s)$. The eigenvalues of $A^{\mathsf T}A$ lie
in $[1-Cs,1+Cs]$, whence $\|(A^{\mathsf T}A)^{-1/2}-I\|\le Cs$.
The polar factor

\[
 U=A(A^{\mathsf T}A)^{-1/2}
\]
is a linear isometry onto $\Pi$, fixed for the whole ball once $x,R$
are chosen. Hence $U^{\mathsf T}g(u)=u+O(s)$. Since
$UU^{\mathsf T}=P_\Pi$ and $\gamma=s^{11}$, we have
\[
 |g(u)-Uu|\le\dist(g(u),\Pi)+|U^{\mathsf T}g(u)-u|\le Cs .
\]
Returning to the original scale, we obtain
\begin{equation}\label{eq:approx}
 \sup_{|y-x|\le5R}|G(y)-S(y)|\le Cs L_R,\qquad
 S(y)=G(x)+bU(y-x),\qquad b=L_R/R .
\end{equation}

We now use $t$ for the signed height above the horizontal plane.
Put $G_h=G*\chi_h$ for $h>0$, where $\chi$ is a
smooth nonnegative radial function of integral one supported in the unit ball of
$\R^n$. The normal stretch of an extended similarity must equal its
tangential stretch. Thus we want $\cN(bU)=b\cN(U)$ with $|\cN(U)|=1$.
For an $(n+1)\times n$ matrix $B$ with columns $B_1,\ldots,B_n$ let
\[
 \cN(B)=
 \frac{*(B_1\wedge\cdots\wedge B_n)}{(|B|/\sqrt n)^{n-1}}\quad(B\ne0),\qquad
 \cN(0)=0 .
\]
Here $|B|$ denotes the Frobenius norm and $*$ the Euclidean Hodge star. We choose
the sign so that $(U,\cN(U))$ is positively oriented. In particular,
$\cN(bU)=b\cN(U)$ for $b>0$, so $\cN(B)$ need not be a unit vector.
Smoothness on the unit sphere and homogeneity of degree one give a
uniform bound for $D\cN$ away from zero. Integrating along segments,
splitting at zero if necessary and using continuity there, we see that
$\cN$ is globally Lipschitz. We define
\begin{equation}\label{eq:extend}
 \cF(x,t)=G_{|t|}(x)+t\,\cN(D_xG_{|t|}(x))\quad(t\ne0),\qquad
 \cF(x,0)=G(x).
\end{equation}

To compare the extension with a similarity of the ambient space, put $\widehat S(y,t)=S(y)+tb\,\cN(U)$. Convolution with a radial probability kernel preserves
affine maps. If $|y-x|\le2R$ and $0<h\le2R$, then
$B(y,h)\subset B(x,4R)$. Each derivative of order $k$ in $(y,h)$
of the rescaled kernel has $L^1$ norm at most $C_k h^{-k}$.
Convolving $G-S$ and using \eqref{eq:approx}, we obtain
\[
 |D_{y,h}^k(G_h(y)-S(y))|\le C s L_R h^{-k}\qquad (k=0,1,2).
\]
Set $h=|t|$ for $t\ne0$. Since $\cN$ is Lipschitz, the factor $|t|$ in the normal
term cancels $h^{-1}$ in the first derivative bound. This gives the first estimate
below for $t\ne0$. At $t=0$ it follows from \eqref{eq:approx}. We verify the
second estimate separately.
\begin{align}
 |\cF(y,t)-\widehat S(y,t)|&\le CsL_R\qquad (|y-x|\le2R,\ |t|\le2R),\label{eq:zero}\\
 \|D\cF(y,t)-D\widehat S\|&\le Csb\qquad (|y-x|\le2R,\ R/2\le |t|\le2R).
 \label{eq:one}
\end{align}
For the second estimate put $B=D_yG_h(y)$. If $R/2\le h\le 2R$, then
$\|B-bU\|\le Csb$, so $B\ne0$ throughout this range and
$\|D\cN(B)\|\le C_n$. Here $\partial_t h=\operatorname{sgn}t$
has absolute value one. Differentiating the difference of the normal
terms gives
\[
 \begin{aligned}
 \|D_{y,t}[t(\cN(B)-b\cN(U))]\|
 &\le |\cN(B)-\cN(bU)|+C_n h\|D_{y,h}B\|\\
 &\le CsL_R(h^{-1}+h\,h^{-2})\le Csb .
 \end{aligned}
\]
This proves \eqref{eq:one}. Finally, as $t\to0$,
\[
 |\cF(y,t)-G(y)|\le |G_h(y)-G(y)|+h|\cN(D_yG_h(y))|
 \le C_n h\Lip G ,
\]
so the map in \eqref{eq:extend} is continuous on the horizontal plane.

Let $P=(x,t)$ and $Q=(y,u)$, where $d=|P-Q|>0$ and $|t|\ge|u|$.
For separated points we use \eqref{eq:zero} at scale $d$. For nearby
points the segment stays off the plane, and we use \eqref{eq:one} at
scale $|t|$.

Suppose first that
$d\ge |t|/2$. We use the approximation centered at $x$ with $R=d$. By
\eqref{eq:zero} we get
\[
 \big||\cF(P)-\cF(Q)|-bd\big|\le Cs L_R=Csb d .
\]
If $d<|t|/2$, put $R=|t|$. The absolute value of the last coordinate along $[P,Q]$
lies between $R/2$ and $R$, and its horizontal projection stays in
$B(x,R/2)$. We use the same similarity $\widehat S$ along the entire
segment. By \eqref{eq:one},
\[
 \begin{aligned}
 |\cF(Q)-\cF(P)-D\widehat S(Q-P)|
 &\le d\int_0^1\|D\cF(P+\theta(Q-P))-D\widehat S\|\dd\theta\le Csbd .
 \end{aligned}
\]
Since $|D\widehat S(Q-P)|=bd$, the reverse triangle inequality gives
$\big||\cF(Q)-\cF(P)|-bd\big|\le Csbd$ also in this case.
Using $(\Lip G^{-1})^{-1}\le b\le\Lip G$, we conclude that
$\cF$ is a bi-Lipschitz embedding. Its image is closed by completeness and open by
invariance of domain. Hence the image is the whole space.

It remains to bound the maximal dilatation. The scale $b$ may depend on the ball,
but it cancels in the singular-value ratio. At a point with $t\ne0$ take $R=|t|$.
Then $D\widehat S=b(U,\cN(U))$ is an orientation-preserving similarity. By
\eqref{eq:one} every matrix on the segment joining $D\widehat S$ to $D\cF$ has
smallest singular value at least $(1-Cs)b>0$. The determinant cannot change sign
on the segment, so $J_{\cF}>0$. Let $\sigma_1\ge\cdots\ge\sigma_{n+1}$ denote the
singular values of $D\cF$. Since $\sigma_1\le(1+Cs)b$ and
$J_{\cF}=\prod_i\sigma_i$, we get
\[
 \max\left\{\frac{\sigma_1^{n+1}}{J_{\cF}},
             \frac{J_{\cF}}{\sigma_{n+1}^{n+1}}\right\}
 \le\left(\frac{\sigma_1}{\sigma_{n+1}}\right)^n
 \le\left(\frac{1+Cs}{1-Cs}\right)^n\le1+C's .
\]
The horizontal plane has measure zero. Thus $K(\cF)\le1+C's$, and substituting
$s=\gamma^{1/11}$ gives \eqref{eq:ambient}.
\end{proof}
\Needspace{10\baselineskip}
\subsection{Hypersurfaces with a \texorpdfstring{$C^2$}{C2} compactification}

\begin{corollary}\label{cor:compactification}
Let $n\ge3$ and suppose that $\Gamma\subset\R^{n+1}$ is a connected embedded $C^2$
hypersurface whose one-point compactification is a closed embedded $C^2$
hypersurface in $\mathbb S^{n+1}$. If \eqref{eq:cassc} holds for some
$0<\gamma\le\gamma_0(n)$, then all the conclusions of Theorem~\ref{thm:main} hold.
The constants in \eqref{eq:cond}--\eqref{eq:ambient} depend only on $n$.
\end{corollary}

\begin{proof}
We construct ambient diffeomorphisms that fix infinity, have Euclidean
differentials uniformly close to $I$ and carry $\Gamma$ to hypersurfaces
with smooth compactification.
Put $o=\infty$ and $\Sigma=\Gamma\cup\{o\}$. By compactness the map
$\Psi(p,t)=\exp_p(t\nu_\Sigma(p))$ is a $C^1$ diffeomorphism onto a tubular
neighborhood for $p\in\Sigma$ and $|t|<b$, provided that $b>0$ is sufficiently
small. Define $d$ in this tube by $d(\Psi(p,t))=t$. Using a partition of unity and
convolution in local charts~\cite{LeeSM}, choose smooth functions $d_k$ converging
to $d$ in $C^1$ on $|t|\le3b/4$. Subtract $d_k(o)$ so that the approximations
vanish at $o$. For large $k$ we have
\[
 \partial_t(d_k\circ\Psi)>1/2\quad(|t|\le b/2),\qquad
 \pm d_k(\Psi(p,\pm b/2))>0 .
\]
In this smaller tube the zero set is a smooth embedded hypersurface $\Sigma_k$. It
is a normal graph $t=h_k(p)$ with $h_k(o)=0$. Writing $F_k=d_k\circ\Psi$,
we have
\[
 \|h_k\|_\infty\le2\|F_k(\cdot,0)\|_\infty,\qquad
 Dh_k(p)=-\frac{D_pF_k(p,h_k(p))}{\partial_tF_k(p,h_k(p))}.
\]
Since $F_k(p,t)\to t$ in $C^1$, these estimates give $\|h_k\|_{C^1}\to0$.
Choose $\chi\in C_c^\infty((-b/2,b/2))$ equal to one near zero and set
\[
 T_k(\Psi(p,t))=\Psi\big(p,t+\chi(t)h_k(p)\big).
\]
Extend $T_k$ by the identity outside the tube. Since $1+\chi'(t)h_k(p)>0$ for
large $k$, the resulting maps are $C^1$ diffeomorphisms that fix $o$. Moreover,
$T_k(\Sigma)=\Sigma_k$ and $T_k\to\id$ in $C^1$.

Denote the same map in Euclidean coordinates by $G_k$. Near infinity use the
inversion $\iota(x)=x/|x|^2$. The map $S_k=\iota\circ G_k\circ\iota$ fixes the
origin, and $\xi_k=\sup\|DS_k-I\|\to0$ on a fixed small ball. Consequently
$|S_k(z)-z|\le\xi_k|z|$. Writing $z=\iota(x)$ and $P(z)=I-2zz^{\mathsf T}/|z|^2$,
we obtain
\[
 DG_k(x)=\frac{|z|^2}{|S_k(z)|^2} P(S_k(z))\,DS_k(z)\,P(z).
\]
For $z\ne0$ the relative error bound above gives
\[
 \left|\frac{|S_k(z)|}{|z|}-1\right|\le\xi_k,\qquad
 \left|\frac{S_k(z)}{|S_k(z)|}-\frac{z}{|z|}\right|\le2\xi_k .
\]
Thus $\|P(S_k(z))-P(z)\|\le C\xi_k$. Since $P(z)^2=I$, the differential
differs from $I$ by at most $C\xi_k$ outside a compact set. On the remaining compact set we use
convergence in $C^1$. It follows that
\[
 \delta_k=\sup_{\R^{n+1}}\|DG_k-I\|\longrightarrow0,\qquad
 \Lip(G_k-\id)\le\delta_k .
\]
Put $\Gamma_k=G_k(\Gamma)$ and $\sigma_k=\HH^n|_{\Gamma_k}$. Choosing the
orientations consistently, we obtain
\[
 J_\Gamma G_k=1+O_n(\delta_k),\qquad
 |\nu_k(G_k(x))-\nu(x)|\le C_n\delta_k
\]
by the inverse transpose formula.

For $p\in\Gamma$, $r>0$ and $\delta_k\le1/3$ the ball $B_k=B(G_k(p),r)$ satisfies
\[
 \Gamma\cap B(p,r/2)\subset \Gamma\cap G_k^{-1}(B_k)
 \subset \Gamma\cap B(p,2r).
\]
The proof of \eqref{eq:area} applies also to $C^2$ hypersurfaces. Taking
$v=\bar\nu_{p,2r}$ and applying the area formula gives
\[
 \begin{aligned}
 \frac{1}{\sigma_k(B_k)}\int_{B_k}|\nu_k-v|\dd\sigma_k
 &\le\frac{C_n}{\sigma(B(p,r/2))}
        \int_{B(p,2r)}\big(|\nu-v|+\delta_k\big)\dd\sigma\le C_n(\gamma+\delta_k).
 \end{aligned}
\]
If $x\in\Gamma$ and $G_k(x)\in B_k$, then
\[
 |\langle G_k(x)-G_k(p),v\rangle|
 \le |\langle x-p,v\rangle|+\delta_k|x-p|
 \le 2(\gamma+\delta_k)r .
\]
The average of $\nu_k$ over $B_k$ differs from $v$ by at most
$C_n(\gamma+\delta_k)$. Consequently \eqref{eq:cassc} holds on $\Gamma_k$ with
constant $C'_n(\gamma+\delta_k)$.

For $\gamma\le\gamma_0/(2C'_n)$ choose the index so large that
$\delta_k\le\min\{1/3,\gamma\}$ and apply Theorem~\ref{thm:main} with parameter
$2C'_n\gamma$. Denote the resulting maps by $H_k,\cF_k$ and set
\[
 H=H_k\circ G_k|_\Gamma,\qquad \cF=G_k^{-1}\circ\cF_k,\qquad
 L_k=\frac{1+\delta_k}{1-\delta_k}\le1+C\gamma .
\]
By construction, $\cF(x,0)=H^{-1}(x)$. The compositions increase the bounds for
the condition number and the maximal dilatation by factors of at most $L_k$ and
$L_k^n$, respectively. Let $\gamma'=2C'_n\gamma$ and $\alpha=C(\gamma')^{9/11}$.
Since $L_k\ge1$, the control function for $H$ satisfies
\[
 \eta_{\gamma'}(L_kt)
 \le (1+C(\gamma')^{1/11})L_k^{1+\alpha}
       \max\{t^{1-\alpha},t^{1+\alpha}\}.
\]
As $L_k^{1+\alpha}\le L_k^2\le1+C_n\gamma$, we obtain \eqref{eq:qbound} after
increasing the dimensional constant.
Thus a single choice of $k$ with $\delta_k\le\min\{1/3,\gamma\}$
suffices.
\end{proof}

\subsection{A lower bound for the weak quasisymmetry constant}

To study the multiplicative constant in \eqref{eq:qbound} at $t=1$, define the
weak quasisymmetry constant of a homeomorphism $H:\Gamma\to\R^n$ by
\[
 L(H)=\sup_{0<|x-y|\le |x-z|}\frac{|H(x)-H(y)|}{|H(x)-H(z)|}.
\]
If $H$ is $\eta$-quasisymmetric, then $L(H)\le\eta(1)$. To estimate the distortion
of a finite set, Huang and Bian~\cite[Proposition~4.7]{Bian} considered a regular simplex
and moved its center in the normal direction. We add a second regular simplex with
one vertex in common with the first and leave its center in the plane. The common
vertex allows us to compare the two radii in the image using only the order of the
distances.

\begin{proposition}\label{prop:lower}
Let $n\ge3$. For all sufficiently small $\gamma>0$ there exists a smooth graph
$\Gamma_\gamma$ that coincides with a plane outside a compact set, has chord-arc
constant at most $\gamma$ and satisfies
\[
 c_n\gamma^2\le \inf_{H:\Gamma_\gamma\to\R^n}\big(L(H)-1\big)\le C_n\gamma^2 ,
\]
where we take the infimum over all homeomorphisms of the graph onto $\R^n$.
\end{proposition}

\begin{proof}
Choose $\chi\in C_c^\infty(B^n(0,1/4))$ with $\chi(0)=1$ and let $\Gamma_\gamma$
be the graph of $h\chi$, where $h=c\gamma$. Both the slope of the graph and the
distance of its upward unit normal from the vertical unit vector are bounded by
$Ch$. The absolute value of the vertical component of any chord is at most $Ch$
times the length of the chord. Thus \eqref{eq:cassc} holds if $c$ is sufficiently
small. For the horizontal projection the ratio of the upper and lower Lipschitz
bounds is at most $\sqrt{1+C h^2}$. This proves the upper estimate.

Identify the horizontal plane with $\R^n\times\{0\}$. Take a regular $n$-simplex
of circumradius one centered at the origin. Denote its vertices by
$v_1,\ldots,v_{n+1}$ and its edge length by $\ell=\sqrt{2+2/n}$. Put
$w_i=2v_1-v_i$, $q=2v_1$ and $o=(0,h)$. All the vertices of the two simplices
belong to the flat part of the graph, and $w_1=v_1$. For each $i$ we have
\[
 |o-v_i|=\sqrt{1+h^2},\qquad |q-w_i|=1 .
\]
Write $L(H)=1+\epsilon$. If $\epsilon\ge h^2$, the desired lower bound follows
from $h=c\gamma$. We may therefore assume that $\epsilon<h^2$. Rescale $H$ so that
$|H(v_1)-H(v_2)|=\ell$. For two edges with a common vertex the ratio
of their image lengths lies between $(1+\epsilon)^{-1}$ and $1+\epsilon$,
by applying weak quasisymmetry at that vertex in both orders.
Since $w_1=v_1$, we can join any two edges by a chain of $m$ such
comparisons through this vertex, with $m$ bounded in terms of $n$.
The ratio of the two image lengths lies between $(1+\epsilon)^{-m}$ and
$(1+\epsilon)^m$. Thus every image edge has length $\ell+O_n(\epsilon)$.

For either image simplex denote its vertices by $z_i$ and their barycenter by $b$.
Since $\sum_i(z_i-b)=0$, we have
\[
 |z_i-b|^2=\frac1{n+1}\sum_j|z_i-z_j|^2
       -\frac1{2(n+1)^2}\sum_{j,k}|z_j-z_k|^2
       =1+O_n(\epsilon).
\]
Let $A$ be the matrix with columns $z_i-z_1$, $2\le i\le n+1$. By polarization,
writing $\mathbf1=(1,\ldots,1)^{\mathsf T}\in\R^n$, we obtain
\[
 A^{\mathsf T}A=\tfrac{\ell^2}{2}(I+\mathbf1\mathbf1^{\mathsf T})
 +O_n(\epsilon),\qquad
 \lambda_{\min}(A^{\mathsf T}A)\ge\ell^2/4 .
\]
Let $z$ be $H(o)$ for the first simplex and $H(q)$ for the second. The pairwise
ratios of the distances $|z-z_i|$ are at most $1+\epsilon$. These distances are
uniformly bounded, since the corresponding radii on the graph are smaller than the
edge length. Hence
\[
 2(z-b)\cdot(z_i-z_1)=|z_i-b|^2-|z_1-b|^2-|z-z_i|^2+|z-z_1|^2=O_n(\epsilon).
\]
It follows that $|z-b|\le(2/\ell)|A^{\mathsf T}(z-b)|\le C_n\epsilon$. In
particular, the distances from $H(o)$ and $H(q)$ to $H(v_1)$ are both
$1+O_n(\epsilon)$.

Set $u=(\sqrt{1+h^2}-1)/2$. Since $u<1/4$ and $|q|=2$, the set
$D=\Gamma_\gamma\cap B(q,u)$ is an open disk in the horizontal plane.
Since both image radii are $1+O_n(\epsilon)$, it remains to show that
$H(D)$ contains a ball of radius $c_n'u$ about $H(q)$. Comparing this
ball with the outer ball centered at $H(v_1)$ will force $u\le C_n\epsilon$.
If $x\in D$,
then $|x-v_1|<1+u<1+2u=|o-v_1|$, and hence
\[
 |H(x)-H(v_1)|\le(1+\epsilon)|H(o)-H(v_1)|\le1+C_n\epsilon .
\]
Let $k$ be the smallest positive integer such that $2^{-k}\le u$, and put
$q_j=q+2^{-j}(v_1-q)$ for $0\le j\le k$. The whole segment $[q,v_1]$ lies on the
graph. For $0\le j<k$, the point $q_{j+1}$ is the midpoint of $[q,q_j]$. Applying
weak quasisymmetry at $q_{j+1}$ and then the triangle inequality gives
\[
 |H(q)-H(q_j)|\le(2+\epsilon)|H(q)-H(q_{j+1})|.
\]
Iterating gives the factor
\[
 (2+\epsilon)^{-k}=2^{-k}(1+\epsilon/2)^{-k}
 \ge 2^{-k}e^{-k\epsilon/2}.
\]
Since $2^{-k}>u/2$ and $u\asymp h^2$, we have
$k\epsilon\le Ch^2\log(1/h)=o(1)$. Consequently
\[
 |H(q)-H(q_k)|\ge 2^{-k}e^{-k\epsilon/2}|H(q)-H(v_1)|\ge c_nu .
\]
For every $x\in\partial_{\Gamma_\gamma}D$ we have $|q-q_k|\le u=|q-x|$. It follows
that $|H(q)-H(x)|\ge c_nu/(1+\epsilon)$. Since $H$ is a homeomorphism onto $\R^n$,
the set $H(D)$ is open and $\partial H(D)=H(\partial_{\Gamma_\gamma}D)$.
A segment from $H(q)$ to a point outside $H(D)$ must meet this boundary.
The lower bound for the boundary distance and the preceding upper bound
therefore give
\[
 B(H(q),c_n'u)\subset H(D)\subset \overline B(H(v_1),1+C_n\epsilon).
\]
Taking the supremum of $|z-H(v_1)|$ over $z\in B(H(q),c_n'u)$ and using
$|H(q)-H(v_1)|\ge1-C_n\epsilon$, we obtain $1-C_n\epsilon+c_n'u\le1+C_n\epsilon$.
The lower bound follows since $u\ge ch^2$.
\end{proof}

The graph in Proposition~\ref{prop:lower} gives a lower bound for the supremum over all admissible hypersurfaces. For each such
hypersurface Theorem~\ref{thm:main} gives the upper bound by
\eqref{eq:qbound} at $t=1$. Thus
\[
 c_n\gamma^2\le \sup_\Gamma\inf_H\bigl(L(H)-1\bigr)
 \le C_n\gamma^{1/11},
\]
where $\Gamma$ ranges over all smooth hypersurfaces satisfying \eqref{eq:cassc}
and $H$ over all homeomorphisms of $\Gamma$ onto $\R^n$. The optimal order of this
quantity as $\gamma\to0$ is unknown, as is the optimal dependence on $\gamma$ of
the exponents in \eqref{eq:qbound}.

\section{Parametrizations of the support of a perimeter measure}\label{sec:perimeter}

We use a height estimate for $\supp\mu$ to approximate it by smooth hypersurfaces
with uniformly bounded chord-arc constants.

\subsection{Area bounds and approximation by half-spaces}

Write $\chi=\mathbf1_\Omega$, $\mu=|D\chi|$, $\Gamma=\supp\mu$ and
$D\chi=-\nu\mu$. Unless otherwise stated, averages in this subsection are taken
with respect to $\mu$. Put $e(p,r)=\nu^\mu_{p,r}/|\nu^\mu_{p,r}|$. On each
component of $\R^{n+1}\setminus\Gamma$ the distributional gradient of $\chi$ is
zero. We call the component interior if $\chi=1$ almost everywhere on it, and
exterior if $\chi=0$ almost everywhere on it.

\begin{lemma}\label{lem:bvflat}
Suppose that the upper bound $\gamma$ for the mean oscillation of the normal is
sufficiently small. Then $\mu=\HH^n|_\Gamma$ and, for every $p\in\Gamma$ and
$r>0$, we have
\begin{equation}\label{eq:bvarea}
 cr^n\le\mu(B(p,r))\le Cr^n,\qquad
 \sup_{q\in\Gamma\cap B(p,r)}|\langle q-p,e(p,r)\rangle|\le C\gamma r .
\end{equation}
In $B(p,r)$ the cap of signed height greater than $C\gamma r$ lies on the exterior
side, and the cap of signed height less than $-C\gamma r$ lies on the interior
side. In particular, \eqref{eq:cassc} holds with constant $C\gamma$. Moreover,
$\Gamma$ is path connected.
\end{lemma}

\begin{proof}
We first use the flux through spheres to bound the perimeter from above.
The Euclidean isoperimetric inequality then gives a lower volume bound for
each phase, and relative isoperimetry in the ball gives the lower perimeter bound.
Put $B_r=B(p,r)$, $V(r)=|\Omega\cap B_r|$ and $W(r)=|B_r\setminus\Omega|$. The
bound on the mean oscillation gives $|\nu^\mu_{p,r}|\ge1-\gamma$. For almost every
$r$ the Gauss--Green formula and integration in spherical coordinates~\cite{EG}
give
\[
 (1-\gamma)\mu(B_r)\le\left|\int_{B_r}\nu\dd\mu\right|
 =\left|\int_{\partial B_r}\chi(x)\frac{x-p}{r}\dd\HH^n(x)\right|
 \le\min\{V'(r),W'(r)\}.
\]
The boundary integral is unchanged if we replace $\chi$ by $\chi-1$, since the
integral of the outer unit normal over the sphere is zero. The two choices give
the bounds $V'(r)$ and $W'(r)$, respectively. Their sum is the area of the sphere.
Monotonicity of $\mu(B_r)$ extends the resulting upper bound from almost
every radius to every radius, giving
$\mu(B_r)\le Cr^n$. If $V(r)W(r)=0$, then $\chi$ is constant almost
everywhere in $B_r$, contradicting $p\in\supp\mu$.

By slicing we have $|D\mathbf1_{\Omega\cap B_r}|(\R^{n+1})\le\mu(B_r)+V'(r)$ for
almost every $r$. Applying the Euclidean isoperimetric inequality to each of the
two phases, we obtain
\[
 V^{n/(n+1)}\le C(\mu(B_r)+V')\le CV',\qquad
 W^{n/(n+1)}\le C(\mu(B_r)+W')\le CW'.
\]
On $[t,r]$, $0<t<r$, we have $V\ge V(t)>0$. Hence almost everywhere
\[
 (V^{1/(n+1)})'=\frac{V'}{(n+1)V^{n/(n+1)}}\ge c .
\]
Integration gives $V(r)^{1/(n+1)}-V(t)^{1/(n+1)}\ge c(r-t)$
and the same estimate for $W$. Letting $t\downarrow0$, we get
$\min(V,W)\ge cr^{n+1}$. The relative isoperimetric inequality in the ball now
gives $\mu(B_r)\ge cr^n$.

To identify $\mu$ on its support, suppose that $E\subset\Gamma$ is a Borel set of
$\mu$-measure zero. Cover $E$ by balls of arbitrarily small radii centered on $E$
and contained in a given open set $U\supset E$. The fivefold covering lemma and
the lower area bound just proved give $\HH^n(E)\le C\mu(U)$. Letting $\mu(U)\to0$ proves
$\HH^n|_\Gamma\ll\mu$.

By the structure theorem for sets of locally finite
perimeter~\cite{EG}, the measure $\mu$ is the restriction of $\HH^n$ to the
reduced boundary. Consequently the remainder of $\Gamma$ has $\HH^n$-measure zero.
This proves $\mu=\HH^n|_\Gamma$. In particular, the averaging argument used to
prove \eqref{eq:geo-angle} applies to $\mu$.

We first approximate the set by a half-space whose boundary need not pass through
the center of the ball. Use coordinates centered at $p$ with vertical axis
$v_r=e(p,2r)$. Write $x=(u,t)$ in the cylinder $Z_r=D_r\times(-r,r)$, where $D_r$
denotes the disk of radius $r$ in $v_r^\perp$. Put
\[
 h(u)=\int_{-r}^r\chi(u,t)\dd t-r,\qquad b_r=|D_r|^{-1}\int_{D_r} h(u)\dd u.
\]
Thus $h$ records the length of the part of each vertical section in
$\Omega$, less $r$, and $b_r$ is its average. Allowing the boundary plane
to shift by $b_r$ lets us apply the Poincar\'e inequality for functions
of bounded variation before estimating the offset itself.
Given $\eta\in C_c^1(D_r;v_r^\perp)$, test the identity $D\chi=-\nu\mu$ against
the vector field $(\eta(u),0)\xi(t)$ in these coordinates, where $0\le\xi\le1$ has
compact support in $(-r,r)$. Let the smooth cutoffs $\xi$ increase to one. Since
the field has no vertical component, its divergence is $\xi(t)\Div_u\eta(u)$.
Hence
\[
 \int_{D_r}h\,\Div_u\eta\dd u
 =\int_{Z_r}\eta(u)\cdot P_{v_r^\perp}\nu\dd\mu .
\]
The constant $-r$ in $h$ contributes zero. Thus, for $\pi(u,t)=u$,
$Dh$ is the pushforward under $\pi$ of $-(P_{v_r^\perp}\nu)\mu$
restricted to $Z_r$. Since $Z_r\subset B(p,2r)$ and $v_r=e(p,2r)$,
the bound $|P_{v_r^\perp}\nu|\le|\nu-v_r|$ and the Poincar\'e inequality
for functions of bounded variation give
\[
 |Dh|(D_r)\le\int_{Z_r}|\nu-v_r|\dd\mu\le C\gamma r^n,\qquad
 \int_{D_r}|h-b_r|\dd u\le C\gamma r^{n+1}.
\]

We next examine the vertical sections. Almost every such section has finite
perimeter in $(-r,r)$. The measure of the set of $u$ for which $\chi(u,\cdot)$ has
an upward jump is bounded by
\[
 \int_{D_r}(D_t\chi(u,\cdot))_+((-r,r))\dd u
 \le\int_{Z_r}(-\nu\cdot v_r)_+\dd\mu\le C\gamma r^n .
\]

Each section with an upward jump contributes at least one to the first
integral. To bound this integral, fix a cylinder $D'\times I'$ compactly
contained in $Z_r$ and take $\epsilon$ smaller than its distance to the
boundary of $Z_r$. For $\chi_\epsilon=\chi*\varphi_\epsilon$, Fubini's
theorem and $(\partial_t\chi_\epsilon)_+\le((D_t\chi)_+)*\varphi_\epsilon$
give
\[
 \int_{D'}\int_{I'}(\partial_t\chi_\epsilon)_+\dd t\dd u
 \le (D_t\chi)_+(Z_r).
\]
Pass to a subsequence converging in $L^1(I')$ on almost every section.
Lower semicontinuity of the positive variation on each such section
and Fatou's lemma give the same bound for the integral of the positive
variations over $D'$. Now exhaust $Z_r$ by these cylinders. The argument
with total variation also proves that almost every section has finite
perimeter.

For almost every $u$ outside this exceptional set, the section has no upward jump
and hence agrees almost everywhere with $\mathbf1_{\{t<h(u)\}}$. This includes the
empty and full sections. The error in the cylinder is bounded by
$\int_{D_r}|h-b_r|\dd u$ on the ordinary sections and by
$2r\cdot C\gamma r^n$ on the exceptional ones. Thus, putting
$P_{p,r}=\{x:\langle x-p,v_r\rangle<b_r\}$, we obtain
\begin{equation}\label{eq:bvhalf}
 |(\Omega\mathbin{\triangle} P_{p,r})\cap B_r|\le C\gamma r^{n+1}.
\end{equation}

\textit{A preliminary bound on the offset.}\enspace
Suppose that $|b_r|>r/8$. Then $B(p,r/8)$ lies entirely on one side of the
boundary plane. The lower volume bound for the other phase contradicts
\eqref{eq:bvhalf} when $\gamma$ is small. We conclude that $|b_r|\le r/8$.

\textit{Comparison of consecutive offsets.}\enspace
We first rotate one plane and then compare the offsets of the two
parallel planes. Keeping $b_{r/2}$ fixed, replace $v_{r/2}$ by $v_r$.
Put $B=B(p,r/2)$ and
\[
 P'=\{x:\langle x-p,v_r\rangle<b_{r/2}\}.
\]
If $x\in(P'\mathbin{\triangle}P_{p,r/2})\cap B$, then $b_{r/2}$ lies between
$\langle x-p,v_r\rangle$ and $\langle x-p,v_{r/2}\rangle$. Hence by
\eqref{eq:geo-angle} we have
\[
 |\langle x-p,v_r\rangle-b_{r/2}|
 \le |x-p|\,|v_r-v_{r/2}|\le C\gamma r .
\]
The slab has volume at most $C\gamma r^{n+1}$ in $B$. Applying \eqref{eq:bvhalf}
at both scales gives
\[
 \begin{aligned}
 |(P_{p,r}\mathbin{\triangle}P')\cap B|
 &\le |(P_{p,r}\mathbin{\triangle}\Omega)\cap B|
      +|(\Omega\mathbin{\triangle}P_{p,r/2})\cap B|+|(P_{p,r/2}\mathbin{\triangle}P')\cap B|
 \le C\gamma r^{n+1}.
 \end{aligned}
\]
On the other hand, if $\omega_n$ denotes the volume of the unit $n$-ball, then
\[
 \begin{aligned}
 |(P_{p,r}\mathbin{\triangle}P')\cap B|
 &=\omega_n\left|\int_{b_{r/2}}^{b_r}(r^2/4-t^2)^{n/2}\dd t\right|\ge c_n r^n |b_r-b_{r/2}|,
 \end{aligned}
\]
since both heights belong to $[-r/8,r/8]$. It follows that $|b_r-b_{r/2}|\le C\gamma r$. Since $|b_{2^{-j}r}|\le2^{-j}r/8$, summing over the dyadic scales
gives
\[
 |b_r|\le\sum_{j=0}^{\infty}|b_{2^{-j}r}-b_{2^{-j-1}r}|
 \le C\gamma r\sum_{j=0}^{\infty}2^{-j}\le C'\gamma r .
\]
Moving the plane back to $p$ changes the volume in $B_r$ by at most
$Cr^n|b_r|\le C\gamma r^{n+1}$. Thus \eqref{eq:bvhalf} holds also for
the half-space through $p$ with the same normal.

\textit{The height of an arbitrary support point.}\enspace
Fix $q\in\Gamma\cap B(p,r/2)$. Since $B(q,r/2)\subset B(p,2r)$,
the area bounds and \eqref{eq:geo-angle} give
$|e(q,r/2)-v_r|\le C\gamma$. In $B(q,r/4)$ we compare the half-spaces
through $p$ and $q$ at scales $r$ and $r/4$, respectively. Each differs
from $\Omega$ there by a set of volume at most $C\gamma r^{n+1}$
by the centered version of \eqref{eq:bvhalf}. Replacing $e(q,r/2)$
by $v_r$ in the second half-space costs at most another $C\gamma r^{n+1}$
by the slab estimate. The symmetric difference of the two parallel
half-spaces in this ball therefore has volume at most $C'\gamma r^{n+1}$.
Each parallel section of $B(q,r/4)$ within
distance $r/8$ of the boundary plane through $q$ has area at least $cr^n$. Thus,
writing $d=|\langle q-p,v_r\rangle|$, we get
\[
 cr^n\min\{d,r/8\}\le C\gamma r^{n+1}.
\]
For small $\gamma$ the right side is less than $cr^{n+1}/8$, so
$d<r/8$ and $d\le C\gamma r$. Replacing $r$ by $2r$ and comparing the normals
on concentric balls gives \eqref{eq:bvarea}.

Each cap is connected and disjoint from $\Gamma$, so $\chi$ is constant
almost everywhere there. For small $\gamma$ the balls
$B(p\pm(r/2)e(p,r),r/8)$ lie in the respective caps. By
\eqref{eq:geo-angle}, $|e(p,r)-e(p,2r)|\le C\gamma$, so these balls
also lie on the corresponding sides of the plane through $p$ with normal
$v_r$. The wrong value of $\chi$ on either cap would give an error of
at least $cr^{n+1}$ in the centered version of \eqref{eq:bvhalf}.
Thus the upper cap is exterior and the lower cap interior.

We finish by proving path connectedness. Fix $x,y\in\Gamma$ with $d=|x-y|>0$. In
$B(x,2d)$ the midpoint of $[x,y]$ has absolute height at most $C\gamma d$ above
the approximating plane. Move the midpoint a distance $C'\gamma d$ in each of the
two normal directions. If $C'$ is sufficiently large, the resulting points belong
to opposite caps. The segment joining them meets $\Gamma$. Choose a point of
intersection as an approximate midpoint in $\Gamma$. Each of the two new chords
has length at most $3d/4$. Parametrize the polygonal paths on $[0,1]$, keeping the old dyadic
vertices fixed and inserting the new points at dyadic midpoints. The
successive uniform distances are at most $C(3/4)^k d$. The path at step $k$ stays
within distance $(3/4)^k d$ of $\Gamma$. The uniform limit is therefore a path in
the support joining the prescribed points.
\end{proof}

\subsection{Smooth approximation and truncation at infinity}

\begin{lemma}\label{lem:bvapprox}
Under the assumptions of Lemma~\ref{lem:bvflat} there is a sequence of connected
smooth embedded hypersurfaces converging locally in Hausdorff distance to
$\Gamma$. Each hypersurface coincides with a plane outside a ball and satisfies
\eqref{eq:cassc} with the same constant $C\gamma$.
\end{lemma}

\begin{proof}
After a translation we may assume that $0\in\Gamma$. Fix $R>1$ and choose smooth
radial functions $0\le\eta,\zeta\le1$ as follows. Let $\eta$ vanish on the unit
ball and equal one outside the ball of radius two. Let $\zeta$ equal one on the
ball of radius three and vanish outside the ball of radius four. Choose
$0<b<1/100$ so that $b\|D\eta\|_\infty\le1/100$. For $0<\epsilon<bR$ put
\[
 \rho(z)=\epsilon+bR\eta(z/R),\qquad d_0=\epsilon+bR,\qquad v=e(0,16R).
\]
With $f$ as defined in Section~\ref{sub:smoothing} for the present set $\Omega$ and $\Phi$ as in
the proof of Lemma~\ref{lem:geolevel}, set
\[
 F(z)=\zeta(z/R)f(z,\rho(z))+(1-\zeta(z/R))\Phi(\langle z,v\rangle/d_0),
 \qquad S=\{F=0\},\qquad U=\{F<0\}.
\]
We fix $b$ before choosing $\gamma$ sufficiently small.
The radius is constant for $|z|\ge2R$, while $\zeta(z/R)=1$ for
$|z|\le3R$. Thus both descriptions apply on $2R\le|z|\le3R$.
Since $\rho\ge\epsilon>0$, only the positive-radius argument of
Lemma~\ref{lem:geolevel} is needed in $B(0,3R)$. The convolution and
its derivatives are compared with those of a half-space using only the
slab bound and the almost everywhere values of $\chi$ in the two caps.
In particular, we may take any nearest point $p_y\in\Gamma$ to
$y\in S\cap B(0,3R)$. We obtain
\begin{equation}\label{eq:bvlocal}
 |y-p_y|\le C\gamma\rho(y),\qquad
 |\nu_S(y)-e(p_y,8\rho(y))|\le C\gamma,\qquad \nu_S=\nabla F/|\nabla F|.
\end{equation}
In $B(y,c_0\rho(y))$ the untruncated level set is a single graph of slope at most
$C\gamma$. Its normal is within $C\gamma$ of $e(p_y,8\rho(y))$. Here $c_0>0$
depends only on the dimension.
\par\Needspace{8\baselineskip}
On the annulus $2R\le |z|\le4R$ we have $\rho=d_0$ and $bR\le d_0\le2bR$, where
$b$ is fixed in terms of $n$. Put $P(z)=\Phi(\langle z,v\rangle/d_0)$
and let $P_-=\{w:\langle w,v\rangle<0\}$. By Lemma~\ref{lem:bvflat},
$\mathbf1_\Omega$ and $\mathbf1_{P_-}$ agree almost everywhere in
$B(0,16R)$ outside the slab $|\langle w,v\rangle|\le C\gamma R$.
The ball $B(z,d_0)$ lies in $B(0,16R)$, and its sections perpendicular
to $v$ have area at most $C d_0^n$. Hence
\[
 |(\Omega\mathbin{\triangle}P_-)\cap B(z,d_0)|\le C\gamma R d_0^n .
\]
Differentiating the kernel as in \eqref{eq:geo-convolution}, we get
\[
 |D^j(f(\cdot,d_0)-P)(z)|
 \le C_j d_0^{-n-1-j}\gamma R d_0^n
 = C_j\gamma R d_0^{-1-j},\qquad j=0,1 .
\]
Since $F-P=\zeta(z/R)(f(z,d_0)-P(z))$ on this annulus, we obtain
\[
 \begin{aligned}
 |F-P|+R|\nabla F-\nabla P|
 &\le (1+\|\nabla\zeta\|_\infty)|f(z,d_0)-P(z)|
       +R|\nabla_z f(z,d_0)-\nabla P(z)|\\
 &\le C\gamma\left(\frac{R}{d_0}+\frac{R^2}{d_0^2}\right)
 \le C'\gamma .
 \end{aligned}
\]
The same estimate holds for $|z|\ge4R$, where $F=P$.

At a zero $z$ with $|z|\ge2R$ put $q=\langle z,v\rangle/d_0$.
Then $|\Phi(q)|\le C\gamma$. Fix $q_0>0$ with $\Phi'\ge c>0$ on
$[-q_0,q_0]$ and take $C\gamma<\min\{\Phi(q_0),-\Phi(-q_0)\}$.
Monotonicity gives $|q|<q_0$, and the mean value theorem now gives
$|q|\le C'\gamma$. Since $d_0\le2bR$, the gradient estimate yields
\[
 d_0\partial_vF(z)=\Phi'(q)+O(\gamma)\ge c,\qquad
 d_0|P_{v^\perp}\nabla F(z)|\le C\gamma .
\]
In particular, $|\langle z,v\rangle|\le C\gamma R$ and $|\nu_S(z)-v|\le C\gamma$.
Thus $\nabla F$ is nonzero on its zero set, and $F=P$ for $|z|\ge4R$.
It follows that the hypersurface
$S=\partial U$ is smooth, closed in $\R^{n+1}$ and planar outside $B(0,4R)$.
Combining \eqref{eq:bvlocal} with the slab bound in $B(0,16R)$ gives the height
estimate on all of $S$.

We next estimate the oscillation of the normal in balls on which the smoothing
radius may vary considerably. Write $\sigma_S=\HH^n|_S$. Suppose that $E\subset S\cap B(0,3R)$ is Borel and that $D_y=B(p_y,8\rho(y))\subset B_*$ for all $y\in E$, where $B_*$ is a ball centered on $\Gamma$. If $v_*$ denotes the normalized
average normal on this ball, we claim that
\begin{equation}\label{eq:bvcover}
 \int_E|\nu_S-v_*|\dd\sigma_S\le C\gamma\mu(B_*).
\end{equation}
To prove this, fix $0<\theta<c_0/10$. By the fivefold covering
lemma~\cite{Mattila} we can choose pairwise disjoint balls
$B_i=B(y_i,\theta\rho(y_i))$, $y_i\in E$, so that the balls $5B_i$ cover $E$. Put
$\rho_i=\rho(y_i)$ and $D_i=D_{y_i}$.

We first show that the balls $D_i$ on which we average the normal
to $\Gamma$ have bounded overlap. By \eqref{eq:bvlocal} and the bound
$\Lip\rho\le1/100$ we have
\[
 w\in D_i\ \Longrightarrow\
 |w-y_i|\le9\rho_i,\qquad 0.91\rho_i\le\rho(w)\le1.09\rho_i .
\]
For fixed $w$ all the disjoint balls $B_i$ for which $w\in D_i$ lie in
$B(w,C\rho(w))$ and have radii at least $c\theta\rho(w)$. Comparing their volumes
in the ambient space gives $\sum_i\mathbf1_{D_i}\le C_n$, where we have fixed
$\theta$ in terms of $n$.

Fix $i$. Although $5B_i$ may cross $\partial B(0,3R)$, the normals
before and after truncation agree on $E\cap5B_i$ since $E\subset B(0,3R)$.
As $5\theta<c_0$, this set lies on the single graph at $y_i$, where
$|\nu_S(y)-e(p_{y_i},8\rho_i)|\le C\gamma$. The area bound for the
graph and the lower bound $\mu(D_i)\ge c\rho_i^n$ give
\[
 \sigma_S(E\cap5B_i)\le C\rho_i^n\le C'\mu(D_i).
\]
This comparison absorbs the factor $1/\mu(D_i)$ when we integrate
over $E\cap5B_i$. Indeed, combining
\[
 |e(p_{y_i},8\rho_i)-v_*|\le \frac{2}{\mu(D_i)}\int_{D_i}|\nu-v_*|\dd\mu
\]
with the triangle inequality, we obtain
\[
 \int_{E\cap5B_i}|\nu_S-v_*|\dd\sigma_S
 \le C\gamma\rho_i^n+C\int_{D_i}|\nu-v_*|\dd\mu .
\]

We now sum on $\Gamma$, using $D_i\subset B_*$ and bounded overlap to obtain
\[
 \begin{aligned}
 \sum_i\rho_i^n&\le C\sum_i\mu(D_i)\le C'\mu(B_*),\\
 \sum_i\int_{D_i}|\nu-v_*|\dd\mu&\le C\int_{B_*}|\nu-v_*|\dd\mu\le C'\gamma\mu(B_*).
 \end{aligned}
\]
Summing the preceding estimates proves \eqref{eq:bvcover}.

Fix $z\in S$ and let $B=B(z,r)$.

\textit{Large balls.}\enspace
Suppose that $r\ge R/4$. Write $H=C\gamma R$ for the half-width of the
global slab. Each of the half-spaces $\{\pm\langle y,v\rangle>H\}$
is connected and contains no zero of $F$. Since $F=P$ outside $B(0,4R)$,
we have $\pm F>0$ in the respective half-spaces. Take $\gamma$ so small
that $2H<r/2$. For $u\perp v$, $|u|<r/4$, the two points
$z+u\pm(r/2)v$ lie in $B$ and on opposite sides of the slab. The segment
between them meets $S$. Hence the projection of $S\cap B$ onto $v^\perp$
contains a disk of radius $r/4$, and $\sigma_S(B)\ge cr^n$.
On $S\cap B(0,2R)$ we apply \eqref{eq:bvcover} with $B_*=B(0,16R)$.
Elsewhere we use the pointwise estimate for the normal. We obtain
\[
 \int_B|\nu_S-v|\dd\sigma_S\le C\gamma R^n+C\gamma\sigma_S(B)
 \le C'\gamma\sigma_S(B).
\]

\textit{Small balls.}\enspace
Suppose that $r<R/4$. If $|z|\ge5R/2$, the normals on $S\cap B$ are
within $C\gamma$ of $v$. If $|z|<5R/2$ and $r<c_0\rho(z)$, the local
graph estimate gives pointwise control of the normals. Only the remaining
case requires both \eqref{eq:bvcover} and a lower area bound by projection.
Here $c_0\rho(z)\le r<R/4$ and $|z|<5R/2$. Thus $B\subset
B(0,3R)$ and
\[
 \rho(y)\le\rho(z)+r/100\le(c_0^{-1}+1/100)r\qquad(y\in B).
\]
By \eqref{eq:bvlocal} we have $|p_y-p_z|\le r+C\gamma(\rho(y)+\rho(z))$ for all
$y\in S\cap B$. Choose a dimensional constant $A$ sufficiently large that
$B_*=B(p_z,Ar)$ contains every $D_y$ with $y\in S\cap B$ and every ball
$B(y,\rho(y))$ supporting a kernel with center $y\in B$. Applying
\eqref{eq:bvcover}, we obtain $\int_{S\cap B}|\nu_S-v_*|\dd\sigma_S\le C\gamma r^n$.

To prove $\sigma_S(B)\ge cr^n$, let $y_\pm=z+u\pm(r/2)v_*$, where
$u\perp v_*$ and $|u|<r/4$. Choose $\gamma$ so small that
$|z-p_z|\le r/6$ and the slab in $B_*$ has half-width less than $r/8$.
Then $\pm\langle y_\pm-p_z,v_*\rangle\ge r/3$.
Consider each endpoint separately. If $\rho(y_\pm)\le r/8$, the ball
supporting the kernel lies in the corresponding cap, so $\pm F(y_\pm)>0$.
Otherwise put $t_\pm=\langle y_\pm-p_z,v_*\rangle/\rho(y_\pm)$.
We use the lower bound $r/8$ for the radius in the error estimate and
the upper bound $(c_0^{-1}+1/100)r$ in the estimate for the main term.
\[
 \begin{aligned}
 |F(y_\pm)-\Phi(t_\pm)|&\le C\gamma(Ar/\rho(y_\pm))^{n+1}\le C'\gamma,\\
 \pm\Phi(t_\pm)&\ge\Phi\big(1/(3(c_0^{-1}+1/100))\big)>0 .
 \end{aligned}
\]
Decreasing $\gamma$ once more if necessary, we see that the signs are again
opposite. Thus the orthogonal projection of $S\cap B$ onto $v_*^\perp$ contains a
disk of radius $r/4$. This proves the lower area bound.

Replacing the comparison vector on each ball by the average normal on that ball
increases the mean error by at most a factor of two. Since $S$ is a regular
level set, $\mu_U=|D\mathbf1_U|=\sigma_S$ and $\supp\mu_U=S$. Thus the mean
oscillation of the normal with respect to $\mu_U$ is at most $C\gamma$.
Taking $\gamma$ small enough that $C\gamma$ is below the threshold in
Lemma~\ref{lem:bvflat}, we conclude that $S$ is connected and satisfies
both inequalities in \eqref{eq:cassc} with constant $C'\gamma$.

Choose $R_k\to\infty$ and $\epsilon_k\downarrow0$, and denote the resulting
hypersurfaces by $S_k$. For each fixed $L>0$ and all sufficiently large $k$ we
have $\rho=\epsilon_k$ and $\zeta(\cdot/R_k)=1$ throughout $B(0,L+1)$. It follows
from \eqref{eq:bvlocal} and the reverse estimate in \eqref{eq:geo-close} that
\[
 \sup_{y\in S_k\cap B(0,L)}\dist(y,\Gamma)
 +\sup_{p\in\Gamma\cap B(0,L)}\dist(p,S_k)
 \le C\gamma\epsilon_k\longrightarrow0 .
\]
Indeed, the two points $p\pm C'\gamma\epsilon_k e(p,8\epsilon_k)$ belong to
$B(0,L+1)$ and give opposite signs whenever $p\in\Gamma\cap B(0,L)$.
\end{proof}

\subsection{Passage to the limit}

The parametrizations of the approximating hypersurfaces need not have a common
bi-Lipschitz constant. We therefore apply compactness to the normalized
quasiconformal extensions of the maps from the horizontal plane onto these
hypersurfaces.

\begin{proof}[Proof of Theorem~\ref{thm:rough}]
Let $S_k$ be the hypersurfaces given by Lemma~\ref{lem:bvapprox}, where we assume
that $0\in\Gamma$. Since each hypersurface agrees with a plane outside a ball, its
one-point compactification is smooth at infinity. Decrease the dimensional upper
bound for $\gamma$ and apply Theorem~\ref{thm:main} to each $S_k$. Denote the
corresponding ambient maps by $\cF_k$. Choose $p_k\in S_k$ so that $p_k\to0$.
Precomposing with translations and positive dilations that preserve the horizontal
plane, we may assume that
\[
 \cF_k(0)=p_k,\qquad |\cF_k(e_1)-p_k|=1 .
\]
After the translation, the distance from $\cF_k(te_1)$ to $p_k$ is zero at $t=0$
and tends to infinity as $t\to\infty$ by properness. Continuity gives the required
dilation. These similarities preserve the maximal dilatation of $\cF_k$ and the
quasisymmetry control function of $(\cF_k|_{\R^n\times\{0\}})^{-1}$. We absorb the
factor $C$ in the chord-arc bound for $S_k$ into the dimensional constants in
\eqref{eq:ambient} and \eqref{eq:qbound}.

All the maps fix infinity. The images of $0$ and $e_1$ stay in a bounded
set and are at distance one from each other. Thus the images of
$0,e_1,\infty$ are uniformly separated in the chordal metric.
By the equicontinuity criterion in~\cite[19.4]{V} and compactness of
the sphere, a subsequence converges uniformly in that metric.
The separation excludes a constant limit. By~\cite[21.5, 37.2]{V}
the limit $\cF$ is a homeomorphism fixing infinity and
$K(\cF)\le1+C\gamma^{1/11}$. Let $\omega$ be a modulus of continuity
of $\cF^{-1}$ on the sphere and let $d_\infty$ denote uniform distance
in the chordal metric. Writing $y=\cF_k(x)$ and comparing
$\cF^{-1}(\cF(x))$ with $\cF^{-1}(\cF_k(x))$, we get
\[
 d_\infty(\cF_k^{-1},\cF^{-1})
 \le\omega\big(d_\infty(\cF_k,\cF)\big)\longrightarrow0 .
\]
Thus both convergences are locally uniform in Euclidean coordinates.

We check that the limiting map takes the horizontal plane onto $\Gamma$. Fix
$x\in\R^n$. The points $\cF_k(x,0)\in S_k$ stay in a bounded set, so local
Hausdorff convergence implies
\[
 \dist(\cF(x,0),\Gamma)
 \le |\cF(x,0)-\cF_k(x,0)|+\dist(\cF_k(x,0),\Gamma)\longrightarrow0 .
\]
Conversely, for any $p\in\Gamma$ choose $q_k\in S_k$ with $q_k\to p$. Then
$\cF_k^{-1}(q_k)\to\cF^{-1}(p)$. All the terms of this sequence lie in the closed
plane $\R^n\times\{0\}$, and hence so does the limit. We have proved that
$\cF(\R^n\times\{0\})=\Gamma$.

Approximate any three distinct points of $\Gamma$ by points of $S_k$.
The approximating points are eventually distinct and lie in a common
compact set. For each sequence $p'_k\to p$ among them, local uniform
convergence and continuity of $\cF^{-1}$ give
$\cF_k^{-1}(p'_k)\to\cF^{-1}(p)$. The three limiting images are distinct,
so both denominators in \eqref{eq:qs} stay away from zero. Passing to the
limit with $\eta=\eta_\gamma$ proves the assertion for
$H=(\cF|_{\R^n\times\{0\}})^{-1}$.
\end{proof}

\subsection{Vanishing oscillation and failure of local bi-Lipschitz embeddings}

\textit{From a global obstruction to a finite one.}\enspace
We first extract a finite set from each of the smooth examples of
Huang and Bian~\cite[Theorem~1.1(i)]{Bian}. Given $\delta>0$ and an integer $j\ge1$, choose
$\epsilon>0$ so small that $C_n\epsilon\le\delta$, and then choose $m$ so large
that $c_n(1+m\epsilon^2)^{1/4}>j$. The resulting hypersurface
$\Gamma_{\epsilon,m}$ is diffeomorphic to $\R^n$, coincides with a plane outside a
compact set, has chord-arc constant at most $\delta$ and satisfies
\[
 \inf_{H:\Gamma_{\epsilon,m}\to\R^n}
 \max\{\Lip H,\Lip H^{-1}\}\ge c_n(1+m\epsilon^2)^{1/4}>j ,
\]
where the infimum is taken over all homeomorphisms onto $\R^n$.

We call an embedding $j$-bi-Lipschitz if the Lipschitz constants of the map and
its inverse are both at most $j$. We claim that some finite subset of
$\Gamma_{\epsilon,m}$ has no $j$-bi-Lipschitz embedding into $\R^n$. Otherwise,
choose an increasing sequence of finite subsets with dense union, all containing
the same base point. For each subset choose a $j$-bi-Lipschitz embedding into
$\R^n$ that sends this base point to the origin.
The images of each point of the dense union are bounded by $j$ times its
distance from the base point. Passing to a diagonal subsequence
and extending the limit by continuity would give an embedding of the entire
hypersurface with the same bounds. Its image would be closed by completeness and
open by invariance of domain, hence all of $\R^n$, contradicting the preceding inequality. The
obstruction is unchanged under similarities. Indeed, an embedding of a scaled copy
would give one of the original set with the same bounds after rescaling the image
by the reciprocal factor.

For a set $U$ of locally finite perimeter put $\mu_U=|D\mathbf1_U|$ and
$D\mathbf1_U=-\nu_U\mu_U$. We allow arbitrary centers because we will enclose $T^{-1}(B)$
in a ball whose center need not be on the boundary. Set
\[
 m_U(h)=\sup_{x\in\R^{n+1},\,0<r\le h}
 \inf_{|e|=1}r^{-n}\int_{B(x,r)}|\nu_U-e|\dd\mu_U,\qquad 0<h\le\infty .
\]
The normalization by $r^n$ allows us to estimate $m_U$ before we have
a lower area bound. Once this bound is available on the limiting support,
we can pass from the deviation from a unit vector to the mean oscillation
of the normal.
If $U$ is the side of the smooth example that agrees with a lower half-space
outside a compact set, then $m_U(\infty)\le C\delta$. Indeed, each ball meeting
the boundary lies in a ball of twice the radius centered on the boundary. It
suffices to apply \eqref{eq:area} and \eqref{eq:geo-slab} on this larger ball.

\textit{Area bounds for the smooth intermediate surfaces.}\enspace
Suppose that $U$ is open and that near each point of $\partial U$,
in suitable orthonormal coordinates, $U$ is the region below a smooth
graph. We claim that if $m_U(\infty)\le\varepsilon$ for a sufficiently
small dimensional constant $\varepsilon$, then $\mu_U(B(x,r))\asymp r^n$
for every $x\in\partial U$ and $r>0$. Use the notation of
Lemma~\ref{lem:bvflat} with $B_r=B(x,r)$. For each unit vector $e$ we have
\[
 \mu_U(B_r)
 \le \left|\int_{B_r}\nu_U\dd\mu_U\right|
       +\int_{B_r}|\nu_U-e|\dd\mu_U .
\]
Taking the infimum over $e$ and applying the flux identity, we get
$\mu_U(B_r)\le\min\{V',W'\}+\varepsilon r^n$ for almost every $r$. Since
$V'+W'=\HH^n(\partial B_r)$, the upper bound follows for every $r$ by
monotonicity. The isoperimetric inequality gives
\[
 cV^{n/(n+1)}\le\mu_U(B_r)+V'\le 2V'+\varepsilon r^n .
\]
Thus, for $v=V/r^{n+1}$, we have
\[
 rv'=\frac{V'}{r^n}-(n+1)v
 \ge c v^{n/(n+1)}-(n+1)v-C\varepsilon .
\]
The same differential inequality holds for $v=W/r^{n+1}$. Choose
$a>0$ small and then $\varepsilon>0$ so that
\[
 c a^{n/(n+1)}>2(n+1)a+C\varepsilon .
\]
This is possible since $n/(n+1)<1$. The right side of the
differential inequality is then positive throughout $[a,2a]$.
In tangent coordinates at $x$ the graph function $f$ satisfies
$f(0)=0$ and $Df(0)=0$. Since $f(ru)/r\to0$ uniformly for $|u|\le1$,
the characteristic functions of $(U-x)/r$ converge almost everywhere
in the unit ball to that of the lower half-space. Thus for either phase
$v(0+)=|B(0,1)|/2>2a$. If $v$ ever reached $a$, there would be an
interval $[r_1,r_2]$ on which $a\le v\le2a$, with $v(r_1)=2a$ and $v(r_2)=a$.
Absolute continuity would then give $-a=\int_{r_1}^{r_2}v'(r)\dd r>0$, a
contradiction. Thus $\min\{V,W\}\ge ar^{n+1}$. The lower area bound follows from
the relative isoperimetric inequality.
We shall obtain the lower area bound for the limiting support separately.

\begin{proof}[Proof of Theorem~\ref{thm:nowhere}]
Fix $0<\delta_j\le1/20$ with
\[
 \sum_j\delta_j\le
 \min\{(\log 2)/C,\ \varepsilon/(2C),\ c_n\gamma\}.
\]
Here $C$ is a dimensional upper bound for the constant in the one-step
estimate \eqref{eq:vmotransfer} below, and $c_n$ will be chosen small
enough for the final oscillation bound. Choose
a sequence $(B_j)$ of balls with rational centers and rational radii in which
every such ball occurs infinitely often. Start with a half-space $U_0$ and write
$S_j=\partial U_j$.

\textit{Avoiding the retained points.}\enspace
If $B_j$ does not meet $S_{j-1}$, set $U_j=U_{j-1}$. Otherwise
choose $p\in S_{j-1}\cap B_j$ outside the finitely many sets retained in the
preceding steps. Choose $b\le2^{-j}$ so small that $\overline B(p,b)\subset B_j$
and this closed ball still misses all the retained sets.
At each step we protect only a finite set of points. No fixed neighborhood
of these points has to be preserved.

\textit{Flattening the boundary.}\enspace Take tangent coordinates $(u,t)$
centered at $p$ with the last axis pointing out of $U_{j-1}$. Decreasing $b$ if
necessary, we may assume that $U_{j-1}$ coincides in $B(0,b)$ with
$\{(u,t):t<f(u)\}$. Here $f$ is defined on a neighborhood of $\{|u|\le b\}$, with
$f(0)=0$ and $\|Df\|_\infty\le c\delta_j$ on the disk. In particular,
$\|f\|_\infty\le cb\delta_j$. Choose $\psi\in C_c^\infty(B(0,1))$ equal to one on
$B(0,1/2)$. Set $T(u,t)=(u,t-\psi((u,t)/b)f(u))$ in $B(0,b)$ and $T=\id$
elsewhere. Then
\[
 \|DT-I\|_\infty
 \le \|\psi\|_\infty\|Df\|_\infty+
        b^{-1}\|D\psi\|_\infty\|f\|_\infty
 \le C_\psi c\delta_j\le\delta_j .
\]
For every $y$ the map $x\mapsto y-(T-\id)(x)$ is a contraction. Consequently $T$
is bijective, and the invertibility of $DT$ makes it a global diffeomorphism.
Since $T(0)=0$, we have
\[
 |T^{-1}y|\le(1-\delta_j)^{-1}|y|<b/2\qquad(|y|<b/4).
\]
At these preimages we have $T(u,t)=(u,t-f(u))$. Hence $\widetilde U=T(U_{j-1})$
agrees with $\{t<0\}$ in $B(0,b/4)$.

We estimate the effect of flattening on the oscillation of the normal. For
$S=S_{j-1}$ and $y\in S$ the transformation rule for normals and the area
formula~\cite{EG} give
\[
 \nu_{\widetilde U}(Ty)
 =\frac{DT(y)^{-\mathsf T}\nu_{U_{j-1}}(y)}
        {|DT(y)^{-\mathsf T}\nu_{U_{j-1}}(y)|},\qquad
 J_{S}T(y)=|\det DT(y)|\,|DT(y)^{-\mathsf T}\nu_{U_{j-1}}(y)|.
\]
In particular, $|\nu_{\widetilde U}(Ty)-\nu_{U_{j-1}}(y)|\le C\delta_j$ and
$J_ST\le1+C\delta_j$. Let $B=B(x,r)$ with $r\le h$ and put $R=r/(1-\delta_j)$.
Since $\Lip T^{-1}\le(1-\delta_j)^{-1}$, we have $T^{-1}(B)\subset B'=B(T^{-1}x,R)$. For any unit vector $e$ we get
\[
 \begin{aligned}
 r^{-n}\int_B|\nu_{\widetilde U}-e|\dd\mu_{\widetilde U}
 &\le (1+C\delta_j)(R/r)^n R^{-n}
          \int_{B'}|\nu_{U_{j-1}}-e|\dd\mu_{U_{j-1}}+C\delta_j r^{-n}\mu_{U_{j-1}}(B').
 \end{aligned}
\]
If $B'$ meets $S$, it lies in a ball of radius $2R$ centered on $S$. Thus
$\mu_{U_{j-1}}(B')\le CR^n$ even when the center is off $S$. Since
$(R/r)^n\le1+C_n\delta_j$, taking first the infimum over $e$ and then the supremum
over $B$ gives
\[
 m_{\widetilde U}(h)\le(1+C\delta_j)m_{U_{j-1}}((1+C\delta_j)h)+C\delta_j .
\]

\textit{Insertion of the model.}\enspace
By a rigid motion, arrange that the plane with which the model for
$\delta=\delta_j$ agrees outside a compact set is the tangent plane at $p$. Then
scale the model about $p$ until both the perturbation and the chosen finite set
lie in $B(p,\delta_j b)$. In $B(p,b/4)$ let $U_j$ be the side of the
model that agrees with $\{t<0\}$ outside $B(p,\delta_j b)$, and set
$U_j=\widetilde U$ elsewhere. The two definitions agree near
$\partial B(p,b/4)$. The initial half-space lies locally on one side of
its boundary, and the diffeomorphism $T$ preserves this property.
Since the inserted region also lies locally on one side of its smooth
boundary, the graph hypothesis of the area estimate holds at every
stage. In particular, $S_j$ is smooth. We retain the finite set for all
subsequent steps.

Only the area bounds for $S_{j-1}$ and the model enter the estimate
for $m_{U_j}$. The new set agrees with $\widetilde U$ outside
$B(p,\delta_j b)$, although we used the model throughout $B(p,b/4)$.
On balls disjoint from $B(p,\delta_j b)$ we therefore retain the
estimate for $\widetilde U$. On balls contained in $B(p,b/4)$ we
use the estimate for the model.

Every remaining ball $B(x,r)$ meets both $B(p,\delta_j b)$ and the
complement of $B(p,b/4)$. Hence
\[
 2r\ge (1/4-\delta_j)b\ge b/5 .
\]
For a fixed unit vector $e$ the increase in the error integral is at
most twice the area of the model in $B(p,\delta_j b)$. If this ball
meets the model, it is contained in a ball of twice the radius centered
at a point of the model. Thus the increase is bounded by
$C(\delta_j b)^n\le C'\delta_j r^n$. Taking the infimum over $e$ and
then the supremum over balls gives
\begin{equation}\label{eq:vmotransfer}
 m_{U_j}(h)\le(1+C\delta_j)m_{U_{j-1}}((1+C\delta_j)h)+C\delta_j .
\end{equation}
The first restriction on the sum of the $\delta_j$ gives
\[
 \prod_j(1+C\delta_j)\le\exp\left(C\sum_j\delta_j\right)\le2.
\]
Put
$P_{k,j}=\prod_{\ell=k+1}^{j}(1+C\delta_\ell)$, with $P_{j,j}=1$. Iterating
\eqref{eq:vmotransfer} for $j>k$ gives
\[
 \begin{aligned}
 m_{U_j}(h)
 &\le P_{k,j}m_{U_k}(P_{k,j}h)
       +C\sum_{\ell=k+1}^{j}\delta_\ell P_{\ell,j}\le 2m_{U_k}(2h)+2C\sum_{\ell>k}\delta_\ell .
 \end{aligned}
\]
Since $m_{U_0}=0$, taking $k=0$ and $h=\infty$ gives
$m_{U_j}(\infty)\le2C\sum_{\ell\ge1}\delta_\ell\le\varepsilon$. This closes the
induction, since the bound for $m_{U_j}(\infty)$ gives the area bounds
for $S_j$. We retain the estimate for finite $h$ for passage to the limit.

Put $\chi_j=\mathbf1_{U_j}$. At a step where a change is made the sets
agree near $\partial B(p,b)$ and outside this ball. Thus
\[
 |D\chi_j-D\chi_{j-1}|(\R^{n+1})
 \le \mu_{U_j}(B(p,b))+\mu_{U_{j-1}}(B(p,b))\le Cb^n .
\]
For the new surface we center a ball of radius $2b$ at any point of
$S_j\cap B(p,b)$ if this intersection is nonempty. Using $b\le2^{-j}$
and the volume of the ball, we obtain in all cases
\[
 \|\chi_j-\chi_{j-1}\|_{L^1}\le C2^{-j(n+1)},\qquad
 |D\chi_j-D\chi_{j-1}|(\R^{n+1})\le C2^{-jn}.
\]
Since $\sum_{j\ge1}|\chi_j-\chi_{j-1}|\in L^1$, the sequence $\chi_j$ converges
almost everywhere and in $L^1_{\rm loc}$ to a characteristic function
$\chi=\mathbf1_\Omega$.

Taking differences with respect to the initial half-space
$U_0$, we have
\[
 D\chi_j-D\chi_0=\sum_{\ell=1}^j(D\chi_\ell-D\chi_{\ell-1}) .
\]
The series on the right converges absolutely in the total variation norm on finite
vector measures. It is the differences that belong to this space,
since the initial hyperplane has infinite area. Testing against smooth compactly supported vector fields shows
that its sum is $D\chi-D\chi_0$. Thus $\Omega$ has locally finite
perimeter. Put $\mu=|D\chi|$. On every bounded Borel set $B$ the
triangle inequality for vector measures gives
\[
 |\mu_{U_j}-\mu|(B)\le |D\chi_j-D\chi|(B).
\]
Exhausting $\R^{n+1}$ by balls, we obtain
\[
 |\mu_{U_j}-\mu|(\R^{n+1})\le |D\chi_j-D\chi|(\R^{n+1})
 \le C\sum_{\ell>j}2^{-\ell n}\longrightarrow0 .
\]
In particular, $\mu-\mu_{U_0}$ has finite total variation. Since $\mu_{U_0}$
agrees with $\HH^n$ on an entire hyperplane, we must have $\mu\ne0$.

For each fixed ball $B$ and $|e|=1$, the variation of the difference
of $D\chi_j+e\mu_{U_j}$ and $D\chi+e\mu$ on $B$ is bounded by
$|D\chi_j-D\chi|(B)+|\mu_{U_j}-\mu|(B)$. Consequently
\[
 \sup_{|e|=1}\big|\,|D\chi_j+e\mu_{U_j}|(B)-|D\chi+e\mu|(B)\,\big|
 \le 2|D\chi_j-D\chi|(B)\longrightarrow0 .
\]
The two masses in this display are the integrals of the deviations of the
respective normals from the same unit vector. We first pass to the limit on
a fixed ball and only then take the supremum over balls. Indeed, for a
fixed $B$ of radius $r\le h$, convergence is uniform in $e$, so the
infimum over unit vectors converges even after multiplication by $r^{-n}$.
Applying the iterated estimate and taking the supremum gives
\[
 m_\Omega(h)\le 2m_{U_k}(2h)+2C\sum_{\ell>k}\delta_\ell .
\]
For fixed $k$ the normal on $S_k$ is uniformly continuous, since $S_k$ is smooth
and agrees with a plane outside a compact set. On each ball meeting $S_k$, take
$e$ to be the normal at a point of intersection. The upper area bound gives
\[
 m_{U_k}(2h)\le C\sup_{\substack{x,y\in S_k\\|x-y|\le4h}}
              |\nu_{U_k}(x)-\nu_{U_k}(y)|\longrightarrow0
 \qquad(h\downarrow0).
\]
First letting $h\downarrow0$ and then $k\to\infty$, we conclude that
$m_\Omega(h)\to0$.

Suppose that $x\in\supp\mu$. Then $\mu_{U_j}(B(x,r/2))\to\mu(B(x,r/2))>0$.
Choosing $x_j\in S_j\cap B(x,r/2)$ for all sufficiently large $j$, we obtain
\[
 \mu(B(x,r))=\lim_j\mu_{U_j}(B(x,r))
 \ge\liminf_j\mu_{U_j}(B(x_j,r/2))\ge cr^n .
\]
Consequently, for $B=B(x,r)$ with $0<r\le h$, we have
\[
 \frac{1}{\mu(B)}\int_B|\nu-\nu^\mu_{x,r}|\dd\mu
 \le \frac{2}{\mu(B)}\inf_{|e|=1}\int_B|\nu-e|\dd\mu\le C m_\Omega(h).
\]
Taking the supremum over $x\in\supp\mu$ and $0<r\le h$ leaves the
upper bound $C m_\Omega(h)$ unchanged. Letting $h\downarrow0$ proves
the vanishing oscillation asserted in Theorem~\ref{thm:nowhere}.
For the bound at all scales, take $k=0$ and $h=\infty$ in the estimate
for $m_\Omega(h)$. Since $m_{U_0}=0$,
we see from the last display that $\mathcal B(\nu,\mu)\le\gamma$ provided
$\sum_j\delta_j\le c_n\gamma$ and $c_n$ is sufficiently small.

Finally, we check that the finite sets retained in the construction lie in the
limiting support. Let $p$ be any retained point. Since all subsequent changes take
place in balls disjoint from the point $p$, we have $p\in S_j$ for all
sufficiently large $j$. The uniform lower area estimate and convergence in total
variation give
\[
 \mu(B(p,r))=\lim_{j\to\infty}\mu_{U_j}(B(p,r))\ge cr^n
 \qquad(r>0).
\]
Hence $p\in\supp\mu$.

Let $O$ be a nonempty relatively open subset of $\supp\mu$. Choose a ball $B$ with
rational center and radius such that $\varnothing\ne B\cap\supp\mu\subset O$.
Since $\mu_{U_{j-1}}(B)\to\mu(B)>0$, there is $j_0$ such that
$S_{j-1}\cap B\ne\varnothing$ for every $j\ge j_0$.
Suppose that $f:O\to\R^n$ is a bi-Lipschitz embedding.
The ball $B$ occurs infinitely often, so we can choose $j$ with
$B_j=B$ and $j>\max\{j_0,\Lip f,\Lip f^{-1}\}$.
The finite set inserted at that step lies in $B\cap\supp\mu\subset O$
and admits no $j$-bi-Lipschitz embedding into $\R^n$. Restricting $f$
to this set gives a contradiction.
\end{proof}

\section*{AI Declaration}
During the preparation of this manuscript, the authors used ChatGPT 6 Pro (OpenAI) to
assist in checking the mathematical proofs and improving the language and clarity of the
exposition. The authors critically reviewed all AI-generated suggestions and independently
checked the mathematical arguments. The authors take full responsibility for the correctness of
the mathematical results and the accuracy and integrity of the final manuscript

\begingroup
\linespread{1}
\endgroup

\end{document}